\documentclass[11pt,a4paper]{amsart}
\usepackage[T1]{fontenc}
\usepackage[utf8]{inputenc}
\usepackage{lmodern}
\usepackage{amsmath,amssymb,amsfonts,amsthm,mathtools}
\usepackage{mathrsfs}
\usepackage{enumitem}

\newif\ifalpharefs
\alpharefstrue
\ifalpharefs
  
  \newcommand{\citep}{\cite}
  \newcommand{\citeyearpar}{\cite}
\else
  \usepackage[round,authoryear]{natbib}
  \setcitestyle{aysep={},yysep={,},citesep={;}}
  
\fi
\usepackage{hyperref}
\newcommand{\doi}[1]{\url{https://doi.org/#1}}
\usepackage[a4paper,hmargin=27mm,vmargin=29mm]{geometry}
\usepackage{microtype}

\hypersetup{
  colorlinks=true,
  linkcolor=blue,
  citecolor=blue,
  urlcolor=blue,
  pdftitle={Theta and Triangular Bases for Reciprocal Generalized Quantum Cluster Algebras},
  pdfauthor={Huihui Ye},
  pdfsubject={Construction and comparison of the quantum theta and bar-triangular bases in the acyclic case},
  pdfkeywords={generalized quantum cluster algebra, theta basis, triangular basis, Tits form, enough global monomials}
}

\newtheorem{theorem}{Theorem}[section]
\newtheorem{proposition}[theorem]{Proposition}
\newtheorem{lemma}[theorem]{Lemma}
\newtheorem{corollary}[theorem]{Corollary}

\newtheorem{question}[theorem]{Question}
\newtheorem{assumption}[theorem]{Assumption}
\newtheorem*{maintheorema}{Theorem A}
\newtheorem*{maintheoremb}{Theorem B}
\newtheorem*{maintheoremc}{Theorem C}
\newtheorem*{maintheoremd}{Theorem D}
\newtheorem*{maintheoreme}{Theorem E}

\theoremstyle{definition}
\newtheorem{definition}[theorem]{Definition}
\newtheorem*{definition*}{Definition}

\newtheorem{example}[theorem]{Example}

\theoremstyle{remark}
\newtheorem{remark}[theorem]{Remark}
\newtheorem*{remark*}{Remark}

\newcommand{\ZZ}{\mathbb Z}
\newcommand{\QQ}{\mathbb Q}
\newcommand{\RR}{\mathbb R}

\newcommand{\Spec}{\operatorname{Spec}}
\newcommand{\Ad}{\operatorname{Ad}}
\newcommand{\ord}{\operatorname{ord}}

\newcommand{\supp}{\operatorname{Supp}}

\newcommand{\Cone}{\operatorname{Cone}}
\newcommand{\id}{\operatorname{id}}
\newcommand{\sgn}{\operatorname{sgn}}

\newcommand{\uf}{\mathrm{uf}}

\newcommand{\ev}{\operatorname{ev}}
\newcommand{\spcl}{\operatorname{sp}_{t=1}}

\newcommand{\T}{\mathcal T}

\newcommand{\Uup}{\mathcal U}

\title[Theta and triangular bases]{Theta and Triangular Bases for Reciprocal Generalized Quantum Cluster Algebras}
\author{Huihui Ye}
\thanks{Correspondence: Huihui Ye, School of Mathematics and Statistics,
Jiangsu Normal University, Xuzhou 221116, China.
Email: \href{mailto:yehuihui@jsnu.edu.cn}{\texttt{yehuihui@jsnu.edu.cn}}.}
\subjclass[2020]{13F60; 16S34; 05E16}
\keywords{generalized quantum cluster algebra, theta basis, triangular basis,
Tits form, enough global monomials}

\begin{document}
\raggedbottom

\begin{abstract}
We study theta bases and triangular bases for reciprocal generalized
quantum cluster algebras with formal coefficients and normalized
compatibility. Suppose that there is an acyclic seed in the mutation
class. We show that the generalized quantum cluster algebra coincides
with its upper algebra and that both the quantum theta functions and
the triangular elements form bases. These two bases coincide if and
only if the right companion is of finite type. In the infinite type
case, we use the Tits form to find a ray along which the two bases
differ, both in the quantum case and at $t=1$. For an arbitrary
initial seed, we also show that the coefficients in a formal theta
expansion are invariant under mutation up to a tropical change of
labels. The expansion is finite if the associated classical
$\mathcal X$-atlas has enough global monomials.
\end{abstract}

\maketitle

\tableofcontents

\section{Introduction}

Berenstein and Zelevinsky~\citep{Berenstein_Zelevinsky2005}
introduced quantum cluster algebras as a quantization of cluster
algebras. The cluster variables in a given quantum seed
quasi-commute. Under a mutation, one of them is replaced by the
sum of two Laurent monomials in the variables of the seed.

A natural generalization is to allow more than two terms in the
exchange relation. In the commutative case, this leads to the
generalized cluster algebras introduced by Chekhov and
Shapiro~\citep{Chekhov_Shapiro}. Bai, Chen, Ding and
Xu~\citep{BCDX2018,BCDX2023} introduced generalized quantum cluster
algebras and proved the Laurent phenomenon, first in rank two and
then in arbitrary rank. In their definition, the coefficients
$h_{i,s}(t)$ of the exchange polynomials are prescribed elements of
$\ZZ[t^{\pm1}]$, where $t=q^{1/2}$. For $F$-polynomials and
separation formulas in this setting, we refer to Fu, Peng and
Ye~\citep{FPY}.

In this paper, we consider reciprocal exchange polynomials with
formal coefficients as in~\citep[Sections~3 and~6.1]{yeyang}.
More precisely, for each mutable index $i$, we replace $1+Y$ by
\[
 P_i(Y)=\sum_{s=0}^{r_i}z_{i,s}Y^s,\qquad
 z_{i,0}=z_{i,r_i}=1,\qquad z_{i,s}=z_{i,r_i-s},
\]
where $z_{i,s}$, $1\le s\le\lfloor r_i/2\rfloor$, are independent
indeterminates. By evaluating $z_{i,s}$ at $h_{i,s}(t)$, we obtain
the exchange relations of Bai et~al.\
(see Remark~\ref{thm:scattering-reconstruction}). If $r_i=1$ for
all $i$, we recover the ordinary quantum cluster algebras.

The aim of this paper is to construct and compare two bases for
reciprocal generalized quantum cluster algebras. Let us first
recall the ordinary case. Starting with the standard monomials
of an acyclic seed, Berenstein and Zelevinsky~\citep{BZTriangular}
constructed a triangular basis by means of the bar involution.
For acyclic quivers, Qin~\citep{QinCompare} showed that this basis
coincides with the common triangular basis. On the other hand,
Gross, Hacking, Keel and Kontsevich~\citep{GHKK2018} constructed
theta functions by counting broken lines in a scattering diagram.
Davison and Mandel~\citep{DM} developed the quantum analogue of
this construction.

When do the two bases coincide? For the Kronecker quiver, the two
elements indexed by twice the primitive imaginary label differ by
$1$ (see Section~\ref{subsec:ordinary-kronecker}). For the case of
doubled principal coefficients, see Rupel et~al.~\citep[Section~4]{RSW}.
For unpunctured surfaces, the theta basis coincides with the
bracelet basis~\citep{mandelqin}, and the common triangular basis
coincides with the band basis~\citep{qinshen}. Qin~\citep[Remark~1.1]{QinSurvey}
suggested that the two bases should be different whenever there
are infinitely many cluster variables.

For generalized quantum cluster algebras, Bai
et~al.~\citep{BCDXKronecker} constructed a positive bar-invariant
basis in a case of Kronecker type. In joint work with
M.~Yang~\citep[Proposition~6.13 and Theorem~8.13]{yeyang}, we
associated a quantum theta function with each lattice point and
showed that every normalized cluster monomial is a quantum theta
function. In general, a quantum theta function is given by a
formal series. We show that, if there is a reachable acyclic seed,
all these series are Laurent polynomials and form a basis. We
also construct a triangular basis and give a necessary and
sufficient condition for the two bases to coincide.

We now state our main results. Let $S$ be a seed with $n$ mutable
variables, extended exchange matrix $\widetilde B$ and principal
part $B$. Throughout the paper, we invert the frozen variables
and assume that $\widetilde B^T\Lambda=[I_n\mid0]$ unless otherwise
stated. Denote by $\mathbf z$ the family of independent coefficients
$z_{i,s}$ and set
\[
 R_{\mathbf z}^{\rm cl}=\QQ[\mathbf z],\qquad
 R_{\mathbf z}=R_{\mathbf z}^{\rm cl}[t^{\pm1}],\qquad
 R=\operatorname{diag}(r_1,\ldots,r_n).
\]
Then $BR$ is the exchange matrix of the right
companion~\citep{NakanishiRupel}.

Let $M$ be the exponent lattice and $M_F$ its frozen sublattice.
For each $g\in M$, denote by $\vartheta_g^q$ the quantum theta
function associated with $g$. If $S$ is acyclic, there is a unique
standard monomial with leading exponent $g$. We denote its bar
lift by $C_g^{\rm pt}$ (see Section~\ref{subsec:tri-block}).

\begin{maintheorema}[Existence and comparison of bases]
Suppose that a reciprocal generalized quantum cluster algebra over
$R_{\mathbf z}$ admits a reachable acyclic seed $S$. Then
\[
 \{\vartheta_g^q:g\in M\}\qquad\text{and}\qquad
 \{C_g^{\rm pt}:g\in M\}
\]
are two $R_{\mathbf z}$-bases of the algebra. Both bases contain all
Weyl-normalized cluster monomials. As a subset of the ambient skew
field, the triangular basis is independent of the choice of the
acyclic seed $S$. Moreover,
\[
 C_g^{\rm pt}=\vartheta_g^q\quad\text{for all }g\in M
 \quad\Longleftrightarrow\quad BR\text{ is of finite cluster type}.
\]
If $BR$ is of infinite type, there exists $g\in M\setminus M_F$
such that, for any $f\in M_F$ and any integer $j\ge1$, the element
$C^{\rm pt}_{f+jg}$ differs from every quantum theta function.
\end{maintheorema}

When $R=I_n$, Theorem~A confirms the first expectation of
Qin~\citep[Remark~1.1]{QinSurvey} for acyclic quivers with the
above normalization. Indeed, for any skew-symmetric matrix $B$,
we may take
\[
 \widetilde B=\begin{pmatrix}B\\I_n\end{pmatrix},\qquad
 \Lambda=\begin{pmatrix}0&-I_n\\I_n&-B\end{pmatrix}.
\]

We briefly explain the proof of Theorem~A. To construct the
triangular basis, we replace each mutable vertex $i$ by $r_i$
vertices and mutate all the vertices in this block. For similar
constructions in the commutative case, we refer to Ramos and
Whiting~\citep{ramoswhiting} and Akagi and
Nakanishi~\citep{akaginakanishi}. In the quantum case, we have to
keep track of the powers of $t$. For this purpose, we construct
a compatible skew-symmetric form on the enlarged lattice and
define an evaluation on the degree-zero part of the corresponding
quantum torus. Under this evaluation, block mutation gives the
generalized exchange relation, and the ordinary bar lift gives
$C_g^{\rm pt}$ (see Lemma~\ref{lem:bar-evaluation}).

If $BR$ is of finite type, every label occurs as the $g$-vector of
a Weyl-normalized cluster monomial. In the infinite type case, it suffices to
compare the coefficients of one frozen monomial. Let $A$ be the
Cartan counterpart of $BR$ and $q(x)=\tfrac12 x^T RAx$ the
associated Tits form. Choose a nonzero vector $x\in\ZZ_{\ge0}^n$
such that $Ax\le0$ and set $g=-\widetilde B Rx$. Then, for any
$f\in M_F$ and any integer $j\ge1$, we have
\[
 [X(f)]\vartheta^q_{f+jg}=0,\qquad
 \deg_t[X(f)]C^{\rm pt}_{f+jg}=-j^2q(x).
\]
The coefficient of $t^{-j^2q(x)}$ in $[X(f)]C^{\rm pt}_{f+jg}$ is
$1$. In fact, each correction term has strictly smaller $t$-degree,
even when the two values of the Tits form in the estimate are
equal (see Lemma~\ref{lem:strict-tits-drop}). This degree estimate
alone does not imply nonvanishing at $t=1$. We use positivity for
the ordinary triangular basis on the enlarged seed to prove that
$[X(f)]C^{\rm pt}_{f+jg}$ remains nonzero after specialization.
This gives the comparison in the commutative case
(Corollary~\ref{cor:classical-comparison}).

Bai et~al.~\citep[Appendix]{BCDXGeometric} showed that an acyclic
generalized cluster algebra coincides with its upper cluster
algebra. Our second result is a quantum analogue of this equality.
Let $\mathcal A_{q,R_{\mathbf z}}^{\rm ord}$ be the algebra
generated by all mutable cluster variables and the frozen units.
Denote by $\mathcal U_{q,R_{\mathbf z}}$ the corresponding upper
algebra.

\begin{maintheoremb}[The acyclic upper algebra and its theta basis]
Let $S$ be a reachable acyclic seed. Then
\[
 \mathcal A_{q,R_{\mathbf z}}^{\mathrm{ord}}
 =\mathcal U_{q,R_{\mathbf z}}
 =\bigoplus_{g\in M}R_{\mathbf z}\vartheta_g^q.
\]
This algebra is generated over the frozen quantum torus by the $n$
mutable variables of $S$ and the $n$ variables obtained by mutating
$S$ separately in each direction.
\end{maintheoremb}

To prove the first equality in Theorem~B, we freeze a source or a
sink and one of its neighbors in turn. We then use an identity of
right ideals to clear the denominators. For the second equality,
we first show that each $\vartheta_g^q$ has finite support. For
a given $g$, we construct a normalized product of cluster variables
and frozen units. Its theta expansion contains $\vartheta_g^q$
with coefficient $1$. By positivity in the roots of the exchange
polynomials, every monomial of $\vartheta_g^q$ occurs in the
product.

In the remaining results, we do not assume that there is an
acyclic seed. For scattering diagrams associated with generalized
cluster algebras in the commutative case, we refer to Cheung, Kelley
and Musiker~\citep{CKM}, Mou~\citep{Mou} and Burcroff, Lee and
Mou~\citep{BLM25b,blmpositivity}. By~\citep[Proposition~6.13 and Lemma~8.10]{yeyang},
each quantum theta function has coefficients in $R_{\mathbf z}$
and specializes at $t=1$ to the corresponding classical theta
function with the same support. We prove an analogous result for
the product of two theta functions. The point is to collect all
terms with the same label in the positive expressions
of~\citep[Corollary~6.15]{yeyang} before imposing the reciprocal
relations on the roots.

\begin{maintheoremc}[Classical specialization of theta products]
The structure constants for the multiplication of quantum theta
functions belong to $R_{\mathbf z}$. At $t=1$, they specialize to
the corresponding classical structure constants. Moreover, the
same labels occur in the quantum and classical theta expansions
of each product.
\end{maintheoremc}

We next consider theta expansions under mutation. The expansions
at two adjacent seeds may belong to different completions. For a
mutation in direction $k$, we group together the monomials whose
exponents agree modulo the $k$th column of the extended exchange
matrix. Each such sum is finite by
Lemma~\ref{lem:upper-transverse-finiteness}. This allows us to
compare the two expansions.

\begin{maintheoremd}[Intrinsic coefficients]
Every element of the upper algebra admits a unique formal theta
expansion in each seed. The coefficients coincide under tropical
relabeling. Moreover, a finite linear combination of theta functions
is Laurent in every seed if it is Laurent in one seed.
\end{maintheoremd}

It is natural to ask when the formal expansion in Theorem~D is
finite. For ordinary quantum cluster algebras, Davison and
Mandel~\citep[Theorem~1.2(4)]{DM} proved finiteness under the
assumption of enough global monomials. We obtain the following
generalization.

\begin{maintheoreme}[Enough global monomials]
Suppose that the classical $\mathcal X$-atlas associated with the
same exchange data has enough global monomials \textup{(EGM)}.
Then every element of the upper algebra has a finite theta expansion.
The canonical theta algebra is finitely generated and is both left
and right noetherian. In mutable rank three, EGM holds if and only
if an acyclic seed is reachable.
\end{maintheoreme}

Even if the expansion is finite, it remains to determine whether
each theta function occurring in it is Laurent in every seed.
In Theorem~\ref{thm:pair-test}, we give a criterion for the
equality of the middle and upper algebras in terms of intersections
of right ideals.

The paper is organized as follows. In Section~\ref{sec:scattering-input},
we recall some basic notions and results on scattering diagrams
and generalized quantum cluster algebras.
Section~\ref{sec:integral-specialization} is devoted to the proof
of Theorem~C. In Section~\ref{sec:acyclic-upper-equality}, we prove
Theorem~B. In Section~\ref{sec:rank-two-direct}, we construct the
triangular basis and prove Theorem~A. Finally, in
Section~\ref{sec:theta-expansions}, we prove Theorems~D and~E
and give the above criterion.

\section{Preliminaries}
\label{sec:scattering-input}

In this section, we fix our notation and recall some results of
Yang and Ye~\citep{yeyang} on quantum scattering diagrams. All
references to~\citep{yeyang} are to arXiv:2611.00991v2. We write
$\vartheta^q$ for the quantum theta function denoted by
$\vartheta$ there and $\vartheta^{\rm cl}$ for its classical
counterpart.

\subsection{Formal coefficients and compatible data}

For any integer $a$, we set $[a]_+=\max\{a,0\}$. For an integer
vector, we use the same notation componentwise. Let $m$ and $n$
be positive integers with $m\ge n$. Fix a sequence of positive
integers $\mathbf r=(r_1,\ldots,r_n)$ and set
\[
 R_{\mathbf z}^{\mathrm{cl}}
 :=\QQ[z_{i,s}:1\le i\le n,\ 1\le s\le\lfloor r_i/2\rfloor],
 \qquad k:=\operatorname{Frac}(R_{\mathbf z}^{\mathrm{cl}}),
\]
and
\[
 R_{\mathbf z}:=\QQ[t^{\pm1}]\otimes_{\QQ}R_{\mathbf z}^{\mathrm{cl}},
 \qquad \operatorname{Frac}(R_{\mathbf z})=k(t).
\]
Here the $z_{i,s}$ are independent indeterminates. For each $i$,
we set $z_{i,0}=z_{i,r_i}=1$ and $z_{i,r_i-s}=z_{i,s}$. Thus the
exchange polynomial in direction $i$ is given by
\[
 P_i(Y)=\sum_{s=0}^{r_i}z_{i,s}Y^s.
\]
Let $K$ be a common splitting field of the $P_i(Y)$ over $k$.
The fields $k(t)$ and $K(t)$ correspond to $\mathbb F_{\mathbf z}$
and $K_{\mathbf z}$ in~\citep[Section~3]{yeyang}, respectively.
Write
\[
 P_i(Y)=\prod_{j=1}^{r_i}(1+q_{ij}Y),\qquad q_{ij}\in K.
\]
In particular, the $q_{ij}$ are independent of $t$. In
Section~\ref{sec:integral-specialization}, we first regard the
root variables as independent indeterminates and then specialize
them to the $q_{ij}$.

Let $N$ be a lattice of rank $m$ and $M=N^*$ its dual lattice.
Fix an integral skew-symmetric form $\Lambda$ on $M$. To each
seed $S$ we associate a basis $E_S=\{e_{i;S}\}_{i=1}^m$ of $N$
and an extended exchange matrix
$\widetilde B_S=(b_{ji;S})\in\operatorname{Mat}_{m\times n}(\ZZ)$.
Denote by $E_S^*=\{e_{i;S}^*\}_{i=1}^m$ the dual basis and by
$\Lambda_S$ the matrix of $\Lambda$ with respect to $E_S^*$.
For simplicity, we omit the subscript $S$ whenever there is no
risk of confusion.

Let $I_{\uf}=\{1,\ldots,n\}$ and $F=\{n+1,\ldots,m\}$ be the sets
of mutable and frozen indices, respectively. We set
$N_{\uf}=\sum_{i\in I_{\uf}}\ZZ e_i$ and denote by $B$ the
principal part of $\widetilde B$.

\begin{assumption}[Normalized compatible data]
\label{ass:DM-type-normalization}
Unless otherwise stated, we assume that for each generalized
seed $S$ we have
\[
 \widetilde B_S^T\Lambda_S=[I_n\mid0].
\]
Equivalently, the compatibility integers satisfy $\delta_i=1$ for all $i$.
The ordinary lift in Lemma~\ref{lem:block-form} has its own compatible form.
\end{assumption}

The multiplication in the based quantum torus is given by
\[
 X(a)X(b)=t^{\Lambda(a,b)}X(a+b),\qquad a,b\in M.
\]
We denote by $[X(a)]F$ the coefficient of $X(a)$ in a Laurent
polynomial or formal series $F$. We also write $x^a$ for $X(a)$
and use the same notation for the commutative monomial at $t=1$.
Define a homomorphism $p_S^*$ by
\[
 p_S^*:N_{\uf}\longrightarrow M,\qquad
 v_i=p_S^*(e_i)=\sum_{j=1}^m b_{ji}e_j^*.
\]
Under the normalization of~\citep[Section~6.1]{yeyang},
$\Lambda(v_i,-)=\langle e_i,-\rangle$. In particular, $p_S^*$
is injective \citep[Lemmas~6.1--6.2]{yeyang} and
$B=\widetilde B^T\Lambda_S\widetilde B$ is skew-symmetric.

Set $\mathsf P_S=\bigoplus_i\ZZ_{\ge0}v_i$ and
$M_{S,0}^+=\mathsf P_S\setminus\{0\}$. For $a=\sum_i a_iv_i$
in $\mathsf P_S$ put $\ord(a)=\sum_i a_i$. Following
\citep[Definition~6.10 and Lemma~6.11]{yeyang}, we use the
complete filtered module
\[
 \widehat{\mathcal T}_{S,p}
   =\prod_{a\in\mathsf P_S} R_{\mathbf z}X(p+a)
 \qquad(p\in M).
\]
The truncation at order $N$ consists of the terms with
$\ord(a)\le N$. Denote by $\mathcal T_S^{\rm bd}$ the ring of
series whose supports are contained in finite unions of translates
$p+\mathsf P_S$. Each coefficient in a product is a finite sum.
We use the filtration on each translate separately. The same
convention applies to series with coefficients in $k(t)$.

\subsection{Walls, scattering diagrams and theta functions}

We first recall the notions of a wall and a scattering diagram
following~\citep[Sections~2.2--2.3]{yeyang}. We then describe the
broken lines used to define quantum theta functions.

Let $v\in M_{S,0}^+$ be primitive in $\bigoplus_i\ZZ v_i$.
A \emph{wall} of degree $v$ is a pair $(\mathfrak d,f_{\mathfrak d})$.
Its support $\mathfrak d$ is a closed convex rational polyhedral
cone of codimension one in $M_\RR$ contained in the hyperplane
\[
 v^{\perp_\Lambda}=\{u\in M_\RR:\Lambda(v,u)=0\}.
\]
The attached \emph{wall element} has the form
$f_{\mathfrak d}=1+\sum_{\ell\ge1}c_\ell X(\ell v)$ with
$c_\ell\in K(t)$. All cones here are based at the origin.
The wall is \emph{incoming} if $v\in\mathfrak d$ and
\emph{outgoing} otherwise.

A \emph{scattering diagram} is a collection of walls such that,
for each $N$, only finitely many wall elements differ from $1$
after truncation to order $N$. The relative boundaries of the
walls and the intersections of nonparallel walls form the
\emph{joints}. A piecewise smooth path $\gamma$ is \emph{admissible} if its endpoints lie off
the walls, it avoids the joints and it crosses the walls transversely.
When $\gamma$ crosses $(\mathfrak d,f_{\mathfrak d})$, the
wall-crossing automorphism is
\[
 \Ad_{f_{\mathfrak d}^{\varepsilon}},\qquad
 \varepsilon=\sgn\Lambda(v,-\dot\gamma),\qquad
 \Ad_f(X)=fXf^{-1}.
\]
If several walls coincide locally, we use the product of their
commuting wall elements. Multiplying the $f_{\mathfrak d}^{\varepsilon}$
in crossing order, with later factors on the left, gives the
\emph{path-ordered product} at each order. Its adjoint action is
the path-ordered action. A diagram is \emph{consistent} if this
product is $1$ around every such loop. Two diagrams are
\emph{equivalent} if their products agree at every order along
paths admissible for both.

We now describe the initial scattering diagram associated with
$S$. Recall that $\Lambda(v_i,-)=\langle e_i,-\rangle$. Thus
$v_i^{\perp_\Lambda}=e_i^\perp$ and $v_i\in e_i^\perp$. Let
$\Psi_t(Z)$ be the quantum dilogarithm and define $\Phi_i(Z)$ by
\[
 \Psi_t(Z)=\exp\left(\sum_{\ell\ge1}
 \frac{(-1)^{\ell-1}Z^\ell}{\ell(t^\ell-t^{-\ell})}\right),
 \qquad
 \Phi_i(Z)=\prod_{j=1}^{r_i}\Psi_t(q_{ij}Z).
\]
The initial incoming walls are the pairs
$(e_i^\perp,\Phi_i(x^{v_i}))$, $i\in I_{\uf}$.
By~\citep[Theorem~2.5 and Definition~6.4]{yeyang}, there is a
consistent scattering diagram $\mathfrak D_q=\mathfrak D_S$
obtained from these walls by adding only outgoing walls. It is
unique up to equivalence.

Although $\Phi_i(x^{v_i})$ is singular at $t=1$, its adjoint action
is regular at $t=1$. More precisely, by~\citep[Sections~2.4 and~6.1]{yeyang},
for a crossing of sign $\varepsilon$ we have
\begin{equation}\label{eq:Delta-normalized-adjoint}
 \Ad_{\Phi_i(x^{v_i})^\varepsilon}(x^m)
 =x^m\prod_{a=1}^{|s_i(m)|}
 P_i\bigl(t^{\sgn(s_i(m))(2a-1)}x^{v_i}\bigr)^{
 \varepsilon\sgn(s_i(m))},\qquad
 s_i(m)=\langle e_i,m\rangle.
\end{equation}
The product is understood to be $1$ if $s_i(m)=0$. For
$s_i(m)\ne0$, the sign of a crossing in direction $-m$ is
$\sgn(s_i(m))$. Reversing the crossing inverts the product
since conjugation by $\Phi_i(x^{v_i})$ fixes $x^{v_i}$.

Fix $p\in M\setminus\{0\}$ and a generic point $Q\in M_\RR$,
that is, a point lying on no rational linear hyperplane. A
\emph{broken line} with initial exponent $p$ and endpoint $Q$ is
a continuous piecewise linear path
$\gamma\colon(-\infty,0]\to M_\RR$ with finitely many bends,
together with a monomial attached to each domain of linearity.
We require that $\gamma(0)=Q$ and that $\gamma$ avoid the joints.
The monomial attached to the first segment is $X(p)$. If a
segment carries $cX(m)$, then $\dot\gamma=-m$ on this segment.
Hence the crossing sign at a wall of degree $v$ is
$\sgn\Lambda(v,m)$.

A broken line can bend only when it crosses a wall. At a crossing,
we choose a term in the image of $cX(m)$ under the full local
wall-crossing action and attach it to the next segment. If we
choose $cX(m)$ itself, the line continues in the same direction.

Denote by $\vartheta^q_{p,Q}$ the sum of the final monomials,
with their coefficients, over all such broken lines. We set
$\vartheta^q_{0,Q}=1$. As $Q$ varies, these sums are related by
the path-ordered action~\citep[Theorem~3.2]{DM}. In particular,
$\vartheta^q_{p,Q}$ is independent of the choice of $Q$ in a
fixed chamber~\citep[Lemma~6.14]{yeyang}.

\begin{theorem}[{\citep[Theorem~6.9]{yeyang}}]
\label{thm:seed-positive}
The diagram $\mathfrak D_S$ has a positive representative over
$K(t)$ with the prescribed incoming walls and only finitely many
nontrivial walls at each order.
\end{theorem}
Here positivity refers to the factorization of the wall elements
given in Section~\ref{subsec:aggregate-actions}. The construction
first treats the roots as independent variables
\citep[Corollary~4.19]{yeyang}. The normalized wall actions are
defined over $R_{\mathbf z}$ at each order
\citep[Lemma~3.3 and Section~6.1]{yeyang}.

By~\citep[Lemmas~6.11--6.12 and Proposition~6.13]{yeyang},
only finitely many broken lines contribute at each order. We have
\[
 \vartheta^q_{p,Q}=X(p)+
 \sum_{v\in M_{S,0}^+}c^q_{p,v}X(p+v),\qquad c^q_{p,v}\in R_{\mathbf z}.
\]
The transition between the monomials and the theta functions is
unitriangular and invertible on each $\widehat{\mathcal T}_{S,p_0}$.
Moreover, each $c^q_{p,v}$ is \emph{root-positive}, that is, it
can be represented by an element of
$\ZZ_{\ge0}[t^{\pm1},q_{ij}]$ after adjoining the roots.

\begin{corollary}[{\citep[Corollary~6.15]{yeyang}}]
\label{cor:positive-structure}
For any $p_1,p_2\in M$ and any generic endpoint $Q$, the expansion
\[
 \vartheta^q_{p_1,Q}\vartheta^q_{p_2,Q}
 =\sum_{p\in p_1+p_2+\mathsf P_S}
   \alpha_q^S(p_1,p_2;p)\vartheta^q_{p,Q}
\]
has root-positive coefficients independent of $Q$. Moreover,
$\alpha_q^S(p_1,p_2;p_1+p_2)=t^{\Lambda(p_1,p_2)}$.
\end{corollary}
We set $\alpha_q^S(p_1,p_2;p)=0$ for $p\notin p_1+p_2+\mathsf P_S$
and omit the superscript $S$ if the seed is clear. In
Lemma~\ref{lem:finite-Laurent-positive-theta-product}, we use
root positivity to determine which monomials can occur in a
summand of such a product.

\subsection{Mutations and generalized quantum cluster algebras}
\label{sec:mutation}

Let $\mathbb T_n$ be the $n$-regular tree whose edges are labeled
by $I_{\uf}$ in such a way that the $n$ edges incident to each
vertex have distinct labels. Fix an initial vertex $t_0$. We
write $u\xrightarrow{k}u'$ for an edge labeled by $k$ and denote
by $S_u$ the seed at $u.$

Let $S=S_u$, $S'=S_{u'}$ and $R=\operatorname{diag}(r_1,\ldots,r_n)$.
For $\varepsilon\in\{+1,-1\}$, we recall the matrices
$E_{k,\varepsilon}=E_{k,\varepsilon}^{\widetilde B R}$ and
$F_{k,\varepsilon}=F_{k,\varepsilon}^{RB}$
of~\citep[Section~6.1, Definition~6.6 and Remark~6.7]{yeyang}.
They are obtained from $I_m$ and $I_n$ by replacing the $k$th
column and the $k$th row, respectively. More precisely,
\[
 \begin{aligned}
 (E_{k,\varepsilon})_{kk}&=-1, &
 (E_{k,\varepsilon})_{ik}&=[-\varepsilon r_k b_{ik}]_+
       &&(i\ne k),\\
 (F_{k,\varepsilon})_{kk}&=-1, &
 (F_{k,\varepsilon})_{kj}&=[\varepsilon r_k b_{kj}]_+
       &&(j\ne k).
 \end{aligned}
\]
For a forward mutation in direction $k$, the basis of $S'$ is
given by
\[
 e_k'=-e_k,\qquad e_i'=e_i+r_k[-b_{ik}]_+e_k\quad(i\ne k),
\]
and the matrices of $S'$ are given by
\[
 \widetilde B'=E_{k,+}\widetilde B F_{k,+},\qquad
 \Lambda_{S'}=E_{k,+}^T\Lambda_SE_{k,+}.
\]
Replacing $+$ by $-$ in these formulas gives the same matrices
$\widetilde B'$ and $\Lambda_{S'}.$ We choose the sign $+$ for a forward
mutation. Then the columns of $E_{k,+}$ give the coordinates of
the new dual basis with respect to the old one.
By~\citep[Lemma~6.8]{yeyang}, we have
$(E_{k,\varepsilon}^{BR})^T=F_{k,\varepsilon}^{RB}.$ In the
fixed lattice $M$, 
\[
 v_k'=-v_k,\qquad v_i'=v_i+r_k[b_{ki}]_+v_k\quad(i\ne k).
\]

\begin{definition}[{\citep[Section~7.1]{yeyang}}]
\label{def:fixed-lattice-scattering-mutation}
Set $H_{k,\pm}=\{m\in M_\RR:\ \pm\langle e_k,m\rangle\ge0\}$.
The tropical map $T_{k,S}\colon M_\RR\to M_\RR$ in direction $k$
is defined by
\[
 T_{k,S}(m)=m+r_k[\langle e_k,m\rangle]_+v_k.
\]
For simplicity, we write $T_k=T_{k,S}$. For $\eta\in\{+,-\}$,
denote by $T_{k,\eta}$ the linear map which agrees with $T_k$
on $H_{k,\eta}$. Thus
\[
 T_{k,+}(m)=m+r_k\langle e_k,m\rangle v_k,\qquad
 T_{k,-}(m)=m.
\]
\end{definition}

The two linear maps agree on $e_k^\perp$ and preserve
$\Lambda$~\citep[Lemmas~7.1--7.2]{yeyang}. We let them act on
monomials by $T_{k,\eta}(X(m))=X(T_{k,\eta}m)$.

Following~\citep[Definition~7.6]{yeyang}, we mutate the scattering
diagram in direction $k$ as follows. Cut each wall other than the
$k$th incoming wall along $e_k^\perp.$ For each codimension-one
piece in $H_{k,\eta},$ apply $T_{k,\eta}$ to the piece and to the
monomials of its wall element, leaving the coefficients unchanged.
Replace the $k$th incoming wall by $(e_k^\perp,\Phi_k(x^{-v_k})).$
By~\citep[Proposition~7.11 and Theorem~7.14]{yeyang}, the resulting
diagram is well defined in the $\mathsf P_{S'}$-completion and is
equivalent to $\mathfrak D_{S'}.$

\begin{corollary}[{\citep[Proposition~7.16 and Corollary~7.17]{yeyang}}]
\label{cor:theta-mutation}
Let $p\in M$ and let $Q$ be a generic point in the interior of
$H_{k,\eta}.$ Then
\[
 T_{k,\eta}(\vartheta^{q,S}_{p,Q})
   =\vartheta^{q,S'}_{T_{k,S}(p),\,T_{k,S}(Q)}
\]
coefficientwise.
\end{corollary}

Here the label $p$ is transformed by $T_k,$ and the final
monomial of each broken line is transformed by the linear map
$T_{k,\eta}$ determined by $Q.$ The bijection of broken lines is
between a positive representative of $\mathfrak D_S$ and its
mutation. The equivalence of the latter with $\mathfrak D_{S'}$
identifies the theta sums. The inverse transport applies to
finite linear combinations of theta functions, even though the
two completions may differ~\citep[Corollary~7.18 and Remark~7.19]{yeyang}.

We deduce the mutation formula for the structure constants. As in
the proof of~\citep[Corollary~6.15]{yeyang}, we use the product
formula of~\citep[Proposition~3.3]{DM}. Choose a generic endpoint
$Q$ sufficiently close to $p$ so that the formula applies at $Q$
and at $T_kQ$ in the respective scattering diagrams. The linear map determined
by $Q$ sends $p$ to $T_kp$, even if $p\in e_k^\perp.$ Hence it
gives a bijection between pairs of final exponents with sum $p$
and those with sum $T_kp$. Since it preserves $\Lambda$, the Weyl
factors are the same. It follows that
\[
 \alpha_q^S(p_1,p_2;p)
 =\alpha_q^{S'}(T_{k,S}p_1,T_{k,S}p_2;T_{k,S}p).
\]
For the reverse edge, we use the inverse map
$T_k^{-1}(m)=m-r_k[\langle e_k,m\rangle]_+v_k$
of~\citep[Lemma~7.3]{yeyang}. Denote by $\mathscr T_u$ the
composition of the tropical maps along the path from $t_0$ to $u$.

We now recall the mutation of a generalized quantum seed.
For a vertex $u\in\mathbb T_n,$ let $\mathcal T_{u,R_{\mathbf z}}$
be the quantum torus over $R_{\mathbf z}$ associated with $S_u$
as in~\citep[Section~8.1]{yeyang}. Set
\[
 \mathcal T_u=\bigoplus_{m\in M} k(t)X_u(m),\qquad
 \mathcal F_u=\operatorname{Frac}(\mathcal T_u).
\]
For $\mathbf a=(a_1,\ldots,a_m)^T\in\ZZ^m,$ we write
$X_u(\mathbf a)=X_u(\sum_{i=1}^m a_i e_{i;u}^*).$ The matrix
of $\Lambda$ with respect to this dual basis is $\Lambda_u.$
Denote by $\mathbf b_{k;u}$ the $k$th column of $\widetilde B_u$
and by $v_{k;u}$ the corresponding element of $M.$ Following
the notation of~\citep{FPY}, we set
\[
 \widehat Y_{k;u}=X_u(\mathbf b_{k;u})=X_u(v_{k;u})=x^{v_k},
\]
where we omit $u$ in the last expression. In this notation, the
element attached to the $k$th initial incoming wall is
$\Phi_k(x^{v_k})=\Phi_k(\widehat Y_{k;u}).$

\begin{definition*}
For a forward edge $u\xrightarrow{k}u'$, let
$\phi_{k;u;+}\colon\mathcal F_{u'}\to\mathcal F_u$ be the
$k(t)$-algebra isomorphism given by
\[
 \phi_{k;u;+}(X_{u'}(\mathbf a))=X_u(E_{k,+}\mathbf a),
 \qquad \mathbf a\in\ZZ^m.
\]
The mutation in direction $k$ is defined by the pullback
\[
 \mu_{k;u}^*
 =\Ad_{\Phi_k(\widehat Y_{k;u})^{-1}}\circ\phi_{k;u;+}
 \colon\mathcal F_{u'}\longrightarrow\mathcal F_u.
\]
We call $\phi_{k;u;+}$ and $\Ad_{\Phi_k(\widehat Y_{k;u})^{-1}}$
the \emph{tropical part} and the \emph{non-tropical part} of
$\mu_{k;u}^*$, respectively. When the vertex $u$ is clear,
we write $\mu_k^*$ and $\widehat Y_k$ for $\mu_{k;u}^*$ and
$\widehat Y_{k;u}$, respectively.
\end{definition*}

This is the Fock--Goncharov decomposition of mutation
\citep[Proposition~3.3 and Remark~3.4]{FPY} in the formal coefficient setting of~\citep[Definition~8.2 and Proposition~10.3]{yeyang}.
Since $E_{k,+}$ is the change-of-basis matrix, the tropical
part preserves the exponent in the fixed lattice $M$. The map $T_{k,S}$ in
Corollary~\ref{cor:theta-mutation} acts on the labels of theta
functions.

In the above definition, $\Ad_{\Phi_k(\widehat Y_{k;u})^{-1}}$
denotes the rational wall-crossing automorphism of $\mathcal F_u.$
Indeed, we cross $e_k^\perp$ from $H_{k,-}$ to $H_{k,+},$ so
the crossing sign is $-1.$ Its action on $X_u(m)$ is given by
the right-hand side of \eqref{eq:Delta-normalized-adjoint} with
$i=k$ and $\varepsilon=-1.$ By~\citep[Lemma~8.1]{yeyang}, in the
Ore localization obtained by inverting $P_k(t^c\widehat Y_{k;u}),$
$c\in\ZZ,$ the formal expansion of this rational action agrees
with conjugation by $\Phi_k(x^{v_k})^{-1}.$

By~\citep[Theorem~8.5]{yeyang}, the pullback along the reverse
edge is the inverse of $\mu_{k;u}^*.$ Composing the pullbacks
along the path from $t_0$ to $u,$ we obtain an isomorphism
$\iota_u\colon\mathcal F_u\to\mathcal F_{t_0}$ with $\iota_{t_0}=\id.$ We write $u_0=t_0$ and set
\[
 X_{i;u}=\iota_u(X_u(e_{i;u}^*)),\qquad X_j=X_{j;t_0}.
\]

\begin{definition}
\label{def:scattering-quantum-cluster-algebra}
The ordinary scattering algebra over $k(t)$ is
\[
 \mathcal A_q^{\mathrm{sc}}(S)
 =k(t)\langle X_j^{\pm1}\ (j\in F),
 X_{i;u}\ (i\in I_{\uf},\ u\in\mathbb T_n)\rangle,
\]
and the upper scattering algebra is the intersection
$\mathcal U_q^{\mathrm{sc}}(S)
=\bigcap_{u\in\mathbb T_n}\iota_u(\mathcal T_u)$ inside
$\mathcal F_{t_0}.$
\end{definition}

In~\citep[Definition~8.4]{yeyang}, the ordinary and upper algebras are defined over $R_{\mathbf z}.$ We denote them by $\mathcal A_{q,R_{\mathbf z}}^{\rm ord}$ and $\mathcal U_{q,R_{\mathbf z}},$ respectively. In Definition~\ref{def:scattering-quantum-cluster-algebra}, we extend the coefficients of each torus to $k(t)$ before taking the intersection.

\begin{remark}
\label{thm:scattering-reconstruction}
Let $X_k'$ be the cluster variable obtained from the initial seed by mutation in direction $k.$ By~\citep[Proposition~8.3]{yeyang}, the above pullback gives the exchange relation
\[
 X_k'=\sum_{a=0}^{r_k}z_{k,a}
 X\bigl(-e_k^*+a[v_k]_++(r_k-a)[-v_k]_+\bigr).
\]
Here we take the positive parts with respect to the basis $E_S^*.$

In the conventions of Bai et~al.~\citep{BCDX2018,BCDX2023}, our
seed has extended exchange matrix $\widetilde B R,$ exchange
degrees $d_i=r_i$ and the same skew form $\Lambda.$
Their coefficients $h_{i,s}(t)\in\ZZ[t^{\pm1}]$ satisfy $h_{i,0}(t)=h_{i,r_i}(t)=1$ and $h_{i,s}(t)=h_{i,r_i-s}(t).$ Thus the evaluation
\[
 \ev_{\mathbf h}\colon\ZZ[t^{\pm1},\mathbf z]\longrightarrow
 \ZZ[t^{\pm1}],\qquad t\longmapsto t,\quad
 z_{i,s}\longmapsto h_{i,s}(t)
\]
gives their exchange relation. Extending scalars to $\QQ$ gives
a map $R_{\mathbf z}\to\QQ[t^{\pm1}].$ We apply it to the coefficients of Laurent expansions over $R_{\mathbf z}.$ By~\citep[Theorem~9.2 and Corollary~9.5]{yeyang}, the image of $\mathcal A_{q,R_{\mathbf z}}^{\rm ord}$ is the generalized quantum cluster algebra of Bai et~al.\ over $\QQ[t^{\pm1}]$ with the frozen variables inverted.

The bar involution fixes each $z_{i,s}$ and sends $t$ to $t^{-1}.$ Thus evaluation commutes with bar if and only if $h_{i,s}(t)=h_{i,s}(t^{-1})$ for all $i,s.$ Reciprocity alone does not imply this condition.
\end{remark}

\subsection{Reachable chambers and cluster monomials}
\label{sec:theta}

For each vertex $u\in\mathbb T_n$, we set
\[
 C_u=\mathscr T_u^{-1}(C_u^+),\qquad
 C_u^+=\{m\in M_\RR:\langle e_{i;u},m\rangle\ge0
                       \text{ for }i\in I_{\uf}\},
\]
where we use the inverse tropical maps on the reverse edges.
Let $\boldsymbol\epsilon_1,\ldots,\boldsymbol\epsilon_m$ be the standard basis of $\ZZ^m$ and let $\beta_u\colon\ZZ^m\to M$ be given by $\beta_u(\boldsymbol\epsilon_i)=e_{i;u}^*$. By the proof
of~\citep[Proposition~8.8]{yeyang}, the restriction of
$\mathscr T_u^{-1}\circ\beta_u$ to the positive chamber is linear.
Denote its integral linear extension by $G_u$ and set
\[
 g_{i;u}:=G_u(\boldsymbol\epsilon_i),\qquad
 L_F:=\sum_{j\in F}\RR e_{j;u_0}^*.
\]
By~\citep[Lemma~8.9]{yeyang}, the coordinates of $g_{i;u}$ with
respect to the initial dual basis give the extended generalized
$g$-vector of $X_{i;u}.$

\begin{proposition}[{\citep[Proposition~8.8]{yeyang}}]
\label{prop:cluster-complex}
The cones \(C_u\) and their faces form a rational fan with lineality
space \(L_F.\) The quotient fan is simplicial and unimodular. The
maximal cones of the original fan are the closures of the reachable
chambers of the quantum scattering diagram. Moreover,
\[
 C_u=\sum_{i\in I_{\uf}}\RR_{\geq0}g_{i;u}+L_F.
\]
\end{proposition}
Note that different vertices may give the same cone. Moreover,
a chamber of the scattering diagram need not be reachable.

\begin{lemma}
\label{lem:monomial-theta}
Let $Q$ be a generic point in the interior of $C_u$ and let
$p\in C_u\cap M$. Then $\vartheta^q_{p,Q}=X(p)$.
\end{lemma}
\begin{proof}
By the proof of~\citep[Proposition~8.8]{yeyang}, each successive
tropical map is linear on the closure of the corresponding
chamber. Hence the same linear map applies to $Q$ and $p$, even
if $p$ lies on a face of $C_u$. By
Corollary~\ref{cor:theta-mutation}, it suffices to prove the
identity in the positive chamber at $u$, with label $\mathscr T_u p$.
This is precisely~\citep[Lemma~8.11]{yeyang}.
\end{proof}

\begin{theorem}[{ \citep[Theorems~8.13--8.14]{yeyang}}]
\label{thm:variables-theta}
\label{cor:cluster-monomials}
Let $Q_0$ be a generic point in the initial positive chamber.
For any $\mathbf a\in\ZZ_{\geq0}^n\times\ZZ^{m-n}$, we have
\[
 \iota_u\bigl(X_u(\mathbf a)\bigr)
 =\vartheta^q_{G_u\mathbf a,Q_0}.
\]
In particular, $X_{i;u}=\vartheta^q_{g_{i;u},Q_0}$.
Every such based cluster monomial is a Laurent polynomial over
$R_{\mathbf z}$ in the cluster variables of any reachable seed.
\end{theorem}
The use of based monomials determines the power of $t$ in the
first equality. We shall use the Laurent phenomenon over
$R_{\mathbf z}$ when we freeze a variable or specialize $t$.

\section{Specialization of quantum theta functions}
\label{sec:integral-specialization}

In this section, we prove Theorem~C. For a single quantum theta
function, the specialization at $t=1$ and the equality of supports
were proved in~\citep[Proposition~6.13 and Lemma~8.10]{yeyang}.
We consider the structure constants in the product of two quantum
theta functions. The positive expressions in~\citep[Corollary~6.15]{yeyang}
involve the roots of the exchange polynomials. To obtain coefficients
in $R_{\mathbf z}$, we first collect all contributions to a given
label and then impose the reciprocal relations. We shall use the
same argument for the triangular basis in
Section~\ref{sec:rank-two-direct}.

\subsection{The universal reciprocal splitting algebra}

Until we evaluate the $q_{ij}$ in $K$, we regard them as
independent indeterminates. For each $i$, set
\[
 \mathscr S_i
 :=\QQ[q_{i1}^{\pm1},\ldots,q_{ir_i}^{\pm1}],
 \qquad
 \Gamma_i:=S_{r_i},
\]
where $\Gamma_i$ acts on $\mathscr S_i$ by permuting the variables
$q_{i1},\ldots,q_{ir_i}$. Denote by $e_{i,s}$ the $s$th elementary
symmetric polynomial in these variables. Let $J_i$ be the ideal of
$\mathscr S_i^{\Gamma_i}$ given by
\[
 J_i:=
 (e_{i,r_i}-1,\ e_{i,s}-e_{i,r_i-s}\ (1\leq s<r_i)).
\]
We define
\[
 \mathscr A_{\mathrm{rec},i}:=\mathscr S_i/J_i\mathscr S_i,
 \qquad
 \mathscr A_{\mathrm{rec}}
 :=\bigotimes_{i=1}^n\mathscr A_{\mathrm{rec},i},
 \qquad
 \Gamma:=\prod_{i=1}^n\Gamma_i.
\]
We call $\mathscr A_{\mathrm{rec}}$ the universal reciprocal
splitting algebra. It may have several components, which are
permuted by $\Gamma$.

\begin{lemma}
\label{lem:universal-reciprocal-invariants}
There is a canonical isomorphism
\[
 \mathscr A_{\mathrm{rec}}^\Gamma
 \xrightarrow{\ \sim\ }R_{\mathbf z}^{\mathrm{cl}},
 \qquad
 [e_{i,s}]\longmapsto z_{i,s}
 \quad
 (1\leq s\leq\lfloor r_i/2\rfloor).
\]
Evaluation at the chosen roots induces a homomorphism
\(\mathscr A_{\mathrm{rec}}\to K\) whose restriction to the
invariant subring is the inclusion \(R_{\mathbf z}^{\mathrm{cl}}\subset K.\)
\end{lemma}

\begin{proof}
We first fix $i$. By the fundamental theorem of symmetric
polynomials, after inverting the product of the variables we have
\[
 \mathscr S_i^{\Gamma_i}
 =\QQ[e_{i,1},\ldots,e_{i,r_i-1},e_{i,r_i}^{\pm1}].
\]
Since averaging over $\Gamma_i$ is $\mathscr S_i^{\Gamma_i}$-linear,
we have $J_i\mathscr S_i\cap\mathscr S_i^{\Gamma_i}=J_i$. It follows
that
\[
 (\mathscr S_i/J_i\mathscr S_i)^{\Gamma_i}
 =\mathscr S_i^{\Gamma_i}/J_i
 =\QQ[e_{i,1},\ldots,e_{i,\lfloor r_i/2\rfloor}].
\]
Taking the tensor product over all $i$ gives the desired
isomorphism. The last assertion follows from the factorization
of $P_i(Y)$ in $K[Y]$.
\end{proof}

\begin{lemma}
\label{lem:positive-invariant-specialization}
Let \(0\ne C\in\ZZ_{\ge0}[t^{\pm1},q_{ij}^{\pm1}]\).
Then \([C(1,\mathbf q)]\ne0\) in \(\mathscr A_{\mathrm{rec}}\).
If \([C]\) is \(\Gamma\)-invariant, its value at \(t=1\) is nonzero
in \(R_{\mathbf z}^{\mathrm{cl}}\), and hence in \(k\) and \(K\).
\end{lemma}

\begin{proof}
Since $\binom{r_i}s=\binom{r_i}{r_i-s}$, the substitution
$q_{ij}=1$ for all $i,j$ satisfies the reciprocal relations.
It therefore induces a homomorphism
$\mathscr A_{\mathrm{rec}}\to\QQ$ sending $[C(1,\mathbf q)]$ to
$C(1,\mathbf1)>0$. This proves the first assertion. If $[C]$ is
$\Gamma$-invariant, the second assertion follows from
Lemma~\ref{lem:universal-reciprocal-invariants}.
\end{proof}

\begin{remark}
A root-positive expression may have negative coefficients when
written as a polynomial in the $z_{i,s}$. For example, if
$q_1q_2=1$ and $q_1+q_2=z$, then $q_1^2+q_2^2=z^2-2$
(see~\citep[Remark~4.15]{yeyang}). The preceding lemma gives
nonvanishing in the formal reciprocal coefficient ring.
\end{remark}

\subsection{Truncated actions and aggregate coefficients}
\label{subsec:aggregate-actions}

By~\citep[Lemmas~6.1--6.2]{yeyang}, the $v_i$ are linearly
independent and $\Lambda(v_i,-)\ne0$ for each $i$. Thus we may
apply~\citep[Corollary~4.19]{yeyang} with independent variables
$q_{ij}$ and $p_i=\sum_j q_{ij}$. Since the projection preserves
the order of a lifted degree~\citep[Lemma~4.2]{yeyang}, the
resulting positive representative has only finitely many
nontrivial walls at each order. Evaluating the $q_{ij}$ in $K$
gives the factorization in Theorem~\ref{thm:seed-positive}.

Write $\mathscr S=\bigotimes_i\mathscr S_i$ and
$\mathbf q^\alpha=\prod_{i,j}q_{ij}^{\alpha_{ij}}$. An elementary
factor of degree $v\in M_{S,0}^+$ has the form
\[
 F_{a,\alpha,v}
 =\Psi_t((-1)^at^a\mathbf q^\alpha X(v))^{(-1)^a},
\]
where $a\in\ZZ$ and $\alpha$ denotes the multidegree in the
root variables. Let $c=\Lambda(v,m)$. If $c\ne0$, the signed
substitution and the adjoint formula of~\citep[Section~2.4]{yeyang}
give
\begin{equation}\label{eq:universal-matched-E-action}
 \Ad_{F_{a,\alpha,v}^{\varepsilon}}(X(m))
 =X(m)\prod_{j=1}^{|c|}
 \left(1+(-1)^at^{a+\sgn(c)(2j-1)}
                \mathbf q^\alpha X(v)\right)^{\varepsilon(-1)^a\sgn(c)} .
\end{equation}
If $c=0$, the action fixes $X(m)$. In either orientation, every
coefficient in the expansion of the right-hand side belongs to
$\mathscr S[t^{\pm1}]$. In the matched orientation $\varepsilon c>0$,
each factor has the form $1+Z$ or $(1-Z)^{-1}$, where $Z$ is the
product of a Laurent monomial in the coefficients and $X(v)$.

Several elementary factors may contribute to the coefficient of
the same monomial. We call the sum of all contributions to a
fixed exponent or label the \emph{aggregate coefficient}.

\begin{lemma}
\label{lem:root-relabeling-invariance}
At each order the aggregate coefficients of the local wall actions,
the coefficients of theta functions and the theta multiplication
constants are invariant under $\Gamma$.
\end{lemma}
\begin{proof}
A permutation of the roots in any one block leaves the corresponding
incoming wall element unchanged. By the uniqueness of the consistent
completion over the field of fractions of $\mathscr S[t^{\pm1}]$
\citep[Theorem~2.5]{yeyang}, we obtain an equivalent diagram.
Since the coefficients of the truncated actions belong to
$\mathscr S[t^{\pm1}]$, the actions already agree over this ring.

Equivalent diagrams give the same local wall-crossing actions
and the same theta functions. The invariance of the structure
constants now follows from the uniqueness of the pointed theta
expansion. Note that a permutation of the roots may permute the
individual elementary factors.
\end{proof}

\begin{proposition}
\label{prop:universal-positive-model}
The actions over the free roots induce consistent truncated actions
over $\mathscr A_{\mathrm{rec}}[t^{\pm1}]$. The coefficients of
the matched local actions, the coefficients of theta functions
and the theta multiplication constants define invariant classes
admitting nonnegative Laurent representatives.
\end{proposition}
\begin{proof}
We use the positive expressions in the proofs of
\citep[Proposition~6.13 and Corollary~6.15]{yeyang} before
evaluating the roots. Indeed, both the matched actions in
\eqref{eq:universal-matched-E-action} and the broken-line product
formula of~\citep[Proposition~3.3]{DM} apply to the consistent
diagram with independent roots. At each order, only finitely many
terms occur. By Lemma~\ref{lem:root-relabeling-invariance}, the
sum of the terms with a given exponent or label is invariant
under $\Gamma$.

The actions and their inverses have coefficients in
$\mathscr S[t^{\pm1}]$. Hence the consistency identities still
hold after passing to $\mathscr A_{\mathrm{rec}}[t^{\pm1}]$.
The above sums give nonnegative Laurent representatives of the
invariant classes. Evaluating the roots in $K$ gives the prescribed
incoming actions. By uniqueness of the consistent completion, the
resulting diagram is equivalent to $\mathfrak D_S$.
\end{proof}

For the change of coefficients in the normalized scattering
diagram, see~\citep[Lemma~3.3]{yeyang}. For the evaluation at
prescribed Laurent polynomials $h_{i,s}(t)$, see
\citep[Lemma~9.1 and Theorem~9.2]{yeyang}. The following proposition
also applies to the structure constants of theta multiplication
under any change of scalars from $\mathscr A_{\mathrm{rec}}[t^{\pm1}]$.

\begin{proposition}
\label{prop:aggregate-coefficient-extraction}
Let $v\in\mathsf P_S$. Consider the coefficient of $X(m+v)$
in a local wall action on $X(m)$, the coefficient of $X(p+v)$
in $\vartheta^q_{p,Q}$, or the coefficient of
$\vartheta^q_{p_1+p_2+v,Q}$ in
$\vartheta^q_{p_1,Q}\vartheta^q_{p_2,Q}$. Then the following
assertions hold.
\begin{enumerate}[label=\textup{(\roman*)}]
\item The coefficient stabilizes once $N\ge\ord(v)$.
\item Taking its aggregate value commutes with base change in the
coefficient ring.
\item Equivalent representatives give the same aggregate value.
\item In the universal model the stable class is $\Gamma$-invariant
and has a nonnegative Laurent representative. For a local wall
action we require the matched orientation in the nonnegativity
assertion.
\end{enumerate}
\end{proposition}
\begin{proof}
All increments belong to $\mathsf P_S$. Since the order is
additive, each increment contributing to $v$ has order at most
$\ord(v)$. Up to this order, only finitely many ordered products
occur. Hence the coefficient is a finite sum of products, and
increasing $N$ beyond $\ord(v)$ leaves it unchanged. The same
finite sum computes the coefficient after a change of scalars.
This proves (i) and (ii).

Equivalent diagrams give the same local actions and theta sums.
The change of basis remains unitriangular after base change, so
the multiplication constants also agree. This proves (iii).
Assertion (iv) follows from
Proposition~\ref{prop:universal-positive-model}.
\end{proof}

\subsection{Classical specialization and equality of supports}
\label{sec:quantum-theta-basis}

We first recall two results on specialization at $t=1$. Since a
wall element may have a pole at $t=1$, we specialize its adjoint
action.

\begin{proposition}[{\citep[Remarks~5.2--5.3 and Lemma~7.9]{yeyang}}]
\label{prop:regular-wall-automorphism}
At each order the adjoint actions of the positive representative
are regular at $t=1$. The specialized path-ordered actions are
independent of the choice of representative. For an incoming wall
we have
\[
 \spcl\!\left(\Ad_{\Phi_i(x^{v_i})^\varepsilon}(x^m)\right)
 =x^mP_i(x^{v_i})^{\varepsilon\langle e_i,m\rangle}.
\]
\end{proposition}

\begin{proposition}[{\citep[Lemma~7.9]{yeyang}}]
\label{prop:classical-diagram-specialization}
The specialization of the regular actions at $t=1$ represents the
classical generalized cluster scattering class $\mathfrak D_{\mathrm{cl}}$
with incoming functions $P_i(x^{v_i})$. At each order its essential
support coincides with that of the quantum diagram.
\end{proposition}
At a given order, the essential support is the closure of the
codimension-one wall germs on which the truncated local action is
nontrivial. By~\citep[Lemma~7.9]{yeyang}, specialization preserves
the first nonzero order of a local product. This gives the equality
of essential supports at each order.

For a series supported in $p+\mathsf P_S$, we use $\bmod {>}N$
to denote its truncation to increments of order at most $N.$
By~\citep[Lemma~8.10]{yeyang}, for any generic endpoint $Q$ and
any $p\in M,$ we have
\[
 \spcl\bigl(\vartheta^q_{p,Q}\bmod {>}N\bigr)
 =\vartheta^{\mathrm{cl}}_{p,Q}\bmod {>}N.
\]
The same lemma gives the equality of monomial supports in
independent reciprocal-root coordinates. Since $R_{\mathbf z}^{\rm cl}$
embeds into the reciprocal-root field by the proof
of~\citep[Lemma~7.9]{yeyang}, the equality also holds over
$R_{\mathbf z}^{\rm cl}.$

\begin{theorem}
\label{thm:theta-specialization}
For a fixed generic endpoint $Q$, the structure constants for the
multiplication of quantum theta functions specialize at $t=1$ to
the corresponding classical structure constants.
\end{theorem}
\begin{proof}
We truncate the product in Corollary~\ref{cor:positive-structure}
at order $N$ in $p_1+p_2+\mathsf P_S$. By~\citep[Proposition~6.13]{yeyang},
the transition matrix from theta functions to monomials is finite
and unitriangular over $R_{\mathbf z}$. Hence its inverse specializes
to the inverse of the classical transition matrix. On the other
hand, by~\citep[Lemma~8.10]{yeyang}, the two factors specialize to
the corresponding classical theta functions. Since all powers of
$t$ in the torus multiplication specialize to $1$, the coefficients
in the resulting expansion are the classical structure constants
up to order $N$. The assertion follows by taking $N$ sufficiently
large for each fixed label.
\end{proof}

To compare the supports, write
\[
 \vartheta^q_{p,Q}
 =X(p)+\sum_{v\in M_{S,0}^+}c^q_{p,v}X(p+v)
\]
and denote the corresponding classical coefficient by
$c^{\mathrm{cl}}_{p,v}.$ Denote by $\alpha_q(p_1,p_2;p)$ and
$\alpha_{\mathrm{cl}}(p_1,p_2;p)$ the quantum and classical
structure constants, respectively. To prove Theorem~C, it remains
to show that a nonzero structure constant does not vanish at
$t=1.$

\begin{lemma}
\label{lem:aggregate-coefficient-descent}
Every theta structure constant belongs to $R_{\mathbf z}$ and
is nonzero if and only if its value at $t=1$ is nonzero.
\end{lemma}
\begin{proof}
By Proposition~\ref{prop:aggregate-coefficient-extraction}, each
structure constant is obtained by evaluating a $\Gamma$-invariant
class with a nonnegative Laurent representative. Since $\Gamma$
fixes $t$, it follows from
Lemma~\ref{lem:universal-reciprocal-invariants} that
\begin{equation}\label{eq:invariant-Laurent-coefficient-ring}
 (\mathscr A_{\mathrm{rec}}[t^{\pm1}])^\Gamma=R_{\mathbf z}.
\end{equation}
On this invariant subring, evaluation at the chosen roots is the
inclusion $R_{\mathbf z}\hookrightarrow K[t^{\pm1}]$. This proves
the first assertion. If the structure constant is nonzero, so is
its Laurent representative. By
Lemma~\ref{lem:positive-invariant-specialization}, its class
remains nonzero at $t=1$. The converse is clear.
\end{proof}

Combining the above results, we obtain the following theorem.

\begin{theorem}
\label{prop:quantum-coefficients-survive}
The Laurent coefficients of each quantum theta function and the
theta structure constants lie in $R_{\mathbf z}$. They specialize
at $t=1$ to their classical counterparts, with
\[
 c^q_{p,v}\ne0\iff c^{\mathrm{cl}}_{p,v}\ne0,
 \qquad
 \alpha_q(p_1,p_2;p)\ne0\iff
 \alpha_{\mathrm{cl}}(p_1,p_2;p)\ne0.
\]
In particular,
\[
 \supp(\vartheta^q_{p,Q})=\supp(\vartheta^{\mathrm{cl}}_{p,Q}).
\]
\end{theorem}
\begin{proof}
The assertion for the monomial coefficients follows
from~\citep[Proposition~6.13 and Lemma~8.10]{yeyang}. For the
structure constants, the specialization follows from
Theorem~\ref{thm:theta-specialization} and the equality of supports
from Lemma~\ref{lem:aggregate-coefficient-descent}. This completes
the proof of Theorem~C.
\end{proof}

\subsection{Specialization of the exchange coefficients}
\label{subsec:middle-specialization}

We now consider the effect of specializing the $z_{i,s}$. By the
support of a theta product we mean the set of labels with nonzero
structure constants in its theta expansion. As before, the frozen
variables are invertible.

\begin{theorem}\label{thm:positive-evals}
Let $\mathbf z\mapsto\mathbf a$ be an evaluation of the independent
middle coefficients at nonnegative real numbers. Under
Assumption~\ref{ass:DM-type-normalization}, the following conditions
are equivalent.
\begin{enumerate}[label=\textup{(\roman*)}]
\item Every $a_{i,s}$ is strictly positive.
\item All theta products retain their support with $t$ formal.
\item All theta products retain their support at $t=1$.
\item The products $X_i X_i'$ retain their support with $t$ formal.
\end{enumerate}
At $t=1$ the equivalence of \textup{(i)} and \textup{(iii)} also
holds for skew-symmetrizable data. All four conditions are equivalent
for unequal compatibility integers whenever the quantum theta
constants specialize at $t=1$ with the support comparison of
Theorem~\ref{prop:quantum-coefficients-survive}.
\end{theorem}
\begin{proof}
Suppose that \textup{(i)} holds. By Burcroff, Lee and
Mou~\citep[Theorem~1.7(2),(3)]{blmpositivity}, the classical theta
coefficients and structure constants are polynomials with
nonnegative coefficients in the exchange parameters. Identifying
the parameters according to the reciprocal relations preserves
nonnegativity. Thus every nonzero classical structure constant
remains nonzero at $\mathbf z=\mathbf a$. This proves \textup{(iii)}
and also applies to skew-symmetrizable seeds.

By Theorem~\ref{prop:quantum-coefficients-survive}, a nonzero
quantum structure constant has a nonzero specialization at $t=1$.
By the preceding argument, this specialization remains nonzero
at $\mathbf z=\mathbf a$. Hence the evaluated Laurent polynomial
in $t$ is nonzero. This proves \textup{(ii)}, which implies
\textup{(iv)}.

Conversely, fix $i\in I_{\uf}$ and set $m_s=r_i[-v_i]_++s v_i$.
By the exchange relation in Remark~\ref{thm:scattering-reconstruction}
and Lemma~\ref{lem:monomial-theta} applied in the positive chamber,
we have
\[
 X_i X_i'=\sum_{s=0}^{r_i}t^{\Lambda(e_i^*,m_s)}
                    z_{i,s}\vartheta^q_{m_s}.
\]
Indeed, the $m_s$ have nonnegative mutable coordinates and are
pairwise distinct since $v_i\ne0$. If $a_{i,s}=0$, the label
$m_s$ disappears from this product, both for formal $t$ and at
$t=1$. Thus each of \textup{(iii)} and \textup{(iv)} implies
\textup{(i)}. The same argument gives necessity in the classical
case and for unequal compatibility integers.
\end{proof}

The same argument applies to monomial supports and to evaluations
$z_{i,s}=a_{i,s}(t)$ regular at $t=1$ with $a_{i,s}(1)>0$.
More generally, consider a scalar evaluation in characteristic
zero. Write a nonzero structure constant as $\sum_j t^j A_j(\mathbf z)$.
For formal $t$, it vanishes precisely at the common zeros of the
$A_j$. At $t=1$, it vanishes precisely at the zeros of $\sum_j A_j$.
By Theorem~\ref{prop:quantum-coefficients-survive}, these exceptional
sets form a countable family of proper algebraic sets. In particular,
algebraically independent values preserve all supports.

\subsection{Lifting a Laurent theta basis in one chart}

Fix a chart and a generic endpoint $Q$. Let
$\Theta_{\mathrm{cl}}\subset M$ be a set such that
$\{\vartheta^{\mathrm{cl}}_{p,Q}:p\in\Theta_{\mathrm{cl}}\}$
is a basis of a classical $k$-subalgebra
$\mathcal A_{\mathrm{cl}}^{\Theta_{\mathrm{cl}}}(Q)$. Suppose
that each basis element is a Laurent polynomial in this chart.
We do not assume that $\Theta_{\mathrm{cl}}$ is finite. Set
\[
 \mathcal A_{\mathbf z}^{\Theta_{\mathrm{cl}}}(Q)
 :=\bigoplus_{p\in\Theta_{\mathrm{cl}}}
       R_{\mathbf z}\vartheta^q_{p,Q},
 \qquad
 \mathcal A_q^{\Theta_{\mathrm{cl}}}(Q)
 :=k(t)\langle\vartheta^q_{p,Q}:p\in\Theta_{\mathrm{cl}}\rangle.
\]
We shall show that the sum in the first expression is direct
and that it is closed under multiplication.

\begin{theorem}
\label{thm:classical-basis-lifts}
The quantum theta functions indexed by $\Theta_{\mathrm{cl}}$ are
Laurent in this chart. They form an $R_{\mathbf z}$-basis of a
subalgebra whose scalar extension to $k(t)$ is
$\mathcal A_q^{\Theta_{\mathrm{cl}}}(Q)$.
Specialization induces an isomorphism
\[
 \mathcal A_{\mathbf z}^{\Theta_{\mathrm{cl}}}(Q)
 /(t-1)\mathcal A_{\mathbf z}^{\Theta_{\mathrm{cl}}}(Q)
 \xrightarrow{\ \sim\ }
 \bigoplus_{p\in\Theta_{\mathrm{cl}}}
 R_{\mathbf z}^{\mathrm{cl}}\vartheta^{\mathrm{cl}}_{p,Q}.
\]
\end{theorem}
\begin{proof}
By Theorem~\ref{prop:quantum-coefficients-survive}, each quantum
theta function in question has the same monomial support as its
classical counterpart. Hence it is a Laurent polynomial in the
given chart.

Let $p_1,p_2\in\Theta_{\mathrm{cl}}$. By assumption, the product
$\vartheta^{\mathrm{cl}}_{p_1,Q}\vartheta^{\mathrm{cl}}_{p_2,Q}$
is a finite linear combination of classical theta functions with
labels in $\Theta_{\mathrm{cl}}$. By uniqueness, this is also its
formal theta expansion. Applying
Theorem~\ref{prop:quantum-coefficients-survive} to the structure
constants, we see that the same finite set of labels occurs in the
quantum product and that all coefficients belong to $R_{\mathbf z}$.
Thus the $R_{\mathbf z}$-span is closed under multiplication.

To prove linear independence, suppose that there is a nontrivial
finite linear relation. Among the labels with nonzero coefficient,
choose a minimal one, say $p$, with respect to the order defined
by $\mathsf P_S$. By pointedness, $X(p)$ occurs in
$\vartheta^q_{p,Q}$ with coefficient $1$ and does not occur in any
other summand. Comparing the coefficients of $X(p)$ gives a
contradiction. This argument works over both $R_{\mathbf z}$ and
$k(t)$.

Finally, by Theorem~\ref{thm:theta-specialization}, specialization
at $t=1$ induces an algebra homomorphism to the indicated classical
span. It sends the quantum basis elements to the corresponding
classical basis elements. Hence reduction modulo $t-1$ gives the
desired isomorphism. Extending scalars to $k(t)$ gives
$\mathcal A_q^{\Theta_{\mathrm{cl}}}(Q).$
\end{proof}

This extends the argument of Davison and Mandel~\citep[Lemma~3.15]{DM}
to a Laurent chart over the formal reciprocal coefficient ring.
We next consider theta functions which are Laurent in every seed.
Set
\[
 \Theta_{\mathrm{cl}}^{\mathrm{mid}}
 :=\{p:\vartheta_p^{\mathrm{cl}}\text{ is Laurent in every seed}\},
 \qquad
 \Theta_q^{\mathrm{mid}}
 :=\{p:\vartheta_p^q\text{ is Laurent in every seed}\}.
\]
Here we identify the labels in different charts by the tropical
mutation maps.

\begin{corollary}
\label{prop:middle-sets-equal}
\[
 \Theta_q^{\mathrm{mid}}=\Theta_{\mathrm{cl}}^{\mathrm{mid}}.
\]
\end{corollary}
\begin{proof}
By~\citep[Lemma~8.10]{yeyang}, the two monomial supports coincide
in each seed. Hence one is finite in every seed if and only if
the other is.
\end{proof}

\section{The upper algebra and the theta basis in the acyclic case}
\label{sec:acyclic-upper-equality}

In this section, we prove Theorem~B. We first show that each
theta function occurring with nonzero coefficient in a product
of middle theta functions is again a middle theta function.
For an acyclic seed, we construct such a product for each
$p\in M$. We then determine a set of generators of the upper algebra.

\subsection{A criterion for theta functions to be Laurent polynomials}
\label{sec:full-lattice-criterion}

Write $M=M_{\uf}\oplus M_F$ according to the mutable and frozen
indices. For any $f\in M_F$, we have $\Lambda(v_i,f)=0$ for
each $i\in I_{\uf}$. We claim that
\begin{equation}\label{eq:frozen-theta-factorization}
 \vartheta^q_{p+f,Q}
 =t^{-\Lambda(f,p)}X(f)\vartheta^q_{p,Q}
 \qquad(p\in M).
\end{equation}
Indeed, the supports of the incoming walls are invariant under
translation by $M_{F,\RR}$. The same holds for the joints and
the walls added at each order. Hence the map
$\gamma(s)\mapsto\gamma(s)-sf$ gives a bijection between the
broken lines with initial exponents $p$ and $p+f$ ending at $Q$.
It adds $f$ to each exponent and preserves the wall crossings
and their coefficients. Since $\Lambda(f,v_i)=0$, the factor
$t^{-\Lambda(f,p)}$ accounts for the multiplication by $X(f)$.

Fix a generic point $Q$ in the initial chamber. Denote by
$\mathcal T_{S,k(t)}^{\rm bd}$ the ring $\mathcal T_S^{\rm bd}$
with coefficients in $k(t)$. We take the theta expansion on
each sector as in~\citep[Proposition~6.13]{yeyang}. Recall that
$p\in\Theta_q^{\rm mid}$ if and only if $\vartheta_p^q$ is a
Laurent polynomial in every seed, where the labels are identified
by tropical mutation. Put
\[
  \mathcal A_q^{\mathrm{mid}}
  :=\bigoplus_{p\in\Theta_q^{\mathrm{mid}}}
      k(t)\,\vartheta^q_{p,Q}.
\]
We also consider the $k(t)$-linear span of all theta functions
\[
  \mathcal A_q^{\Theta}
  :=\bigoplus_{p\in M}k(t)\,\vartheta^q_{p,Q}
  \subset\mathcal T_{S,k(t)}^{\rm bd}.
\]
If every product of two theta functions has a finite theta expansion,
this span is the canonical algebra \(\mathcal A_q^{\mathrm{can}}\).
Put $\mathcal A_q^{\rm ord}=\mathcal A_q^{\rm sc}(S)$ and
$\mathcal U_q=\mathcal U_q^{\rm sc}(S)$ as in
Definition~\ref{def:scattering-quantum-cluster-algebra}.
For $a_1,\ldots,a_s\in M$ set
\[
 H=\vartheta^q_{a_1,Q}\cdots\vartheta^q_{a_s,Q},\qquad
 p=\sum_i a_i,\qquad
 \kappa=\sum_{i<j}\Lambda(a_i,a_j).
\]

\begin{lemma}
\label{lem:finite-Laurent-positive-theta-product}
Suppose that each factor of \(H\) is a Laurent polynomial. Then
the theta expansion of \(H\) is finite and the coefficient of
\(\vartheta^q_{p,Q}\) is \(t^\kappa\). Moreover, the monomial support
of each nonzero summand is contained in \(\operatorname{Supp}(H)\).
\end{lemma}

\begin{proof}
By applying Corollary~\ref{cor:positive-structure} successively, we have
\[
 H=\sum_{a\in p+\mathsf P_S}c_a\vartheta^q_{a,Q}.
\]
Only finitely many terms occur at each order. Since only the
leading terms of the factors contribute to \(X(p)\), we obtain
\(c_p=t^\kappa\) by comparing the coefficients of \(X(p)\).

By Proposition~\ref{prop:universal-positive-model} and
Lemma~\ref{lem:root-relabeling-invariance}, both the \(c_a\) and the
monomial coefficients of the theta functions are invariant classes
with representatives in \(\ZZ_{\geq0}[t^{\pm1},q_{ij}^{\pm1}]\).
For the \(c_a\), we apply the product formula successively,
since multiplication of based monomials contributes only a power of \(t\).

Fix \(m\in M\). The coefficient of \(X(m)\) in \(H\) is a finite
sum of terms \(c_a[X(m)]\vartheta^q_{a,Q}\). If one of these terms
is nonzero, then the sum of their nonnegative representatives is
nonzero. By Lemma~\ref{lem:positive-invariant-specialization}, its
image in \(k(t)\) is also nonzero. It follows that
\[
 c_a\ne0\quad\Longrightarrow\quad
 \operatorname{Supp}(\vartheta^q_{a,Q})
 \subseteq\operatorname{Supp}(H).
\]
In particular, \(a\in\operatorname{Supp}(H)\) whenever \(c_a\ne0\),
since \(X(a)\) is the leading monomial of \(\vartheta^q_{a,Q}\).
Since \(\operatorname{Supp}(H)\) is finite, the assertion follows.
\end{proof}

It follows that the theta functions which are Laurent polynomials
in a given chart span an algebra and that their labels are closed
under addition. We now consider all the charts simultaneously.

\begin{lemma}
\label{lem:global-positive-theta-summands}
Let $H$ be an ordered product of middle theta functions. Then
$H$ has a finite theta expansion whose coefficients are independent
of the seed under tropical relabeling. Moreover, if the coefficient
of $\vartheta_b^q$ is nonzero, then $b\in\Theta_q^{\mathrm{mid}}$
and, for each seed $u$,
\begin{equation}\label{eq:global-summand-support-containment}
 \operatorname{Supp}_u(\vartheta^q_{\mathscr T_u(b)})
 \subseteq\operatorname{Supp}_u(H).
\end{equation}
\end{lemma}

\begin{proof}
By Lemma~\ref{lem:finite-Laurent-positive-theta-product}, the
expansion is finite in each chart. For two factors, the assertion
on the coefficients follows from Section~\ref{sec:mutation}.
Induction on the number of factors gives the same finite sums of
products of structure constants in every chart. Applying the lemma
in each chart, we obtain \eqref{eq:global-summand-support-containment}.
In particular, $\vartheta_b^q$ is a Laurent polynomial in every seed.
\end{proof}

\begin{proposition}
\label{prop:standard-theta-inclusions}
The middle theta span is an algebra, and
\[
 \mathcal A_q^{\mathrm{ord}}
 \subseteq\mathcal A_q^{\mathrm{mid}}
 \subseteq\mathcal U_q.
\]
\end{proposition}

\begin{proof}
By Lemma~\ref{lem:global-positive-theta-summands},
$\mathcal A_q^{\mathrm{mid}}$ is an algebra. The first inclusion
follows from Theorem~\ref{thm:variables-theta}.

To prove the second inclusion, it suffices to compare the Laurent
expressions of a middle theta function in two adjacent seeds.
For reachable labels this was proved in~\citep[Lemma~8.12]{yeyang}.
For a middle label, both expressions are Laurent polynomials by
definition. By Corollary~\ref{cor:theta-mutation}, the expression
in the second seed, written in the coordinates of the first, is
the theta sum on the negative side of the common facet. As in
the proof of~\citep[Lemma~8.12]{yeyang}, crossing to the positive
side gives the expansion of the rational pullback. By the
injectivity in~\citep[Lemma~8.1]{yeyang}, the two expressions
agree in the fraction skew field.
\end{proof}

\begin{theorem}
\label{thm:full-lattice-finiteness-criterion}
Fix a seed $S_*$ and let $A=\{a_1,\ldots,a_s\}$ be a finite
subset of $\Theta_q^{\mathrm{mid}}$ in the lattice of $S_*$.
Then we have
\begin{equation}\label{eq:finite-label-monoid-inclusion}
 M_F+\sum_{j=1}^s\ZZ_{\ge0}a_j
 \ \subseteq\ \Theta_q^{\mathrm{mid}}.
\end{equation}
In particular, if
\begin{equation}\label{eq:full-lattice-monoid-criterion}
 M=M_F+\sum_{j=1}^s\ZZ_{\ge0}a_j,
\end{equation}
then
\begin{equation}\label{eq:criterion-full-lattice-conclusion}
 \Theta_q^{\mathrm{mid}}=\Theta_{\mathrm{cl}}^{\mathrm{mid}}=M,
 \qquad
 \mathcal A_q^{\mathrm{ord}}
 \subseteq\mathcal A_q^{\mathrm{mid}}
 =\mathcal A_q^{\mathrm{can}}
 \subseteq\mathcal U_q.
\end{equation}
In this case, the theta functions indexed by $M$ form a basis of
the canonical algebra and the product of any two of them has a
finite theta expansion.
\end{theorem}

\begin{proof}
Let $p=f+\sum_j n_j a_j$ with $f\in M_F$ and $n_j\ge0$.
Consider the ordered product
\[
 H_p=X(f)\prod_{j=1}^s(\vartheta^q_{a_j})^{n_j}.
\]
Since $X(f)=\vartheta^q_f$, all the factors are Laurent polynomials
in every seed. By Lemma~\ref{lem:finite-Laurent-positive-theta-product},
the coefficient of $\vartheta^q_p$ in the theta expansion of
$H_p$ at $S_*$ is $t^{\kappa(p)}\ne0$, where
\begin{equation}\label{eq:criterion-weyl-exponent}
 \kappa(p)=\Lambda\Bigl(f,\sum_j n_j a_j\Bigr)
       +\sum_{i<j}n_i n_j\Lambda(a_i,a_j).
\end{equation}
Lemma~\ref{lem:global-positive-theta-summands} therefore gives
$p\in\Theta_q^{\mathrm{mid}}$ and, in every seed $u$,
\[
 \operatorname{Supp}_u(\vartheta^q_{\mathscr T_u(p)})
 \subseteq\operatorname{Supp}_u(H_p).
\]
This proves \eqref{eq:finite-label-monoid-inclusion}. If
\eqref{eq:full-lattice-monoid-criterion} holds, every $p\in M$
admits such a decomposition. By
Theorem~\ref{prop:quantum-coefficients-survive} and
Corollary~\ref{prop:middle-sets-equal}, the classical theta functions
are also Laurent and have the same monomial supports.
The product of any two theta functions now has a finite theta
expansion. Hence Proposition~\ref{prop:standard-theta-inclusions}
gives \eqref{eq:criterion-full-lattice-conclusion}, and pointedness
implies linear independence.
\end{proof}

Note that we only need to decompose $p$ in the seed $S_*$.
Indeed, tropical mutation preserves the coefficient of
$\vartheta_p^q$ in $H_p$, although it need not preserve addition
of labels. The nonnegativity of the $n_j$ is essential here.
Generation of $M/M_F$ as a group would allow negative exponents
in the product $H_p$.

\begin{corollary}
\label{cor:full-lattice-integral-form}
Let $\mathcal T_{u,R_{\mathbf z}}$ denote the seed torus over
$R_{\mathbf z}$.  Under \eqref{eq:full-lattice-monoid-criterion},
\[
 \mathcal A_{\mathbf z}^{\mathrm{full}}
 :=\bigoplus_{p\in M}R_{\mathbf z}\vartheta^q_p
 \ \subseteq\ \bigcap_u\iota_u(\mathcal T_{u,R_{\mathbf z}})
\]
is an algebra that is free over $R_{\mathbf z}$.  Moreover,
\begin{align*}
 \mathcal A_{\mathbf z}^{\mathrm{full}}\otimes_{R_{\mathbf z}}k(t)
   &=\mathcal A_q^{\mathrm{can}},\\
 \mathcal A_{\mathbf z}^{\mathrm{full}}/(t-1)
       \mathcal A_{\mathbf z}^{\mathrm{full}}
   &\simeq\bigoplus_{p\in M}R_{\mathbf z}^{\mathrm{cl}}
                   \vartheta^{\mathrm{cl}}_p.
\end{align*}
It is also free as a left module over the frozen quantum torus,
with theta basis indexed by $M_{\uf}$.
\end{corollary}

\begin{proof}
By Theorem~\ref{thm:full-lattice-finiteness-criterion}, all the
theta functions are Laurent polynomials in every seed and their
products have finite theta expansions. By
Theorem~\ref{prop:quantum-coefficients-survive}, the coefficients
belong to $R_{\mathbf z}$. In a finite linear relation, choose a
minimal label with respect to the $\mathsf P_S$-order. The
corresponding monomial occurs only in the theta function with
this label, with coefficient one. This proves linear independence
both before and after specialization. The two isomorphisms follow
by extension of scalars and Theorem~\ref{thm:theta-specialization},
respectively. The last assertion follows from
\eqref{eq:frozen-theta-factorization}.
\end{proof}

\subsection{Acyclic seeds and effective support bounds}
\label{sec:acyclic-full-lattice}

We now verify the monoid condition for an acyclic seed.
Recall that a seed is said to be \emph{acyclic} if the quiver
of its principal part has no oriented cycles. In this case, we
can number the mutable vertices in such a way that
\begin{equation}\label{eq:acyclic-topological-numbering}
 b_{ji}\le0\qquad(1\le i<j\le n).
\end{equation}
Fix such a seed and numbering. For each mutable vertex $i$, put
\begin{equation}\label{eq:acyclic-first-mutation-labels}
 \begin{split}
 f_i&=r_i\sum_{j\in F}[-b_{ji}]_+e_j^*,\qquad
 a_{ji}=r_i[-b_{ji}]_+\quad(i<j\le n),\\
 g_i&=-e_i^*+\sum_{i<j\le n}a_{ji}e_j^*+f_i=-e_i^*+r_i[-v_i]_+.
 \end{split}
\end{equation}
The exchange relation~\citep[Proposition~8.3]{yeyang}
\[
 X_i'=\sum_{a=0}^{r_i}z_{i,a}
       X(-e_i^*+r_i[-v_i]_++av_i)
\]
has leading term $X(g_i)$.
By~\citep[Theorems~8.13--8.14]{yeyang}, we have
$X_i'=\vartheta^q_{g_i}$ and $X_i=\vartheta^q_{e_i^*}$.
Both are Laurent polynomials over $R_{\mathbf z}$ in every
reachable seed.

\begin{lemma}
\label{lem:acyclic-monoid-decomposition}
Under \eqref{eq:acyclic-topological-numbering}, every
$p=\sum_{i=1}^np_i e_i^*+p_F\in M$ has a unique expression
\begin{equation}\label{eq:acyclic-normal-decomposition}
 p=f+\sum_{i=1}^n u_i e_i^*+\sum_{i=1}^n w_i g_i,
 \qquad f\in M_F,\quad u_i,w_i\in\ZZ_{\ge0},\quad u_iw_i=0.
\end{equation}
In particular,
\[
 M=M_F+\sum_{i=1}^n\ZZ_{\ge0}e_i^*
          +\sum_{i=1}^n\ZZ_{\ge0}g_i.
\]
\end{lemma}

\begin{proof}
Comparing the $i$th coordinates in
\eqref{eq:acyclic-normal-decomposition} and using
\eqref{eq:acyclic-first-mutation-labels}, we obtain
$u_i-w_i=p_i-\sum_{h<i}a_{ih}w_h$. Since $u_iw_i=0$, we have
\begin{equation}\label{eq:acyclic-decomposition-recursion}
 d_i=p_i-\sum_{h<i}a_{ih}w_h,\qquad
 u_i=[d_i]_+,\qquad w_i=[-d_i]_+
 \quad(i=1,\ldots,n).
\end{equation}
These equalities determine $u_i$ and $w_i$ successively.
Comparing the frozen coordinates, we get $f=p_F-\sum_iw_if_i$.
Conversely, the elements so obtained satisfy
\eqref{eq:acyclic-normal-decomposition}.
\end{proof}

\begin{theorem}
\label{thm:acyclic-full-lattice}
If an acyclic seed is reachable, then
\[
 \Theta_q^{\mathrm{mid}}=\Theta_{\mathrm{cl}}^{\mathrm{mid}}=M,
 \qquad
 \mathcal A_q^{\mathrm{ord}}\subseteq
 \mathcal A_q^{\mathrm{mid}}=\mathcal A_q^{\mathrm{can}}\subseteq\mathcal U_q.
\]
The product of any two theta functions has a finite theta expansion,
and the assertions of Corollary~\ref{cor:full-lattice-integral-form}
hold. Moreover, the quantum and classical theta functions with the
same label have the same support in each seed.
\end{theorem}
\begin{proof}
Take a reachable acyclic seed as the reference seed. Since
$e_i^*,g_i\in\Theta_q^{\mathrm{mid}}$, it follows from
Lemma~\ref{lem:acyclic-monoid-decomposition} that the hypothesis of
Theorem~\ref{thm:full-lattice-finiteness-criterion} is satisfied.
Applying this theorem and Corollary~\ref{cor:full-lattice-integral-form},
we obtain the assertions for the acyclic seed. Since tropical
mutation is bijective on labels, the assertions for the initial
seed follow from Lemma~\ref{lem:global-positive-theta-summands}.
\end{proof}

We next give an upper bound for the number of terms of $\vartheta_p^q$.
Write $p$ as in Lemma~\ref{lem:acyclic-monoid-decomposition} and put
\begin{align}
 \mathcal B(p)&=\left\{p+\sum_i c_iv_i:
             c_i\in\ZZ,\ 0\le c_i\le r_iw_i\right\},
              \label{eq:acyclic-support-box}\\
 H_p&=X(f)\prod_{i=1}^n X_i^{u_i}(X_i')^{w_i},\qquad
 h_i=u_ie_i^*+w_ig_i.\label{eq:acyclic-witness-product}
\end{align}
We take the factors in increasing order of $i$, with $X(f)$ on the
left. To normalize the leading term, put
\begin{equation}\label{eq:acyclic-witness-Weyl-factor}
 \kappa_p=\Lambda\Bigl(f,\sum_i h_i\Bigr)
             +\sum_{i<j}\Lambda(h_i,h_j),\qquad
 W_p=t^{-\kappa_p}H_p.
\end{equation}

\begin{lemma}
\label{lem:acyclic-finite-witness}
The product $W_p$ has the finite expansion
\begin{equation}\label{eq:acyclic-witness-theta-expansion}
 W_p=\vartheta_p^q+
 \sum_{a\in\mathcal B(p)\setminus\{p\}}c_{p,a}\vartheta_a^q,
 \qquad c_{p,a}\in R_{\mathbf z}.
\end{equation}
Every nonzero summand has monomial support in $\mathcal B(p)$.
\end{lemma}
\begin{proof}
By the exchange relation,
$\operatorname{Supp}(X_i')\subseteq g_i+\{0,v_i,\ldots,r_iv_i\}$.
The exponents add under multiplication in the quantum torus, so
$\operatorname{Supp}(W_p)\subseteq\mathcal B(p)$. Since $u_iw_i=0$,
the product of the leading terms in $H_p$ has coefficient
$t^{\kappa_p}$.

By Lemma~\ref{lem:finite-Laurent-positive-theta-product}, the theta
expansion of $W_p$ is finite and the coefficient of $\vartheta_p^q$
is one. Moreover, if $\vartheta_a^q$ occurs with nonzero coefficient,
then $a\in\operatorname{Supp}(\vartheta_a^q)\subseteq
\operatorname{Supp}(W_p)\subseteq\mathcal B(p)$. The coefficients
belong to $R_{\mathbf z}$ by Theorem~\ref{prop:quantum-coefficients-survive}.
\end{proof}

\begin{corollary}
\label{cor:acyclic-effective-support}
In an acyclic reference seed,
\begin{equation}\label{eq:acyclic-theta-support-bound}
 \operatorname{Supp}(\vartheta_p^q)
 =\operatorname{Supp}(\vartheta_p^{\mathrm{cl}})
 \subseteq\mathcal B(p),\qquad
 \#\operatorname{Supp}(\vartheta_p^q)\le\prod_i(r_iw_i+1).
\end{equation}
The complete theta polynomial is determined by truncation at
\begin{equation}\label{eq:acyclic-effective-order}
 N(p)=\sum_i r_iw_i
\end{equation}
relative to its leading exponent $p$.
\end{corollary}
\begin{proof}
The equality of the two supports follows from
Theorem~\ref{prop:quantum-coefficients-survive}, and the inclusion
follows from Lemma~\ref{lem:acyclic-finite-witness}. By compatibility,
the columns $v_i$ are linearly independent. Hence $\mathcal B(p)$
has exactly $\prod_i(r_iw_i+1)$ elements. For each of them, the
order of the shift from $p$ is $\sum_i c_i\le N(p)$. Thus truncation
at order $N(p)$ determines all the coefficients.
\end{proof}

\subsection{Freezing and clearing denominators}

Let $S$ be a reachable acyclic seed of mutable rank $n$.
In order to compare the ordinary and upper algebras, we adapt
the freezing argument of Muller~\citep[Section~8]{MullerSkein}
and Bai et~al.~\citep[Appendix]{BCDXGeometric} to the quantum case.
Throughout the proof we clear denominators on the right. We keep
the coefficient ring $R_{\mathbf z}$ unchanged when we freeze
a vertex, including the parameters attached to that vertex.

For each reachable seed $u$, let
\[
 \mathcal T_{u,R_{\mathbf z}}
 =\bigoplus_{m\in M}R_{\mathbf z}X_u(m)
\]
be its based quantum torus. Via the rational scattering embeddings
$\iota_u$ we identify the fraction skew fields of these tori with
that of the initial torus. As in~\citep[Definition~8.4]{yeyang}, put
\begin{align}
 \mathcal A_{q,R_{\mathbf z}}^{\mathrm{ord}}
 &:=R_{\mathbf z}\langle X_f^{\pm1}\ (f\in F),\,
             X_{i;u}\ (i\in I_{\uf},\ u\in\mathbb T_n)\rangle,
             \label{eq:integral-ordinary-definition}\\
 \mathcal U_{q,R_{\mathbf z}}
 &:=\bigcap_{u\in\mathbb T_n}
                  \iota_u(\mathcal T_{u,R_{\mathbf z}}).
             \label{eq:integral-upper-definition}
\end{align}
Here the intersection is taken in the common skew field. For a fixed
reference seed we use the abbreviations
\[
 A=\mathcal A_{q,R_{\mathbf z}}^{\mathrm{ord}},\qquad
 U=\mathcal U_{q,R_{\mathbf z}},\qquad
 D_{F,\mathbf z}=\bigoplus_{f\in M_F}R_{\mathbf z}X(f).
\]
For each $i\in I_{\uf}$, let $X_i$ be the $i$th cluster variable
of $S$ and let $X_i'$ be the one obtained by mutation in direction $i$.
Consider the subalgebra
\[
 L=L_S:=D_{F,\mathbf z}\langle X_i,X_i':i\in I_{\uf}\rangle.
\]
By~\citep[Theorem~8.14]{yeyang}, $L\subseteq A\subseteq U$.
For $i\in I_{\uf}$, freezing $i$ means that we invert $X_i$ and
allow mutations only in the remaining directions. Denote the resulting
algebras by $L^{[i]},A^{[i]},U^{[i]}$, respectively.
Observe that the frozen quantum torus is a noetherian Ore domain,
since it is an iterated skew Laurent extension of the noetherian
domain $R_{\mathbf z}$.

\begin{lemma}
\label{lem:freezing-compatible-pattern}
Freezing preserves normalized compatibility for the remaining
mutable columns. Every cluster variable of the resulting pattern
is a cluster variable of the original pattern, and
\[
 A^{[i]}\subseteq U^{[i]},\qquad U\subseteq U^{[i]}.
\]
\end{lemma}
\begin{proof}
Freezing $i$ amounts to deleting the $i$th column of $\widetilde B$
and regarding the $i$th row as frozen. After reordering the indices,
the compatibility matrix is $[I_{n-1}\mid0]$. Mutations in the
remaining directions are unchanged. Thus each torus of the new
pattern occurs in the original one, and $U\subseteq U^{[i]}$.

By~\citep[Theorem~8.14]{yeyang} applied to the remaining mutable
directions, each cluster variable of the new pattern is a Laurent
polynomial in each of its seeds. Adjoining the unused parameters
as central indeterminates gives these Laurent expressions over
$R_{\mathbf z}$. Hence $A^{[i]}\subseteq U^{[i]}$.
\end{proof}

\begin{lemma}
\label{lem:freezing-right-denominators}
If $h\in L^{[i]}$, then $hX_i^N\in L$ for some $N\ge0$.
\end{lemma}
\begin{proof}
For $j\ne i$, the exchange relation at $j$ remains unchanged
after freezing $i$. Hence $L^{[i]}$ is generated over the original
frozen torus by $X_i^{\pm1}$ and $X_j,X_j'$ for $j\ne i$.
Since $X_i$ and $X_j'$ belong to the same cluster, $X_i$
quasi-commutes with $X_j'$ and hence with all these generators.
Writing $h$ as a finite sum of words, we may move each factor
$X_i^{-1}$ to the right at the expense of a power of $t$.
It follows that $hX_i^N\in L$ for $N$ sufficiently large.
\end{proof}

\begin{proposition}
\label{prop:two-freezing-descent}
Suppose $U^{[i]}=L^{[i]}$ and $U^{[j]}=L^{[j]}$ for distinct
$i,j$. If
\begin{equation}\label{eq:two-freezing-right-ideal}
 X_i^N L+X_j^M L=L\qquad(N,M\ge1),
\end{equation}
then $L=A=U$.
\end{proposition}
\begin{proof}
Let $h\in U$. By Lemma~\ref{lem:freezing-compatible-pattern} and
the hypotheses, $h$ belongs to both $L^{[i]}$ and $L^{[j]}$.
By Lemma~\ref{lem:freezing-right-denominators} there exist $N,M\ge1$
such that $hX_i^N,hX_j^M\in L$. Writing $1=X_i^Na+X_j^Mb$ with
$a,b\in L$, we obtain
\[
 h=(hX_i^N)a+(hX_j^M)b\in L.
\]
Together with $L\subseteq A\subseteq U$, this proves the assertion.
\end{proof}

We now verify \eqref{eq:two-freezing-right-ideal} for a source or
sink $k$ with a mutable neighbor $j$. Choose $\varepsilon\in\{1,-1\}$
such that the mutable coordinates of $w=\varepsilon v_k$ are
nonnegative. In particular, $w_j\ge1$. Put
\begin{equation}\label{eq:source-sink-data}
 \eta=r_k[-w]_+\in M_F,\qquad
 W=X(w),\qquad \lambda=\Lambda(e_k^*,\eta).
\end{equation}
Thus $W\in L$ and $X(\eta)\in D_{F,\mathbf z}^\times$.
Compatibility gives
\begin{equation}\label{eq:source-sink-pairings}
 \Lambda(e_k^*,w)=-\varepsilon,\qquad
 \Lambda(\eta,w)=0.
\end{equation}

\begin{lemma}
\label{lem:source-sink-exchange-polynomial}
With the notation above,
\begin{equation}\label{eq:source-sink-exchange-polynomial}
 X_kX_k'=t^\lambda X(\eta)P_k(t^{-\varepsilon}W).
\end{equation}
\end{lemma}
\begin{proof}
By the reciprocity of $P_k$, we may write
\[
 X_k'=\sum_{s=0}^{r_k}z_{k,s}X(-e_k^*+\eta+sw).
\]
Indeed, for $\varepsilon=-1$ we replace $s$ by $r_k-s$ in
the exchange relation and use $z_{k,r_k-s}=z_{k,s}$.
Multiplying on the left by $X_k$ and using $\Lambda(\eta,w)=0$,
we see that the $s$th term becomes
$t^{\lambda-\varepsilon s}z_{k,s}X(\eta)W^s$. Summing over $s$
gives the desired identity.
\end{proof}

For $N\ge1$, define
\begin{equation}\label{eq:source-sink-shifted-data}
 C_N=t^{N^2\lambda}X(N\eta),\qquad
 Q_N(W)=\prod_{h=0}^{N-1}
 P_k\bigl(t^{-\varepsilon(2h+1)}W\bigr).
\end{equation}
Here $C_N$ is a unit of $D_{F,\mathbf z}$,
$Q_N(W)\in R_{\mathbf z}[W]$, and $Q_N(0)=1$.

\begin{lemma}
\label{lem:source-sink-shifted-powers}
For every $N\ge1$,
\begin{equation}\label{eq:source-sink-power-identity}
 X_k^N(X_k')^N=C_NQ_N(W),\qquad Q_N(W)\in X_k^N L.
\end{equation}
\end{lemma}
\begin{proof}
In the ambient skew field, set $\sigma=\Ad_{X_k}$.
Equation~\eqref{eq:source-sink-pairings} gives
\[
 \sigma(W)=t^{-2\varepsilon}W,\qquad
 \sigma(X(\eta))=t^{2\lambda}X(\eta).
\]
If $E=X_kX_k'$, associativity gives
\[
 X_k^N(X_k')^N=\sigma^{N-1}(E)\cdots\sigma(E)E.
\]
Substituting the expression for $E$ in
Lemma~\ref{lem:source-sink-exchange-polynomial} and using
\eqref{eq:source-sink-pairings}, we may collect all factors
$X(\eta)$ on the left. The resulting scalar is $t^{N^2\lambda}$,
since $\lambda\sum_{h=0}^{N-1}(2h+1)=N^2\lambda$.
This proves the first equality. Since $C_N$ commutes with $Q_N(W)$,
we also have
\[
 Q_N(W)=X_k^N\bigl((X_k')^NC_N^{-1}\bigr)\in X_k^NL.
\]
Here $C_N^{-1}=t^{-N^2\lambda}X(-N\eta)$ belongs to the frozen torus.
\end{proof}

\begin{lemma}
\label{lem:source-sink-unit-right-ideal}
For a non-isolated source or sink $k$ and a mutable neighbor $j$,
\[
 X_k^NL+X_j^ML=L\qquad(N,M\ge1).
\]
\end{lemma}
\begin{proof}
Put $R_N(W)=1-Q_N(W)$. Since $Q_N(0)=1$, each term $a_dW^d$
of $R_N(W)^M$ satisfies $a_d\in R_{\mathbf z}$ and $d\ge M$.
For such a $d$, all mutable coordinates of $dw-Me_j^*$ are
nonnegative, as $w_j\ge1$. Hence $X(dw-Me_j^*)$ is, up to a
power of $t$, a product of a frozen unit and nonnegative powers
of the initial variables. In particular, it belongs to $L$. Thus
\[
 W^d=t^{-Md\Lambda(e_j^*,w)}X_j^M X(dw-Me_j^*)\in X_j^ML.
\]
It follows that $R_N(W)^M\in X_j^ML$. We now use the identity
\begin{equation}\label{eq:source-sink-bezout}
 1=Q_N(W)\sum_{h=0}^{M-1}R_N(W)^h+R_N(W)^M.
\end{equation}
By Lemma~\ref{lem:source-sink-shifted-powers} the first summand
belongs to $X_k^NL$, while the second belongs to $X_j^ML$.
This proves the assertion.
\end{proof}

\begin{remark}
We use right ideals in \eqref{eq:source-sink-bezout} because the
denominators in Proposition~\ref{prop:two-freezing-descent} are
cleared on the right. We need neither an Ore localization formula
nor coprimality of the exchange polynomials.
\end{remark}

\subsection{Generators of the upper algebra}
\label{sec:upper-rank-two}

We are now ready to prove the assertion on generators in Theorem~B.
We argue by induction on the mutable rank. We first consider an
\emph{isolated} seed, that is, a seed with zero principal part.
In this case, the exchange numerators involve only frozen variables.
This allows us to compare the homogeneous components of the seed tori.

\begin{lemma}
\label{lem:isolated-common-grading}
Suppose $B=0$.  Give $X_i$ degree $e_i\in\ZZ^n$ and
$D_{F,\mathbf z}$ degree zero.
The tori obtained by mutating subsets $J\subseteq I_{\uf}$ embed
in a common graded skew Laurent algebra. Their mutable variables
and degrees are given by
\[
 Y_i=\begin{cases}X_i',&i\in J,\\X_i,&i\notin J,\end{cases}
 \qquad
 \deg Y_i=\begin{cases}-e_i,&i\in J,\\e_i,&i\notin J.\end{cases}
\]
\end{lemma}
\begin{proof}
Let $\mathbb D_{F,\mathbf z}$ be the fraction division ring of
$D_{F,\mathbf z}$.  Conjugation by $X_i$ preserves the frozen torus
and extends to this division ring.  Localizing the frozen torus gives
\[
 \mathscr L=\bigoplus_{\alpha\in\ZZ^n}
          \mathbb D_{F,\mathbf z}X_1^{\alpha_1}\cdots X_n^{\alpha_n},
\]
with its natural $\ZZ^n$-grading. The commutation factors are powers
of $t$, so $\mathscr L$ embeds in the common skew field. To see
that the sum is direct, clear a common left denominator in a finite
relation and use the linear independence of the initial monomials.

Since $B=0$, the exchange numerator $E_i=X_iX_i'$ belongs to
$D_{F,\mathbf z}$. By compatibility, $v_i\ne0$. Thus the monomials
in the exchange relation have distinct exponents. Since the two
endpoint coefficients are units, we have $E_i\ne0$.
Consequently $X_i'=X_i^{-1}E_i$ and
$(X_i')^{-1}=E_i^{-1}X_i$ belong to $\mathscr L$, with degrees
$-e_i$ and $e_i$, respectively.
As $B=0$, mutations at distinct vertices commute and leave the
other exchange expressions unchanged. This proves the assertion
about the variables and their degrees.

For each $J$, the corresponding torus is a graded subalgebra
of $\mathscr L$. Its ordered monomials are of the form
$dY_1^{a_1}\cdots Y_n^{a_n}$, where $d\in D_{F,\mathbf z}$ and
$a_i\in\ZZ$. Their degree uniquely determines $(a_i)$.
Note that we use the division ring only to obtain a common
grading. Each seed torus is still defined over $R_{\mathbf z}$.
\end{proof}

\begin{lemma}
\label{lem:isolated-generalized-upper}
If $B=0$, then $L=A=U$.
\end{lemma}
\begin{proof}
Let $h\in U$. Write $h=\sum_\alpha h_\alpha$ as a finite sum
of homogeneous components in the initial torus. By
Lemma~\ref{lem:isolated-common-grading}, the tori corresponding
to the subsets $J$ are graded subalgebras of $\mathscr L$.
Since the homogeneous decomposition in $\mathscr L$ is unique,
each $h_\alpha$ belongs to each of these tori over $R_{\mathbf z}$.

For a fixed $\alpha$, choose $J=\{i:\alpha_i<0\}$.
In this seed, the homogeneous component of degree $\alpha$ is
\[
 D_{F,\mathbf z}\,Y_1^{|\alpha_1|}\cdots Y_n^{|\alpha_n|}.
\]
Since each $Y_i$ is either $X_i$ or $X_i'$ and all exponents are
nonnegative, we have $h_\alpha\in L$. Thus $h\in L$, and the result
follows from $L\subseteq A\subseteq U$.
\end{proof}

\begin{theorem}
\label{thm:acyclic-ordinary-upper}
For every reachable acyclic seed $S$ of mutable rank $n$,
\begin{equation}\label{eq:acyclic-ordinary-upper}
 \mathcal U_{q,R_{\mathbf z}}=\mathcal A_{q,R_{\mathbf z}}^{\mathrm{ord}}
   =D_{F,\mathbf z}\langle X_i,X_i':1\le i\le n\rangle .
\end{equation}
The same equalities hold over $k(t)$, with its frozen quantum torus.
\end{theorem}
\begin{proof}
We prove $U=L_S$ by induction on the mutable rank, keeping
the coefficient ring fixed. If $B=0$, the assertion follows from
Lemma~\ref{lem:isolated-generalized-upper}. This includes the case
$n=0$. Suppose that $B\ne0$. Since $S$ is acyclic, there is a
source or sink $k$ with a mutable neighbor $j$. Freezing $k$
or $j$ gives an acyclic seed of rank $n-1$. By
Lemma~\ref{lem:freezing-compatible-pattern}, both seeds satisfy
normalized compatibility. Thus, by the induction hypothesis,
\[
 U^{[k]}=L^{[k]},\qquad U^{[j]}=L^{[j]}.
\]
By Lemma~\ref{lem:source-sink-unit-right-ideal},
\eqref{eq:two-freezing-right-ideal} holds in $L_S$.
It follows from Proposition~\ref{prop:two-freezing-descent} that
$U=L_S=A$.

If $S$ is different from the initial seed, we identify the
generators with their images in the initial skew field under
$\iota_S$. Both the intersection defining the upper algebra and
the algebra generated by the cluster variables and frozen units
are independent of the choice of the reference seed.

The same induction applies over $k(t)$, since the Laurent property,
the grading for isolated seeds and the right ideal identity all hold
over this field.
\end{proof}

\subsection{Standard monomials and the theta basis}

We next give the defining relations among these generators.
Number the mutable vertices as in \eqref{eq:acyclic-topological-numbering}
and write $Y_i=X_i'$ and $D=D_{F,\mathbf z}$. Let
$S_0=D\langle X_1,\ldots,X_n\rangle$ be the subalgebra generated
by the initial mutable variables over $D$. If the mutable coordinates
of $h$ are nonnegative, we write $X(h)$ for the corresponding
Weyl-ordered monomial in $S_0$. Put
\[
 h_{iu}=g_i+u v_i,\qquad
 Y_i=\sum_{u=0}^{r_i}z_{i,u}X(h_{iu}).
\]
Here $g_i=-e_i^*+r_i[-v_i]_+$ as in
\eqref{eq:acyclic-first-mutation-labels}.

We adjoin $Y_1,\ldots,Y_n$ to $S_0$ subject to the following
relations. For $h\in M_F$ or $h=e_j^*$ with $j\ne i$, we impose
\[
 X(h)Y_i=t^{2\Lambda(h,g_i)}Y_i X(h).
\]
For each $i$ we impose both exchange relations
\[
 X_iY_i=\sum_u z_{i,u}t^{\Lambda(e_i^*,h_{iu})}X(e_i^*+h_{iu}),
 \qquad
 Y_iX_i=\sum_u z_{i,u}t^{-\Lambda(e_i^*,h_{iu})}X(e_i^*+h_{iu}).
\]
For $i<j$ put $\lambda=\Lambda(g_i,g_j)$ and
$\lambda_{uw}=\Lambda(h_{iu},h_{jw})$. The remaining relations are
\begin{equation}\label{eq:acyclic-standard-bracket}
 Y_jY_i-t^{-2\lambda}Y_iY_j
 =\sum_{\lambda_{uw}\ne\lambda}
 z_{i,u}z_{j,w}\bigl(t^{-\lambda_{uw}}-t^{\lambda_{uw}-2\lambda}\bigr)
 X(h_{iu}+h_{jw}).
\end{equation}
Here $0\le u\le r_i$ and $0\le w\le r_j$.

\begin{corollary}
\label{cor:acyclic-pbw}
The upper algebra has a left $D$-basis
\begin{equation}\label{eq:acyclic-standard-words}
 X_1^{a_1}\cdots X_n^{a_n}Y_1^{c_1}\cdots Y_n^{c_n},
 \qquad a_i,c_i\ge0,\quad a_ic_i=0 .
\end{equation}
The displayed relations give a presentation over $S_0$.
\end{corollary}

\begin{proof}
The relations follow from the multiplication rule in the based torus.
For $i<j$, put $b=b_{ij}\ge0$. By compatibility we have
\[
 \Lambda(v_i,g_j)=0,\qquad \Lambda(g_i,v_j)=-r_i b,\qquad
 \Lambda(v_i,v_j)=b .
\]
Hence $\lambda_{uw}=\lambda-b(r_i-u)w$. For each term on the
right-hand side of \eqref{eq:acyclic-standard-bracket}, we have
$b>0$, $w>0$ and $r_i-u>0$. The $i$th and $j$th coordinates of
$h_{iu}+h_{jw}$ are $bw-1$ and $b(r_i-u)-1$, respectively.
Both are nonnegative, as are the remaining mutable coordinates
by the exchange formula. Thus the right-hand side belongs to $S_0$.
The same holds for the two exchange products.

We first show that the monomials in \eqref{eq:acyclic-standard-words}
span the algebra defined by these relations. Move the frozen
coefficients to the left and order the letters by
$X_1<\cdots<X_n<Y_1<\cdots<Y_n$. We proceed by induction on the
number of $Y$'s and, for a fixed number of $Y$'s, on the number
of inversions. Interchanging two adjacent letters in the wrong
order decreases the number of inversions. The exchange terms and
the correction terms in \eqref{eq:acyclic-standard-bracket}
contain fewer $Y$'s. It remains to consider an ordered word
containing both $X_i$ and $Y_i$ for some $i$. Since $X_i$
quasi-commutes with all the intervening factors, we can move the
last $X_i$ next to the first $Y_i$. Applying the exchange relation
again decreases the number of $Y$'s. This proves the spanning
property.

For linear independence, we order the mutable parts of the Laurent
exponents lexicographically, starting with the first coordinate.
Let $\ell_i$ be the least mutable exponent in $Y_i$.
If $b_{hi}>0$ for some $h<i$, the
first such coordinate increases with $u$, so the minimum occurs at
$u=0$. If there is no such $h$, then $u=r_i$ gives the minimum
$-e_i^*$ in mutable coordinates. For an isolated vertex all terms
have this same mutable exponent, and their sum is nonzero since
$v_i\ne0$ and the endpoint coefficients are units. In both cases
\[
 \ell_i=-e_i^*+\sum_{i<j\le n}l_{ji}e_j^*,
 \qquad l_{ji}\ge0 .
\]
Since the torus is a domain, the product of the lowest homogeneous
components of two nonzero Laurent polynomials is nonzero. Hence
the least mutable exponents add under multiplication. For a standard
monomial the least mutable exponent is $\sum_i(a_i e_i^*+c_i\ell_i)$,
whose $i$th coordinate is $a_i-c_i+\sum_{h<i}l_{ih}c_h$.
Since $a_ic_i=0$, these coordinates determine the pairs $(a_i,c_i)$
successively. Thus distinct standard monomials have distinct least
mutable exponents. Left multiplication by a nonzero element of $D$
preserves these exponents, since $D$ has mutable degree zero.
In any nontrivial finite relation over $D$, the term of least
mutable degree therefore cannot cancel. This proves linear independence.

By Theorem~\ref{thm:acyclic-ordinary-upper}, the natural homomorphism
from the algebra defined by the above relations to the upper algebra
is surjective. The linear independence of the images of the standard
monomials implies that it is also injective.
\end{proof}

For ordinary quantum cluster algebras, we recover the basis of
Berenstein and Zelevinsky~\citeyearpar[Theorem~7.3]{Berenstein_Zelevinsky2005}.
In the classical generalized case, the linear independence of
standard monomials was proved by Bai et~al.~\citeyearpar[Theorem~3.1]{BCDXGeometric}.

\begin{theorem}
\label{thm:acyclic-upper-theta-basis}
If an acyclic seed is reachable, the quantum theta functions
$\vartheta_p^q$, $p\in M$, form an $R_{\mathbf z}$-basis of both the
ordinary and the upper algebra. More precisely,
\begin{equation}\label{eq:acyclic-integral-theta-algebras}
 \mathcal A_{q,R_{\mathbf z}}^{\mathrm{ord}}
 =\mathcal A_{\mathbf z}^{\mathrm{full}}
 =\mathcal U_{q,R_{\mathbf z}}
 =\bigoplus_{p\in M}R_{\mathbf z}\vartheta_p^q.
\end{equation}
This algebra is free, hence flat, over $R_{\mathbf z}$ and is a free
left $D_{F,\mathbf z}$-module with theta basis indexed by $M_{\uf}$.
\end{theorem}
\begin{proof}
By Theorem~\ref{thm:acyclic-full-lattice} and
Corollary~\ref{cor:full-lattice-integral-form},
$\mathcal A_{\mathbf z}^{\mathrm{full}}$ is a subalgebra of the
upper algebra with the stated bases over $R_{\mathbf z}$ and
$D_{F,\mathbf z}$, respectively. By Theorem~\ref{thm:variables-theta},
it contains all cluster variables and frozen units. Hence it contains
the ordinary algebra. The assertion now follows from
Theorem~\ref{thm:acyclic-ordinary-upper}.
\end{proof}

Combining Theorems~\ref{thm:acyclic-ordinary-upper}
and~\ref{thm:acyclic-upper-theta-basis}, we obtain Theorem~B.

\begin{corollary}
\label{cor:acyclic-upper-base-change}
If an acyclic seed is reachable, then
\begin{equation}\label{eq:acyclic-all-theta-algebras}
 \mathcal A_q^{\mathrm{ord}}
 =\mathcal A_q^{\mathrm{mid}}
 =\mathcal A_q^{\mathrm{can}}
 =\mathcal U_q
 =\bigoplus_{p\in M}k(t)\vartheta_p^q.
\end{equation}
Moreover,
$\mathcal U_{q,R_{\mathbf z}}\otimes_{R_{\mathbf z}}k(t)
\simeq\mathcal U_q$.
\end{corollary}
\begin{proof}
The cluster variables and frozen units generate the ordinary
algebra over both $R_{\mathbf z}$ and $k(t)$. Hence extension
of scalars from $R_{\mathbf z}$ to $k(t)$ gives the ordinary
algebra over $k(t).$ Now the assertions follow from
Theorems~\ref{thm:acyclic-upper-theta-basis},
\ref{thm:acyclic-ordinary-upper} and~\ref{thm:acyclic-full-lattice}.
\end{proof}

Let $\mathcal A_{\mathrm{cl},R_{\mathbf z}^{\mathrm{cl}}}^{\mathrm{ord}}$
be the classical ordinary algebra over $R_{\mathbf z}^{\mathrm{cl}}$,
with all frozen variables inverted.
Let $\mathcal U_{\mathrm{cl},R_{\mathbf z}^{\mathrm{cl}}}$ be the
intersection of its seed Laurent rings over this same ring.

\begin{corollary}[The classical special fiber]
\label{cor:acyclic-classical-fiber}
If an acyclic seed is reachable, then evaluation at $t=1$
induces an isomorphism
\begin{align}
 \mathcal U_{q,R_{\mathbf z}}/(t-1)\mathcal U_{q,R_{\mathbf z}}
 &\simeq\mathcal A_{\mathrm{cl},R_{\mathbf z}^{\mathrm{cl}}}^{\mathrm{ord}}
  =\mathcal U_{\mathrm{cl},R_{\mathbf z}^{\mathrm{cl}}}
       \label{eq:acyclic-classical-special-fiber}\\
 &=\bigoplus_{p\in M}R_{\mathbf z}^{\mathrm{cl}}
                           \vartheta_p^{\mathrm{cl}}.\notag
\end{align}
The isomorphism sends the class of $\vartheta_p^q$ to
$\vartheta_p^{\mathrm{cl}}.$
\end{corollary}
\begin{proof}
We first show that the classical ordinary and upper algebras
coincide over $R_{\mathbf z}^{\mathrm{cl}}$. For this purpose,
we apply the freezing argument to the commutative seed tori.
For the original pattern and each of its freezings, we set $t=1$
in the Laurent expressions of~\citep[Theorem~8.14]{yeyang},
keeping the unused parameters. By~\citep[Proposition~8.3]{yeyang},
the resulting expressions satisfy the classical exchange relations.
Let $L_{\rm cl}$ be generated over the classical frozen Laurent
ring by the initial variables and their separate one-step mutations.
At a source or sink, $Q_N(W)$ specializes to $P_k(W)^N$.
The two coefficients in the B\'ezout identity
\eqref{eq:source-sink-bezout} specialize in $L_{\rm cl}$. Thus
\[
 x_k^NL_{\rm cl}+x_j^ML_{\rm cl}=L_{\rm cl}\qquad(N,M\ge1).
\]
For an isolated seed we use the same grading by the mutable
coordinates as before. Induction on the mutable rank now gives
\[
 \mathcal A_{\mathrm{cl},R_{\mathbf z}^{\mathrm{cl}}}^{\mathrm{ord}}
   =\mathcal U_{\mathrm{cl},R_{\mathbf z}^{\mathrm{cl}}}.
\]

By Theorem~\ref{thm:acyclic-upper-theta-basis}, the quantum upper
algebra is free over $R_{\mathbf z}$ with basis $\{\vartheta_p^q:p\in M\}$.
By~\citep[Lemma~8.10]{yeyang} and Theorem~\ref{thm:theta-specialization},
the theta functions and their structure constants specialize to
the corresponding classical ones. Hence evaluation at $t=1$
maps the quantum upper algebra onto
$\bigoplus_{p\in M}R_{\mathbf z}^{\mathrm{cl}}\vartheta_p^{\mathrm{cl}}$.
Since the classical theta functions are pointed, they are linearly
independent over $R_{\mathbf z}^{\mathrm{cl}}$. Thus, if
$\sum_p a_p\vartheta_p^q$ specializes to zero, then each
coefficient $a_p$ lies in
$\ker(R_{\mathbf z}\to R_{\mathbf z}^{\mathrm{cl}})=(t-1)R_{\mathbf z}$.
Hence the kernel on the upper algebra is exactly
$(t-1)\mathcal U_{q,R_{\mathbf z}}$.

On the other hand, evaluation at $t=1$ sends the cluster variables
and frozen units to their classical counterparts. Since they generate
the quantum upper algebra, its image is the classical ordinary
algebra. Together with the first part of the proof, this gives
\eqref{eq:acyclic-classical-special-fiber}. In particular, the proof
does not require specialization to commute with an infinite intersection.
\end{proof}

When $r_i=1$ for all $i$, see Berenstein and
Zelevinsky~\citeyearpar[Theorem~7.5]{Berenstein_Zelevinsky2005}
and Muller~\citeyearpar[Propositions~8.2 and~8.17]{MullerSkein}.
For the classical generalized case, see
Bai et~al.~\citeyearpar[Appendix]{BCDXGeometric}.

\section{The triangular basis and its comparison with the theta basis}
\label{sec:rank-two-direct}

In this section, we prove Theorem~A. We construct a bar-triangular
basis for a reciprocal generalized quantum cluster algebra with
an acyclic seed and show that the basis is independent of the
choice of this seed.
We then compare it with the theta basis. In the case of infinite type,
it suffices to compare the coefficients of a single frozen monomial.

Unless otherwise specified, let $S$ be a reachable acyclic seed.
We number the mutable vertices as in
\eqref{eq:acyclic-topological-numbering} and work over $R_{\mathbf z}$.

\subsection{The bar-triangular basis at an acyclic seed}
\label{subsec:tri-block}

Following Berenstein and Zelevinsky~\citep[(1.17), (1.24)]{BZTriangular},
we fix a total order $\lhd$ such that $b_{ij}\le0$ whenever $i\lhd j$.
For example, we may take the reverse of the order in
\eqref{eq:acyclic-topological-numbering}. By Remark~1.3 of the same
paper, either endpoint may be used to normalize the standard words
of the ordinary seed considered below.

For $a\in\ZZ^m$, we define the standard word $E_a$ as follows.
We first combine the frozen factor and the factors $X_i^{[a_i]_+}$
into a single based monomial. We multiply it on the right by
$(X_i')^{[-a_i]_+}$ in the order $\lhd$. Finally, we multiply the
result by the unique power of $t$ such that replacing each $X_i'$
by its negative endpoint $X(-e_i^*+r_i[-v_i]_+)$ gives a based
monomial. Put
\[
 h(a)=\sum_{i=1}^n r_i[-a_i]_+,\qquad R^+=R_{\mathbf z}^{\mathrm{cl}}[t].
\]

\begin{theorem}
\label{thm:acyclic-bar-basis}
For each $a\in\ZZ^m$ there is a unique element $C_a$ such that
\begin{equation}\label{eq:block-lift}
 \overline{C_a}=C_a,\qquad
 C_a-E_a\in\sum_{h(b)<h(a)}tR^+E_b .
\end{equation}
The elements $C_a$, $a\in\ZZ^m$, form an $R_{\mathbf z}$-basis of
$\mathcal A_{q,R_{\mathbf z}}^{\mathrm{ord}}=\mathcal U_{q,R_{\mathbf z}}$.
\end{theorem}

\begin{proof}
We first prove that the $E_a$ form an $R_{\mathbf z}$-basis.
By Corollary~\ref{cor:acyclic-pbw}, this is true for the increasing
order of the primed factors once we expand the frozen coefficients
in the based monomials $X(f)$, $f\in M_F$. To pass to the order
$\lhd$, we interchange adjacent primed factors by
\eqref{eq:acyclic-standard-bracket}. Each correction term loses
both primed factors, and further straightening does not increase
the weighted height $h$. The normalization at the negative endpoints
gives coefficient one for the reordered word. Hence the change of
basis is unitriangular with respect to $h$.

The bar involution fixes the based monomials and the $z_{i,s}$,
reverses multiplication and sends $t$ to $t^{-1}$. Since the
unprimed and frozen factors of a standard word quasi-commute with
its primed factors, $\overline{E_a}$ is the normalized word with
the primed factors in reverse order. Consequently,
\[
 \overline{E_a}-E_a\in\sum_{h(b)<h(a)}R_{\mathbf z}E_b .
\]

Following the proof of Berenstein and Zelevinsky~\citeyearpar[Theorem~1.1]{BZTriangular},
we construct $C_a$ over $R_{\mathbf z}^{\rm cl}$ by induction on $h(a)$.
For $h(a)=0$, we take $C_a=E_a$. Suppose that $C_b$ has been
constructed whenever $h(b)<h(a)$. By unitriangularity, we have
\[
 \overline{E_a}-E_a=\sum_{h(b)<h(a)}d_b C_b,\qquad d_b\in R_{\mathbf z}.
\]
This sum is finite, since each substitution strictly lowers the
nonnegative integer $h$. Applying the bar gives $\overline{d_b}=-d_b$.
Let $p_b\in tR^+$ be the sum of the terms of $d_b$ of strictly
positive $t$-degree. Then $d_b=p_b-\overline{p_b}$, so
\[
 C_a=E_a+\sum_{h(b)<h(a)}p_b C_b
\]
is bar-invariant and satisfies \eqref{eq:block-lift}.

It remains to prove uniqueness. The difference of two solutions
of \eqref{eq:block-lift} is a bar-invariant finite sum of $E_b$
with coefficients in $tR^+$. Suppose that the difference is nonzero
and choose $b$ of maximal height in its support. Then the coefficient
of $E_b$ is fixed by the bar involution, a contradiction to
$tR^+\cap t^{-1}\overline{R^+}=\{0\}$. The last assertion follows
from the unitriangular change of basis from the $E_a$ to the $C_a$.
\end{proof}

We call $\{C_a:a\in\ZZ^m\}$ the \emph{bar-triangular basis} at $S$.
If we take $\lhd$ to be the reverse numerical order and apply the bar
to \eqref{eq:block-lift}, we obtain the same $C_a$ in increasing
primed order, with all correction coefficients in
$t^{-1}R_{\mathbf z}^{\mathrm{cl}}[t^{-1}]$.

\subsection{Block mutation and independence of the acyclic seed}
\label{subsec:block-descent}

To compare the bases associated with two acyclic seeds, we lift
a path joining them to a sequence of ordinary mutations. For this
purpose, we use blocks of vertices as in the classical constructions
of Ramos and Whiting~\citep{ramoswhiting} and Akagi and
Nakanishi~\citep{akaginakanishi}. The intermediate seeds need
not be acyclic. We shall see that the compatible form and the
evaluation are defined along the whole path.

We replace each mutable vertex $i$ by $r_i$ copies $(i,p)$ and
keep the original frozen vertices. For each copy $(i,p)$, we add
a frozen direction $h_{ip}$. Let $W=\bigoplus_{i,p}\ZZ h_{ip}$
and denote by $\widehat M$ the enlarged exponent lattice. Define
$\Delta:M\to\widehat M$ by $\Delta e_i^*=\sum_p e_{ip}$ and
$\Delta f=f$ for $f\in M_F$. We take
\[
 \widehat b_{ip}=\Delta v_i+h_{ip}
\]
as the column at $(i,p)$. In particular the principal $(j,i)$-block
has constant entry $b_{ji}$. Define $\pi:\widehat M\to M_{\QQ}$ by
$\pi(e_{ip})=e_i^*/r_i$, $\pi(f)=f$ and $\pi(h_{ip})=0$.
Let $\lambda$ be the sum of $\pi^*\Lambda$ and the skew form given by
\[
 (h_{ip},e_{jq})=\delta_{ij}(\delta_{pq}-1/r_i)
\]
and zero on the remaining basis pairs up to skew-symmetry.
Choose an integer $\ell\ge1$ such that $\widehat\Lambda_S=\ell\lambda$
is integral. For the ordinary seed we use a quantum parameter $u$
with $t=u^\ell$. In the block construction, we use $s$ for a vertex
of the mutation tree. Let $G=\prod_i\mathfrak S_{r_i}$ permute
the copies together with their auxiliary frozen directions.

\begin{lemma}\label{lem:block-form}
The ordinary seed has compatibility matrix $\ell I$.
Give its torus the grading by $\bigoplus_i(\ZZ^{r_i}/\ZZ\mathbf1_{r_i})$
in which each mutable $e_{ip}$ has its natural class and each frozen
direction has degree zero. The degree-zero lattice is
$\Delta M\oplus W$, and
\[
 \widehat\Lambda_S(\Delta m+w,\Delta n+w')=\ell\Lambda_S(m,n)
 \qquad (w,w'\in W).
\]
The form and the degree-zero lattice are $G$-invariant.
\end{lemma}
\begin{proof}
Since $\pi\Delta=\id$, we have
\[
 \lambda(\widehat b_{ip},e_{jq})
 =\frac{\delta_{ij}}{r_j}+\delta_{ij}(\delta_{pq}-1/r_i)
 =\delta_{ij}\delta_{pq}.
\]
The pairing with every frozen direction is zero. A vector has
degree zero precisely when its mutable coordinates are constant
on each block. On this lattice the added form vanishes since
$\sum_q(\delta_{pq}-1/r_i)=0$ in block $i$. The formulas are
unchanged by simultaneous permutation.
\end{proof}

A mutation at $k$ lifts to a sequence of mutations at its $r_k$
copies. For each seed $s$ obtained from $S$, let $\Delta_s$ be
the repetition map in the coordinates of $s$. For
$w=\sum_{i,p}w_{ip}h_{ip}$, we write $q^w=\prod_{i,p}q_{ip}^{w_{ip}}$.
We work over $K[u^{\pm1}]$, where $t=u^\ell$. The bar involution
fixes $K$ and sends $u$ to $u^{-1}$.

\begin{proposition}
\label{prop:block-evaluation}
The mutations in each block commute. After any sequence of complete
blocks the columns have the form
\begin{equation}\label{eq:lifted-block-column}
 \widehat b_{ip;s}=\Delta_s v_{i;s}+c_i+\epsilon_i h_{ip},
 \qquad c_i\in W^G,\quad \epsilon_i\in\{1,-1\}.
\end{equation}
On the degree-zero lattice $\Delta_s M\oplus W$ we have
\begin{equation}\label{eq:block-form-restriction}
 \widehat\Lambda_s(\Delta_s m+w,\Delta_s n+w')=\ell\Lambda_s(m,n).
\end{equation}
Consequently we have a bar-preserving homomorphism
on the degree-zero torus given by
\[
 \phi_s\bigl(\widehat X_s(\Delta_s m+w)\bigr)=q^wX_s(m).
\]
Put $\ev=\phi_S$. For every mutable $i$ the block product belongs
to the initial degree-zero torus and
\begin{equation}\label{eq:block-product-eval}
 \ev\bigl(\widehat X_s(\Delta_s e_i^*)\bigr)=X_s(e_i^*).
\end{equation}
\end{proposition}
\begin{proof}
Recall that $W^G$ consists of the vectors which are constant on
each auxiliary block. We first prove \eqref{eq:lifted-block-column}
by induction on the length of the path. At $S$, we have $c_i=0$
and $\epsilon_i=1$, and the diagonal blocks are zero. Suppose that
the formula holds at $s$. Since the diagonal blocks are zero, the
mutations in each block commute. Mutating the block $k$ changes
the signs of its columns. For $i\ne k$ and any row $\alpha$ outside
the mutable block $k$, the correction to the entry in row $\alpha$
and column $(i,p)$ is
\[
 \sum_{d=1}^{r_k} F(\widehat b_{\alpha,kd;s},b_{ki;s}),
 \qquad F(a,b)=[a]_+[b]_+-[-a]_+[-b]_+ .
\]
Indeed, the remaining columns of block $k$ and their corresponding
rows are unchanged until their own mutations. In the repeated
mutable rows and the original frozen rows, the sum gives the factor
$r_k$ in generalized mutation. The mutable rows in block $k$ change
sign. In each auxiliary block the rows have the same multiset of
entries in the columns $(k,d)$, so the sum is constant on that
block and independent of $p$. This proves \eqref{eq:lifted-block-column}
by induction, with only $\epsilon_k$ changing sign. In particular
the diagonal blocks remain zero. Each permutation in $G$ reorders
commuting mutations, so it acts by relabeling the entire lifted seed,
including its toric frame and skew form, after each complete block.

For a step $s\xrightarrow{k}s'$ let
$\widehat E_{k,+}$ be the product of the ordinary change-of-basis matrices
with sign $+$ at the copies of $k$. Write $E_{k,+}$ for the generalized
matrix of Section~\ref{sec:mutation}. Since there are no arrows within
the block, the columns replacing the $e_{kp}$ are
$\widehat w_{kp}=-e_{kp}+[-\widehat b_{kp;s}]_+$. Summing them gives
\[
 \widehat E_{k,+}(\Delta_{s'}m+w)
   =\Delta_s E_{k,+}m+w+m_k\tau_k,\qquad
 \tau_k=\sum_p[-c_k-\epsilon_k h_{kp}]_+\in W^G
\]
for $w\in W$, where $m_k$ is the $k$th new coordinate.
Pulling back the two forms by these matrices proves
\eqref{eq:block-form-restriction} by Lemma~\ref{lem:block-form}
and induction. Both terms in a single exchange have degree opposite
to that of the mutated copy, since the other mutable coordinates
occur in complete blocks. Thus the weights change by a common sign
in each block. These weights are characters of a diagonal torus
acting also on the skew field, so the grading agrees on overlaps.

By \eqref{eq:block-form-restriction} the map $\phi_s$ preserves
multiplication and commutes with the bar. Moreover $q^w=1$ for
$w\in W^G$ since $\prod_pq_{ip}=1$. The block products are
homogeneous of degree zero and Laurent in the initial torus by
\citep[Corollary~5.2]{Berenstein_Zelevinsky2005}. We prove
\eqref{eq:block-product-eval} by induction, starting with $s=S$.

Suppose that the assertion holds at $s$ and let $s'$ be obtained
by mutating the block $k$. In the coordinates of $s$, the new block
product $H=\widehat X_{s'}(\Delta_{s'}e_k^*)$ is the product over $p$
of the sums of the two based monomials with exponents $\widehat w_{kp}$
and $\widehat w_{kp}+\widehat b_{kp;s}$.

We claim that no extra power of $u$ occurs in this expansion.
Indeed, the transposition of two copies interchanges their negative
endpoints and preserves the skew form. Hence the pairing of these
endpoints is zero. Replacing either endpoint by the positive one
adds a column which, by compatibility, pairs trivially with both
endpoints of the other copy. This proves the claim. If we choose
the positive endpoints precisely at the copies in
$A\subseteq\{1,\ldots,r_k\}$, we obtain the exponent
\[
 \Delta_s\bigl(-e_k^*+r_k[-v_{k;s}]_++|A|v_{k;s}\bigr)
 +\tau_k+|A|c_k+\epsilon_k\sum_{p\in A}h_{kp}.
\]
The factor from $W$ under $\phi_s$ is $\prod_{p\in A}q_{kp}^{\epsilon_k}$.
Reciprocity gives $\prod_p(1+q_{kp}^{\epsilon_k}Y)=P_k(Y)$ for either
sign. Summing over $A$ therefore yields
\[
 \phi_s(H)=\sum_{a=0}^{r_k}z_{k,a}
 X_s(-e_k^*+r_k[-v_{k;s}]_++a v_{k;s})=X_{s'}(e_k^*).
\]

We now show that $\ev(H)=\phi_s(H)$. Put
$D=\widehat X_s(\Delta_s e_k^*)$. Multiplication by $D$ on the
right cancels the exponent $-1$ at each copy of $k$. Thus every
term of $HD$ has degree zero and nonnegative mutable exponents
in the coordinates of $s$. In particular, $HD$ and $D$ belong to
the subalgebra generated by the current block products and frozen
units. By the induction hypothesis, $\ev$ and $\phi_s$ agree on
this subalgebra. Since $H$ belongs to the initial degree-zero torus
and $\ev(D)=X_s(e_k^*)\ne0$, we obtain in the target skew field
\[
 \ev(H)=\ev(HD)\ev(D)^{-1}
       =\phi_s(HD)\phi_s(D)^{-1}=\phi_s(H).
\]
This argument only uses $\ev$ on the initial degree-zero torus.
\end{proof}

Suppose now that $s$ is acyclic. Then its lift is also acyclic.
We order the blocks by $\lhd$ and keep the copies in each block
consecutive, as in \citep[(1.24)]{BZTriangular}. Let $\widehat E_b$
and $\widehat C_b$ be the ordinary standard element and its bar lift,
respectively, as in Berenstein and Zelevinsky~\citeyearpar[Theorem~1.4]{BZTriangular}.
The following lemma relates these elements to $E_a$ and $C_a$.

\begin{lemma}\label{lem:bar-evaluation}
For $a\in M$ and $w\in W$ we have
\begin{equation}\label{eq:eval-bar-lift}
 \ev(\widehat E_{\Delta_s a+w})=q^w E_a,\qquad
 \ev(\widehat C_{\Delta_s a+w})=q^w C_a.
\end{equation}
Here the elements on the right are taken at the acyclic seed $s$.
\end{lemma}
\begin{proof}
The weight of $\widehat E_b$ is the class of its signed mutable
label, up to the common sign in each block, since a primed copy
has the opposite weight to its unprimed copy. The bar preserves
weights. Projecting $\widehat C_b$ to the weight of $\widehat E_b$
therefore gives another bar lift with the same triangularity, hence
$\widehat C_b$ itself by uniqueness. In particular, for a degree-zero
label every standard element occurring in the lift also has degree
zero, so its label is of the form $\Delta_s a+w$.

For the first equality, group the unprimed and primed copies of each
vertex separately. Within either group the copies commute by
transposition symmetry. Apply \eqref{eq:block-product-eval} both at $s$ and
after each separate block mutation. The sum of the negative endpoint exponents
in block $i$ is $\Delta_s(-e_i^*+r_i[-v_{i;s}]_+)+\tau_i$ with
$\tau_i\in W^G$. Hence its auxiliary factor evaluates to one, and
\eqref{eq:block-form-restriction} identifies all pairings used in
the endpoint normalization after $t=u^\ell$. This proves the first
equality, including the frozen factor.

The ordinary height of $\Delta_s a+w$ is $\sum_i r_i[-a_i]_+=h(a)$.
Hence $\ev(\widehat C_{\Delta_s a+w})$ and $q^w C_a$ are both
bar-invariant and have the same leading standard term $q^w E_a$.
Their difference is a finite sum of $E_b$ with $h(b)<h(a)$ and
coefficients in $uK[u]$. Indeed, distinct auxiliary exponents may
give rise to the same $E_b$ under evaluation. In this case we add
the corresponding coefficients after multiplying them by elements
of $K$. They still belong to $uK[u]$, since $t=u^\ell$ and
$tR^+\subseteq uK[u]$.

The $E_b$ remain linearly independent over $K[u^{\pm1}]$. In fact,
this ring is flat over $R_{\mathbf z}$ by localization, extension
of the coefficient field and the free extension $t=u^\ell$.
If the difference were nonzero, the coefficient of any $E_b$ of
maximal height in its support would be fixed by the bar involution,
since $\overline{E_b}-E_b$ has smaller height. This is impossible
for a nonzero element of $uK[u]$. The second equality follows.
\end{proof}

\begin{theorem}\label{thm:acyclic-bar-invariance}
Let $S$ and $S'$ be reachable acyclic seeds.
For reciprocal exchange polynomials with formal middle coefficients,
the bases $\{C_a:a\in\ZZ^m\}$ constructed at $S$ and $S'$ coincide
as subsets of the common skew field.
The result holds for every frozen extension satisfying the normalized
compatibility condition of Section~2.
\end{theorem}

\begin{proof}
By Proposition~\ref{prop:block-evaluation}, we can lift a path
from $S$ to $S'$. By Berenstein and Zelevinsky~\citeyearpar[Theorem~1.6]{BZTriangular},
the ordinary bases at the two endpoints coincide as sets.
At either endpoint, the copies in each block commute. Hence $G$
permutes the standard elements in the same way as their labels.
By uniqueness, the same holds for the bar lifts.

In particular, $G$ fixes $\widehat C_{\Delta a}$ at $S$. Its label
at $S'$ is unique and is therefore fixed by $G$. We may write this
label as $\Delta_{S'}a'+w$ with $w\in W^G$. Since $q^w=1$,
Lemma~\ref{lem:bar-evaluation} gives $C_a=C_{a'}$ in the common
skew field after extending scalars. The scalar extension is injective
on the original torus, so the equality holds over $R_{\mathbf z}$.
Interchanging $S$ and $S'$ completes the proof.
\end{proof}

\subsection{Cluster monomials and finite type}
\label{subsec:finite-companion-bases}
\label{subsec:four-endpoints}

We return to the acyclic reference seed $S$. Write
$R=\operatorname{diag}(r_i)$ and let $v_i$ denote the $i$th column
of its extended exchange matrix. The leading exponent of the
standard word $E_a$ is
\[
 \gamma_S(a)=a+\sum_{i=1}^n r_i[-a_i]_+[-v_i]_+ .
\]
Indeed, choosing the negative endpoint in each primed factor gives
$X(\gamma_S(a))$ with coefficient one. Every other choice adds a
nonzero element of $\mathsf P_S$. By
Lemma~\ref{lem:acyclic-monoid-decomposition}, $\gamma_S$ is a bijection
on $M$. We write $C^{\rm pt}_g=C_{\gamma_S^{-1}(g)}$.

\begin{proposition}
\label{prop:cluster-monomial-both-bases}
Let $g$ be the leading exponent at $S$ of a reachable Weyl-normalized
cluster monomial. Then this monomial is equal to both $C^{\rm pt}_g$
and $\vartheta_g^q$ over $R_{\mathbf z}$. Here the frozen exponents
may be arbitrary integers.
\end{proposition}
\begin{proof}
We first show that $C_a$ is pointed at $\gamma_S(a)$. Write
$C_a=E_a+\sum_{b\ne a}c_b E_b$ as in \eqref{eq:block-lift},
omitting zero coefficients. Suppose that some $\gamma_S(b)$ lies
outside $\gamma_S(a)+\mathsf P_S$. Among these exponents choose a
minimal one for the order $p\preceq p'$ defined by
$p'-p\in\mathsf P_S$. A word whose
leading exponent belongs to $\gamma_S(a)+\mathsf P_S$ cannot
contribute at $\gamma_S(b)$. By minimality and the injectivity of
$\gamma_S$, the coefficient of $X(\gamma_S(b))$ in $C_a$ is exactly
$c_b$. Bar invariance gives $c_b=\overline{c_b}$, which is impossible
for a nonzero coefficient in $tR^+$ by \eqref{eq:block-lift}.
Thus every other leading exponent differs from $\gamma_S(a)$ by a
nonzero element of $\mathsf P_S$, and $X(\gamma_S(a))$ has coefficient one.

For $f\in M_F$, compatibility gives $\Lambda(f,\mathsf P_S)=0$.
Hence left multiplication by $t^{-\Lambda(f,\gamma_S(a))}X(f)$
takes each $E_b$ in this expansion, including $E_a$, to $E_{b+f}$.
It takes the bar-fixed sum to a bar-fixed sum, since the same
normalization applies to every monomial in its support. Uniqueness in
\eqref{eq:block-lift} gives
\[
 C^{\rm pt}_{g+f}=t^{-\Lambda(f,g)}X(f)C^{\rm pt}_g .
\]
If $X_s(a)$ has leading exponent $g$ at $S$, comparison of the
leading terms in its commutation relation with $X(f)$ gives
$\Lambda_s(f,a)=\Lambda_S(f,g)$. Hence the same normalization
applies to $X_s(a+f)$. By \eqref{eq:frozen-theta-factorization} it suffices to
treat cluster monomials with zero frozen exponent in their own seed.

We now lift a path from $S$ to the given seed by
Proposition~\ref{prop:block-evaluation} and repeat each mutable
exponent in its block. Under evaluation, the resulting ordinary
based cluster monomial gives the original monomial with its Weyl
normalization. Since the initial principal part of the lift is
skew-symmetric and acyclic, the lifted monomial belongs to the
Berenstein--Zelevinsky basis by
Qin~\citeyearpar[Theorems~1.4.1 and~3.1.3]{QinCompare}.

Each permutation within a block fixes the lifted monomial. As in
the proof of seed independence, its signed label is of the form
$\Delta a+w$, where $w$ is constant on each auxiliary block.
The product of the roots in each block is one. Hence evaluation
gives $C_a$, and the equality holds over $R_{\mathbf z}$ by
injectivity of the coefficient extension. Since $C_a$ is pointed
at $\gamma_S(a)$, we have $\gamma_S(a)=g$. Finally, by
\citep[Theorem~8.13]{yeyang}, the same cluster monomial is
$\vartheta_g^q$.
\end{proof}

For example, let $i<j$, $b=b_{ij}>0$, $r=r_i$ and $s=r_j$.
Put $Y_k=X_k'$ and let $Z$ be the variable obtained by mutating
first at $i$ and then at $j$. Let $c_k$ be obtained from $v_k$
by replacing its $i$th and $j$th entries by zero. Put
\[
 d=\min([-c_j]_+,rb[c_i]_+)=[-c_j]_+-[-c_j-rb[c_i]_+]_+ .
\]
A mutable row in its support would have index both below $i$ and
above $j$, so $d$ is frozen. Brackets denote Weyl normalization.

\begin{corollary}\label{cor:two-step-mixed-bar}
For $a,h\ge0$ and $a\ge bsh$, the bar-triangular lift of the
endpoint-normalized word $Y_i^aY_j^h$ is
\[
 \bigl[X(shd)Y_i^{\,a-bsh} Z^h\bigr].
\]
\end{corollary}
\begin{proof}
Write $g_k=-e_k^*+r_k[-v_k]_+$. The column at $j$ after mutation
at $i$ has entry $-b$ at $i$ and exterior part $c_j+rb[c_i]_+$.
The next negative endpoint is therefore
$bs\,g_i-e_j^*+s[-c_j-rb[c_i]_+]=bs\,g_i+g_j-sd$.
Its $i$th coordinate is $-bs$, so the inverse tropical mutation
fixes it. The displayed cluster monomial has label
$shd+(a-bsh)g_i+h(bs\,g_i+g_j-sd)=ag_i+hg_j$.
Apply Proposition~\ref{prop:cluster-monomial-both-bases}.
\end{proof}

\begin{theorem}
\label{thm:finite-companion-bases}
If the right companion $BR$ is of finite cluster type, then
$C^{\rm pt}_g=\vartheta_g^q$ for every $g\in M$ over $R_{\mathbf z}$.
\end{theorem}
\begin{proof}
A right companion of finite type admits an acyclic representative.
Since taking the right companion commutes with matrix mutation and
positive column scaling preserves arrow directions, the same sequence
of mutations gives an acyclic generalized reference seed.
In the mutable coordinates, applying $T_k$ and passing from $E_S^*$
to $E_{S'}^*$ gives
\[
 x_k'=-x_k,\qquad
 x_i'=x_i+[(BR)_{ik}]_+[x_k]_+-[-(BR)_{ik}]_+[-x_k]_+
 \quad(i\ne k).
\]
These are the tropical maps of the right companion. Thus the
projected cluster $g$-vectors are its ordinary $g$-vectors
\citep[Corollary~4.2]{NakanishiRupel}. Their cones cover
$(M/M_F)_{\mathbb R}$ by Hohlweg et~al.~\citeyearpar[Theorem~18]{HohlwegPilaudStella}.
Each maximal cone is unimodular in this quotient by
\citep[Proposition~8.8]{yeyang}.
Given $g\in M$, choose a maximal cone containing its projection.
By unimodularity the coordinates of this projection in the cone
are nonnegative integers. Take them as the mutable exponents of a
cluster monomial. Its full leading exponent differs from $g$ by a
frozen vector. Adjusting the frozen exponents and taking the Weyl
normalization gives a cluster monomial with leading exponent $g$.
The result follows from Proposition~\ref{prop:cluster-monomial-both-bases}.
\end{proof}

\subsection{The Tits form and the comparison of bases}
\label{subsec:tits-frozen}

In the case of finite type, the comparison follows from the
description of the cluster monomials. To deal with the case of
infinite type, we compare the coefficients of $X(f)$ for $f\in M_F$.

\begin{theorem}\label{thm:all-ranks-basis-comparison}
Let $S$ be an acyclic seed. Over $R_{\mathbf z}$ the equality
$C^{\rm pt}_g=\vartheta_g^q$ holds for every $g\in M$ if and only if
the right companion $BR$ is of finite type.
In infinite type there is a $g\in M\setminus M_F$ such that, for
every $f\in M_F$ and $j\ge1$, the element $C^{\rm pt}_{f+jg}$
differs from every theta function. If $BR$ has an affine component,
one can choose $g$ so that $[X(f)]C^{\rm pt}_{f+jg}=1$ for all such $f,j$.
\end{theorem}

Before proving Theorem~\ref{thm:all-ranks-basis-comparison}, we fix
some notation. Denote by $E_a^\downarrow$ the word in
\eqref{eq:block-lift} with the primed factors in decreasing order.
In what follows, we use the endpoint-normalized word
$E_a=\overline{E_a^\downarrow}$ with the primed factors in increasing
order and put $E[p]=E_{\gamma_S^{-1}(p)}$.
The first paragraph of the proof of
Proposition~\ref{prop:cluster-monomial-both-bases} shows that each
nonzero correction to $E_a^\downarrow$ has leading exponent
$\gamma_S(b)\in\gamma_S(a)+M_{S,0}^+$. Taking the bar fixes the
based monomials and sends $tR^+$ to
$t^{-1}R_{\mathbf z}^{\rm cl}[t^{-1}]$. Thus for $g=\gamma_S(a)$ we have
\begin{equation}\label{eq:frozen-triangular-expansion}
 C^{\rm pt}_g=E[g]+\sum_{k\in K_g}d_k E[g+\widetilde B k],
 \qquad d_k\in t^{-1}R_{\mathbf z}^{\rm cl}[t^{-1}].
\end{equation}
Here $K_g$ is a finite subset of $\ZZ_{\ge0}^n\setminus\{0\}$.
Each correction gives a unique $k$ with $\gamma_S(b)=g+\widetilde Bk$,
since the full columns of $\widetilde B$ are independent. Distinct
words give distinct $k$ by injectivity of $\gamma_S$.

Write $R=\operatorname{diag}(r_i)$, $U_{ij}=b_{ij}r_j$ for $i<j$,
and $U_{ij}=0$ otherwise. Put $L=R^{-1}U^TR$.
Then $BR=U-L$ and its Cartan counterpart is $A=2I-U-L$.
Since $RL=U^TR$, the Tits form is
\[
 q(x)=\tfrac12 x^TRAx=x^TR(I-U)x .
\]
We denote the highest degree in $t$ by $\deg_t$. A \emph{pure frozen
exponent} is an element of $M_F$, including $0$.

\begin{lemma}
\label{lem:pure-frozen-theta-coefficient}
Let $Q$ be a generic point in the positive chamber of a seed $S$.
Let $u\in M$ satisfy $\langle e_i,u\rangle\ge0$ for each mutable $i$.
For every $g\in M$ one has
\[
 [X(u)]\vartheta^q_{g,Q}=\delta_{g,u}.
\]
In particular this holds for every $u\in M_F$.
\end{lemma}
\begin{proof}
Suppose that a broken line contributes to the coefficient of $X(u)$.
We follow its last segment backwards from $Q$.
It lies on $Q+\mathbb R_{\ge0}u$. Along this ray all mutable coordinates
remain positive, so the segment meets no wall. For a frozen $u$ the
mutable coordinates are constant, and for $u=0$ the ray is the point $Q$.
Thus only the straight contribution of label $u$ occurs, with
coefficient one (using $\vartheta_0^q=1$).
\end{proof}

In the expansion of $E_a$, the shift in direction $i$ need not
be a multiple of $r_i$. Its residue modulo $r_i$ occurs in the
following degree formula.

\begin{proposition}
\label{prop:tits-frozen-degree}
Let $f\in M_F$ and suppose that $[X(f)]E_a\ne0$. Put
$g=\gamma_S(a)$ and $h_i=[-a_i]_+$. Write $f=g+\sum_i m_i v_i$,
where the $m_i$ are uniquely determined nonnegative integers.
Let $x_i=m_i/r_i$ and denote by $\beta_i$ the least nonnegative
residue of $m_i$ modulo $r_i$. Then
\begin{equation}\label{eq:tits-pure-degree}
 \deg_t[X(f)]E_a=-q(x)-\sum_i\frac{\beta_i(r_i-\beta_i)}{r_i}.
\end{equation}
The coefficient of this highest power of $t$ is $\prod_i z_{i,\beta_i}$.
\end{proposition}

\begin{proof}
We first show that $a_i\le0$ for all $i$. Indeed, if $a_i>0$,
then $X_i'$ does not occur in $E_a$. All the other exchange
factors have nonnegative $i$th coordinates, which contradicts
$f\in M_F$. Thus $E_a$ consists of a frozen factor and $h_i$
copies of $X_i'$ for each $i$. Starting from the negative endpoint
$w_i=-e_i^*+r_i[-v_i]_+$, the factor $(X_i')^{h_i}$ contributes
a shift $m_i v_i$ with $0\le m_i\le r_i h_i$. By compatibility,
the full columns are linearly independent. Hence $f$ determines
all the $m_i$.

Put $y=h-x$. Since the mutable part of $f$ is zero, we have
\begin{equation}\label{eq:tits-frozen-balance}
 h=Ly+Ux,\qquad (I-L)y=-(I-U)x.
\end{equation}
Indeed, the contribution of vertex $i$ to the $j$th coordinate
is $b_{ij}r_i y_i$ for $i<j$ and $b_{ji}r_i x_i$ for $i>j$.

We next compute the coefficient corresponding to the shift $m_i$
in the based expansion of $(X_i')^{h_i}$. It is given by
\[
 [Z^{m_i}]\prod_{d=1}^{h_i}P_i(t^{h_i+1-2d}Z).
\]
Indeed, for shifts $s_1,\ldots,s_{h_i}$ in word order,
$\Lambda(v_i,w_i)=-1$ gives the exponent
\[
 \sum_{d<e}\Lambda(w_i+s_d v_i,w_i+s_e v_i)
 =\sum_{d<e}(s_e-s_d)=\sum_{d=1}^{h_i}(2d-h_i-1)s_d.
\]
Reversing the order of the commuting polynomial factors gives
the above product.

Put $k_i=\lfloor x_i\rfloor$. Since the weights $h_i+1-2d$ are
strictly decreasing, moving one unit of degree from a later factor
to an earlier factor of degree less than $r_i$ increases the power
of $t$. Hence there is a unique choice giving the highest power
of $t$. We take degree $r_i$ in each of the first $k_i$ factors
and, if $\beta_i>0$, degree $\beta_i$ in the next factor. This
term has coefficient $z_{i,\beta_i}$ and degree
\[
 r_i k_i(h_i-k_i)+\beta_i(h_i-2k_i-1)
 =r_i x_i y_i-\frac{\beta_i(r_i-\beta_i)}{r_i}.
\]

For $i<j$ we have
$\Lambda(v_i,w_j)=0$, $\Lambda(w_i,v_j)=-r_i b_{ij}$ and
$\Lambda(v_i,v_j)=b_{ij}$. The frozen factor pairs trivially with
each $v_i$. For blocks $i<j$, endpoint normalization subtracts
$h_i h_j\Lambda(w_i,w_j)$ from
$\Lambda(h_iw_i+m_iv_i,h_jw_j+m_jv_j)$. Thus the total cross
exponent depends only on the shifts $m_i$ and equals
\[
 \sum_{i<j}b_{ij}(m_i-r_i h_i)m_j=-y^TRUx.
\]
It follows that the coefficient of $X(f)$ in the product has a unique
term of highest $t$-degree, with coefficient $\prod_i z_{i,\beta_i}$. Adding the degrees from
the individual blocks gives $y^TR(I-U)x$ minus the sum of
the residue terms. By $RL=U^TR$ and \eqref{eq:tits-frozen-balance},
we have
\[
 y^TR(I-U)x=x^TR(I-L)y
 =-x^TR(I-U)x=-q(x). \qedhere
\]
\end{proof}

We now estimate the degrees of the correction terms in
\eqref{eq:frozen-triangular-expansion}.

\begin{lemma}\label{lem:strict-tits-drop}
Let $x\in\ZZ_{\ge0}^n$, $Ax\le0$, $f\in M_F$ and
$g=f-\widetilde B Rx$. Every nonzero contribution at $X(f)$
from a correction in \eqref{eq:frozen-triangular-expansion} satisfies
\[
 \deg_t\bigl(d_k[X(f)]E[g+\widetilde B k]\bigr)\le -q(x)-1 .
\]
\end{lemma}
\begin{proof}
Consider a nonzero contribution at $f$ from a correction in
\eqref{eq:frozen-triangular-expansion}. Its word has a further shift
$\widetilde B m$ with $m\in\ZZ_{\ge0}^n$. Since
$f=g+\widetilde B(k+m)=g+\widetilde B Rx$ and the full columns are
independent, $k+m=Rx$. Thus $z=R^{-1}m$ lies in $[0,x]$,
even when some coordinates are fractional. Write $\beta_i$ for
the least nonnegative residue of $m_i$ modulo $r_i$.
Put $J=\{i:x_i>0\}$ and $s_i=z_i/x_i$ for $i\in J$.
Since $z_i=0$ off $J$ and $RL=U^TR$, expanding gives
\[
 2\bigl(q(z)-q(x)\bigr)
 =\sum_{i\in J}r_i x_i(-Ax)_i(1-s_i^2)
  +\sum_{\substack{i,j\in J\\i<j}}r_i U_{ij}x_ix_j(s_i-s_j)^2 .
\]
Both sums are nonnegative because $Ax\le0$ and $0\le s_i\le1$.
We thus have the three estimates
\[
 q(z)\ge q(x),\qquad
 \sum_i\frac{\beta_i(r_i-\beta_i)}{r_i}\ge0,\qquad
 \deg_t d_k\le-1 ,
\]
where the last inequality follows from
\eqref{eq:frozen-triangular-expansion}. By
Proposition~\ref{prop:tits-frozen-degree}, the degree of the
corresponding correction at $X(f)$ is
\[
 \deg_t d_k-q(z)-\sum_i\frac{\beta_i(r_i-\beta_i)}{r_i}
 \le -q(x)-1.
\]
Note that even if equality holds in the first two estimates,
$\deg_t d_k\le-1$ still makes this degree strictly less than $-q(x)$.
\end{proof}

\begin{theorem}
\label{thm:fundamental-coeff}
Fix $f\in M_F$. For $x\in\ZZ_{\ge0}^n$ with $Ax\le0$, put
$g=f-\widetilde B Rx$. Then $[X(f)]C^{\rm pt}_g$ has highest
$t$-degree $-q(x)$ with leading coefficient one. In particular,
if $q(x)=0$, this coefficient of $X(f)$ equals $1$.

If $q$ is positive semidefinite, then for every $g\in M$,
\[
 [X(f)]C^{\rm pt}_g=
 \begin{cases}
  1 & \text{if }g=f-\widetilde B Rx
      \text{ for some }x\in\ZZ_{\ge0}^n\cap\ker A,\\
  0 & \text{otherwise}.
 \end{cases}
\]
\end{theorem}

\begin{proof}
Let $x\in\ZZ_{\ge0}^n$ satisfy $Ax\le0$ and put $g=f-\widetilde B Rx$.
We first compute the contribution of $E[g]$. Set
\[
 y=x-(I-L)^{-1}Ax,\qquad h=x+y .
\]
Since $L_{ji}=b_{ij}r_i$ for $i<j$ and $L$ is strictly lower
triangular, $(I-L)^{-1}=I+L+\cdots+L^{n-1}$ has nonnegative
integral entries. Thus $y$ is integral and $y\ge x$.
As $(I-L)y=(I-L-A)x=-(I-U)x$, we get
$(I-L)h=(U-L)x=BRx$. The word with $h_i$ primed factors at $i$
and no unprimed mutable factors therefore has leading mutable
exponent $-(I-L)h=-BRx$. Its required frozen factor has exponent
$g-\sum_i h_iw_i\in M_F$, where $w_i=-e_i^*+r_i[-v_i]_+$.
By bijectivity of $\gamma_S$ the normalized word is $E[g]$.
For each $i$, we choose $x_i$ positive endpoints and $y_i$
negative endpoints. This gives the shift $Rx$ in column coordinates.
Since each exchange coefficient is either $1$ or a formal parameter,
all the summands have coefficients in $\ZZ_{\ge0}[\mathbf z,t^{\pm1}]$.
In particular, $[X(f)]E[g]\ne0$. As all the residues are zero,
Proposition~\ref{prop:tits-frozen-degree} shows that the highest
term of this coefficient is $t^{-q(x)}$.

On the other hand, there are only finitely many correction terms.
Summing the estimates in Lemma~\ref{lem:strict-tits-drop}, we obtain
\[
 [X(f)]\bigl(C^{\rm pt}_g-E[g]\bigr)
 \in t^{-q(x)-1}R_{\mathbf z}^{\rm cl}[t^{-1}].
\]
Hence the correction terms cannot cancel $t^{-q(x)}$, whose
coefficient is one. Since the bar involution fixes each based
monomial, $[X(f)]C^{\rm pt}_g$ is invariant under $t\mapsto t^{-1}$.
If $q(x)=0$, this coefficient contains no positive powers of $t$
and therefore no negative powers either. Thus it is equal to $1$.

Finally suppose $q$ is positive semidefinite and let $g$ be arbitrary.
By \eqref{eq:tits-pure-degree} every nonzero standard-word coefficient
at $f$ has degree at most zero. All corrections in
\eqref{eq:frozen-triangular-expansion} thus have strictly negative
degree at $f$ whenever they contribute. If $[X(f)]C^{\rm pt}_g$
is nonzero, its highest degree is nonnegative by bar invariance.
Thus its highest degree is zero, and only $E[g]$ can supply the constant term.
For the shift $m$ of $E[g]$ at $f$, degree zero in \eqref{eq:tits-pure-degree}
requires all residues to vanish and $q(R^{-1}m)=0$. Since $RA$ is symmetric
positive semidefinite, this means $m=Rx$ with
$x\in\ZZ_{\ge0}^n\cap\ker A$. Conversely, the first part gives
coefficient one for each such $g=f-\widetilde B Rx$.
\end{proof}

\begin{proof}[Proof of Theorem~\ref{thm:all-ranks-basis-comparison}]
If $BR$ is of finite type, the assertion follows from
Theorem~\ref{thm:finite-companion-bases}. Suppose now that $BR$ is
of infinite type. By Fomin and Zelevinsky~\citeyearpar[Theorem~1.4]{FZFinite},
at least one component of $A$ is of infinite type. We choose an
affine component if one exists. Otherwise, we choose an indefinite
component.

Restrict the matrices temporarily to this component. The matrix
$H=R^{1/2}(U+L)R^{-1/2}$ is symmetric and
$RA=R^{1/2}(2I-H)R^{1/2}$. Thus $2-\rho$ is the least eigenvalue
of $2I-H$, where $\rho$ is the Perron eigenvalue of $U+L$.
By the classification of symmetrizable Cartan matrices
\citep[Chapter~4]{KacInfinite}, $\rho=2$ in affine type and
$\rho>2$ in indefinite type. In the former case take $x$ to be the
primitive positive integral null root. In the latter case a positive
Perron vector $v$ satisfies $Av=(2-\rho)v<0$. A sufficiently close
rational approximation preserves both strict inequalities, so clearing
denominators gives an integral $x>0$ with $Ax<0$ on this component.

Extend $x$ by zero on the other components. Then $Ax\le0$ and
$g=-\widetilde B Rx$ is nonfrozen. Indeed, as in the proof of
Theorem~\ref{thm:fundamental-coeff},
\[
 h=2x-(I-L)^{-1}Ax\ge2x,\qquad BRx=(I-L)h\ne0,
\]
since $x\ne0$ and $I-L$ is invertible.
For $f\in M_F$ and $j\ge1$, put $p=f+jg=f-\widetilde B R(jx)$.
We apply the first part of Theorem~\ref{thm:fundamental-coeff} to
$jx$. If the chosen component is affine, then $q(x)=0$ and hence
$[X(f)]C^{\rm pt}_p=1$, even when another component is indefinite.
If it is indefinite, then $q(x)<0$ and the highest term of the
coefficient is $t^{-j^2q(x)}$.

If $C^{\rm pt}_p=\vartheta^q_u$, pointedness of the two expansions
gives both $u-p\in\mathsf P_S$ and $p-u\in\mathsf P_S$.
Independence of the full columns implies
$\mathsf P_S\cap(-\mathsf P_S)=\{0\}$, hence $u=p$.
But $p\ne f$, so Lemma~\ref{lem:pure-frozen-theta-coefficient}
gives $[X(f)]\vartheta^q_p=0$, a contradiction.
\end{proof}

Together with Theorems~\ref{thm:acyclic-upper-theta-basis},
\ref{thm:acyclic-bar-basis} and~\ref{thm:acyclic-bar-invariance}
and Proposition~\ref{prop:cluster-monomial-both-bases}, this proves
Theorem~A.

\subsection{Specialization of the triangular basis}
\label{subsec:bar-specialization}

In indefinite type, the highest power of $t$ distinguishes the two
bases. After the specialization $t=1$, however, terms of different
degrees may cancel. To exclude this possibility, we first prove
Laurent positivity for the ordinary lift.

\begin{lemma}
\label{lem:ordinary-bar-positive}
In the ordinary lift of an acyclic seed $S$, every coefficient
$[\widehat X(m)]\widehat C_b$ belongs to $\ZZ_{\ge0}[u^{\pm1}]$.
\end{lemma}
\begin{proof}
The lifted principal part is acyclic and skew-symmetric. By
Lemma~\ref{lem:block-form} the extended matrix has full column
rank and the compatibility matrix is $\ell I$. By
Qin~\citep[Theorems~1.4.1 and~3.1.3 and the proof of the latter]{QinCompare},
the ordinary bar basis is the triangular basis obtained from the
localized dual canonical basis by coefficient correction.
Its multiplication coefficients are nonnegative by
\citep[Theorems~8.3.2 and~9.1.2]{QinCorrection}, with $q^{1/2}=u$
in that notation. Here we include frozen powers in the labels.
Indeed, moving a frozen monomial into a based element translates
its label and contributes only a power of $u$, by compatibility
and uniqueness of the bar lift. This also applies to the auxiliary
frozen variables.

Write $\widehat C_b=\sum_m c_m(u)\widehat X(m)$. Since this sum
is finite, we can choose $e$ such that $e$ and all the $e+m$ in
the sum have nonnegative mutable coordinates. Then
\[
 \widehat X(e)\widehat C_b
 =\sum_m u^{\widehat\Lambda_S(e,m)}c_m(u)\widehat X(e+m).
\]
Both factors on the left belong to the ordinary basis. The cluster
monomials on the right are distinct elements of the same basis.
Thus the coefficients on the right are structure constants.
Removing the powers of $u$ gives the assertion.
\end{proof}

\begin{lemma}
\label{lem:bar-root-aggregate}
For any signed label $a$ and any $b\in M$, the coefficient
$[X(b)]C_a$ admits a $\Gamma$-invariant representative in
$\ZZ_{\ge0}[t^{\pm1},q_{ip}^{\pm1}]$. In particular,
$[X(b)]C_a$ is nonzero if and only if its specialization at
$t=1$ is nonzero.
\end{lemma}
\begin{proof}
Before imposing the reciprocal relations, form the finite sum
\[
 F_b(u,\mathbf q)=\sum_{w\in W}
 [\widehat X(\Delta b+w)]\widehat C_{\Delta a}\ q^w .
\]
It is root-positive by Lemma~\ref{lem:ordinary-bar-positive}.
The group $G$ fixes $\Delta a$ and $\Delta b$. By equivariance of
the standard words and uniqueness of the bar lift it fixes
$\widehat C_{\Delta a}$. Thus $F_b$ is invariant under the
corresponding root permutations $\Gamma$, already before passing
to $\mathscr A_{\mathrm{rec}}$.

By the grading in Lemma~\ref{lem:bar-evaluation}, the terms in
$F_b$ are precisely those which project to $b$. By the same lemma,
evaluating their sum in $K$ gives $[X(b)]C_a$ with $t=u^\ell$.
For each $d$, the coefficient of $u^d$ in $F_b$ is root-positive
and $\Gamma$-invariant. By Lemmas~\ref{lem:universal-reciprocal-invariants}
and~\ref{lem:positive-invariant-specialization}, every nonzero
coefficient remains nonzero in $K$. Since $[X(b)]C_a\in R_{\mathbf z}$,
we must have $\ell\mid d$ whenever this coefficient is nonzero.
Replacing $u^{\ell j}$ by $t^j$ gives the required representative.
The last assertion follows by applying
Lemma~\ref{lem:positive-invariant-specialization} once more.
\end{proof}

This argument preserves support over the formal coefficient ring.
It does not imply positivity in the middle coefficients $z_{i,s}$,
as explained in the remark after
Lemma~\ref{lem:positive-invariant-specialization}.

\begin{corollary}\label{cor:classical-comparison}
Let $C_g^{\rm cl}=C_g^{\rm pt}|_{t=1}$ at an acyclic seed.
Over $R_{\mathbf z}^{\rm cl}$ we have
\[
 C_g^{\rm cl}=\vartheta_g^{\rm cl}\ \text{for every }g\in M
 \quad\Longleftrightarrow\quad BR\text{ is of finite cluster type}.
\]
In infinite type the same ray as in Theorem~A separates the bases.
\end{corollary}
\begin{proof}
Both families specialize to bases by
Corollary~\ref{cor:acyclic-classical-fiber} and Theorem~A.
In finite type the assertion follows by specialization.
Otherwise let $p=f+jg$ be as in the proof of
Theorem~\ref{thm:all-ranks-basis-comparison}. By
Lemma~\ref{lem:bar-root-aggregate}, $[X(f)]C_p^{\rm cl}\ne0$,
whereas $[X(f)]\vartheta_p^{\rm cl}=0$ by
Lemma~\ref{lem:pure-frozen-theta-coefficient} and
\citep[Lemma~8.10]{yeyang}. The leading coefficients
remain one, so pointedness excludes every other theta label as well.
\end{proof}

\begin{example}
\label{ex:affine-path-bases}
Consider the seed with principal coefficients given by
$b_{12}=b_{23}=1$, $b_{13}=0$ and $(r_1,r_2,r_3)=(2,1,2)$.
We take $1+pZ+Z^2$ and $1+wZ+Z^2$ as the exchange polynomials
at the two end vertices, respectively. The primitive null root is
$\delta=(1,2,1)$. The standard word with $2\delta_i$ primed factors
at vertex $i$ has pointed degree $g=(-2,0,2;0,0,0)$. For
$f=(0,0,0;2,2,2)$, the coefficient of $X(f)$ in this word is
\[
 t^{-8}(t^2+p^2+t^{-2})(t^4+t^2+2+t^{-2}+t^{-4})(t^2+w^2+t^{-2}).
\]
By Theorem~\ref{thm:fundamental-coeff}, $[X(f)]C^{\rm pt}_g=1$,
whereas $[X(f)]\vartheta_g^q=0$. This example also shows how
cancellation occurs in lower degrees. For instance, the coefficient
of $t^{-2}$ in the above polynomial is $p^2+1+w^2$. Hence the
correction terms contribute $-(p^2+1+w^2)$ in this degree.
The Cartan product of the right companion is $2$ on each of the
two edges, and the end vertices are not adjacent.
\end{example}

\subsection{Explicit frozen coefficients in rank two}
In this subsection, we compute some frozen coefficients explicitly
in rank two. Let $b=b_{12}>0$. By \citep{FZFinite}, the right
companion is of finite type if and only if $b^2r_1r_2<4$.
For the classical theta and greedy bases, see
\citep[Proposition~2.38 and Theorem~4.1]{blmpositivity}.

Put $r=r_1$ and $s=r_2$. Let $P(Z)=\sum p_iZ^i$ and
$Q(Z)=\sum q_jZ^j$ be the two exchange polynomials. For positive
integers $x,y$, let $g$ have mutable part $(-by,bx)$ and zero
frozen coordinates. Then $f=g+xv_1+yv_2$ is a frozen exponent.
For $m\ge1$, put $[m]_t=t^{m-1}+t^{m-3}+\cdots+t^{1-m}$.

\begin{proposition}\label{thm:rank-two-bases}
The following formulas hold for any compatible frozen extension.
If $b\ge2$, take $(x,y)=(1,1)$. Then
\[
 [X(f)]C^{\rm pt}_g
 =p_1q_1[\lfloor b/2\rfloor]_t[\lceil b/2\rceil]_t.
\]
Suppose that $b=1$. If $r,s\ge2$ and $(x,y)=(2,2)$, then
$[X(f)]C^{\rm pt}_g=p_2q_2$. If $r\ge4$, $s=1$ and $(x,y)=(4,2)$,
then $[X(f)]C^{\rm pt}_g=p_4$.
\end{proposition}

\begin{proof}
In each of the three cases, the multiplicities of $X_1'$ and
$X_2'$ in $E[g]$ are $a=by$ and $h=rba-bx>0$, respectively. For $L=P,Q$ put
$H^L_{a,i}=[Z^i]\prod_{d=1}^aL(t^{a+1-2d}Z)$.
The coefficient at $g+iv_1+jv_2$ in this word is
\begin{equation}\label{eq:rank-two-formal-standard}
 t^{-b(ra-i)j}H^P_{a,i}H^Q_{h,j}.
\end{equation}
Indeed, the negative endpoints $w_l=-e_l^*+r_l[-v_l]_+$ satisfy
$\Lambda(v_1,w_2)=0$ and $\Lambda(w_1,v_2)=-rb$.
Since $\Lambda(v_1,v_2)=b$, the Weyl normalization gives the displayed
mixed power. The frozen factor pairs trivially with both columns.

By \eqref{eq:frozen-triangular-expansion} and the independence of
$v_1,v_2$, a correction can contribute to the coefficient of $X(f)$
only if its leading exponent is $g+iv_1+jv_2$ with $0\le i\le x$ and
$0\le j\le y$. Consider first $j=0$. The polynomials $H^P_{a,i}$
are bar-invariant, since the bar reverses the order of the factors.
If $i>0$ were the least index with a nonzero correction in this row,
its multiplier would be bar-invariant and would contain only strictly
negative powers of $t$, a contradiction. For $j=y$ and $i<x$,
the standard word contains no $X_1'$ and cannot supply the missing
shift $(x-i)v_1$. The correction with leading exponent $f$ contributes
only in strictly negative degrees.

If $b\ge2$, then $y=1$, so there are no intermediate rows. The standard coefficient
at $f$ is $t^{-h}p_1q_1[b]_t[h]_t$, where $h\ge b$. After removing
$p_1q_1$, the coefficient at each nonnegative power $t^{b-2-2j}$ is
$j+1$. These are exactly the nonnegative powers of
$[\lfloor b/2\rfloor]_t[\lceil b/2\rceil]_t$. Bar invariance
determines the remaining coefficients.

Suppose now that $b=1$. Since $y=2$, it remains to consider
$j=1$. Each contributing word contains exactly one copy of $X_1'$.
Put $d=x-i$. The required shift is $dv_1+v_2$, so the multiplicity
$h'=r-d$ of $X_2'$ must be positive. By
\eqref{eq:rank-two-formal-standard}, the coefficient of $X(f)$
in this word is $t^{-h'}p_dq_1[h']_t$, of degree $-1$. Thus all
correction terms at $X(f)$ have strictly negative degree.
When $r,s\ge2$, the top terms of $H^P_{2,2}$ and $H^Q_{h,2}$ are
$t^2p_2$ and $t^{2h-2}q_2$. When $r\ge4$ and $s=1$, the top terms
of $H^P_{2,4}$ and $H^Q_{h,2}$ are $t^4p_4$ and $t^{2h-4}$.
Multiplying by $t^{-2h}$ and using bar invariance gives $p_2q_2$
in the first case and $p_4$ in the second.
\end{proof}

\begin{example}\label{ex:cubic-frozen}
Take principal coefficients, $b=1$, $P=1+pZ+Z^2$ and
$Q=1+uZ+uZ^2+Z^3$, where $u$ is now a middle coefficient.
For $x=(1,1)$ we have $Ax=(-1,0)$ and $q(x)=-1$. Put
$g=(-3,2;0,0)$ and $f=(0,0;2,3)$. Since $g=f-\widetilde B Rx$,
Theorem~\ref{thm:fundamental-coeff} gives
\[
 c_j=[X(jf)]C^{\rm pt}_{jg},\qquad
 \deg_t c_j=j^2,\qquad [t^{j^2}]c_j=1\quad(j\ge1).
\]
In contrast, $[X(jf)]\vartheta^q_{jg}=0$.

For example, we have $c_1=t+t^{-1}$. To see this, note that
equality $q(z)=q(x)$ in Lemma~\ref{lem:strict-tits-drop} forces
$s_1=1$ and $s_2=s_1$. Thus for each nonzero correction the
corresponding standard coefficient has integral degree strictly
less than one. After multiplication by the correction coefficient,
its degree is strictly negative.

In \eqref{eq:rank-two-formal-standard}, we have $(a,h)=(3,4)$ and
shifts $(2,3)$. The first block contributes only even powers of $t$
and the second only odd powers. The mixed exponent is $-12$.
Hence the constant term vanishes, and the formula for $c_1$ follows
from bar invariance. More generally, $c_j|_{t=1}\ne0$ by
Lemma~\ref{lem:bar-root-aggregate}.
\end{example}

\subsection{The case of two quadratic exchange polynomials}
\label{sec:explicit-noncluster-example}

Consider the seed without frozen variables given by
\begin{equation}\label{eq:quadratic-example-data}
 B=\Lambda=\begin{pmatrix}0&1\\-1&0\end{pmatrix},\qquad
 r_1=r_2=2,\qquad
 P_1(Y)=1+zY+Y^2,\quad P_2(Y)=1+wY+Y^2.
\end{equation}
Here $z=z_{1,1}$ and $w=z_{2,1}$ are algebraically independent,
$B^T\Lambda=I_2$, and $R_{\mathbf z}=\QQ[t^{\pm1},z,w]$.
Write $X(a,b)=X(ae_1^*+be_2^*)$, so that
\begin{equation}\label{eq:quadratic-example-torus}
 X(a,b)X(c,d)=t^{ad-bc}X(a+c,b+d).
\end{equation}
The scattering degrees are $v_1=(0,-1)$ and $v_2=(1,0)$.
Let $Q=(Q_1,Q_2)$ be a generic point in the initial positive
chamber such that $0<Q_1<Q_2$. For simplicity, we write
$\vartheta_p=\vartheta^q_{p,Q}$. Mutating the initial seed at
$1$ and at $2$, respectively, we obtain
\begin{align}
 X_1'&=X(-1,2)+zX(-1,1)+X(-1,0)
       =\vartheta_{(-1,2)},\label{eq:quadratic-example-first-mutations}\\
 X_2'&=X(2,-1)+wX(1,-1)+X(0,-1)
       =\vartheta_{(0,-1)}.\notag
\end{align}

Put $\delta=(-1,1)$.

\begin{lemma}
\label{lem:quadratic-example-five-paths}
The theta function with label $\delta$ is
\begin{equation}\label{eq:quadratic-example-theta}
 \vartheta_\delta
 =X(-1,1)+zX(-1,0)+X(-1,-1)+wX(0,-1)+X(1,-1).
\end{equation}
\end{lemma}
\begin{proof}
We use the positive representative of Theorem~\ref{thm:seed-positive}.
By~\citep[Section~7.2, before Definition~7.6]{yeyang}, there are
no additional factors of pure degree. Thus every outgoing wall
has degree $(\beta,-\alpha)$ with $\alpha,\beta>0$ and lies in
the second quadrant. The first coordinate of the exponent is
initially $-1$ and never decreases. If the broken line bends
before reaching the vertical wall, the first coordinate of its
velocity becomes nonpositive while $x_1<0$. It can then no longer
reach $Q$. For the same reason, it cannot return to the vertical
wall after crossing it. In the half-plane $x_1>0$, only the
horizontal ray remains. At the vertical wall, we obtain
\[
 X(-1,1)P_1(t^{-1}X(v_1))
   =X(-1,1)+zX(-1,0)+X(-1,-1).
\]
The Weyl factors cancel the powers of $t^{-1}$.
For example, $t^{-1}zX(-1,1)X(0,-1)=zX(-1,0)$.
Only the last exponent allows the broken line to cross the
horizontal wall from below. At this crossing, we obtain
\[
 X(-1,-1)P_2(t^{-1}X(v_2))
   =X(-1,-1)+wX(0,-1)+X(1,-1).
\]
The five terms in \eqref{eq:quadratic-example-theta} correspond,
in order, to crossings of the vertical wall at heights
$Q_1+Q_2,Q_2,Q_2-Q_1,-Q_1,-Q_1-Q_2$. The last two broken lines
bend again at $(Q_1,0)$ and $(Q_1+Q_2,0)$, respectively. Thus for
$0<Q_1<Q_2$ we obtain precisely these five contributions at every
sufficiently high order.
\end{proof}

\begin{lemma}
\label{lem:quadratic-example-noncluster-label}
The label $\delta$ does not belong to any reachable cluster cone.
In particular, $\vartheta_\delta$ is not a based cluster monomial.
\end{lemma}
\begin{proof}
The recurrence of~\citep[Lemma~8.9]{yeyang} gives the labels
\[
 e_1^*,\qquad u_j=(-j,j+1),\qquad
 \ell_j=(-j,j-1)\quad(j\ge0).
\]
The upper sequence starts with $u_0=(0,1),u_1=(-1,2)$.
The lower sequence starts with $\ell_0=(0,-1),\ell_1=(-1,0)$.
Both satisfy $h_{j+1}=2h_j-h_{j-1}$.
The reachable maximal cones are
\[
 \Cone(e_1^*,u_0),\quad\Cone(e_1^*,\ell_0),\quad
 \Cone(u_j,u_{j+1}),\quad\Cone(\ell_j,\ell_{j+1}).
\]
The sums of the coordinates of $u_j$ and $\ell_j$ are $1$ and
$-1$, respectively. Hence none of the above cones contains
$\delta$. The second assertion follows from
Theorem~\ref{thm:variables-theta}.
\end{proof}

Multiplying the two exchange expressions by
\eqref{eq:quadratic-example-torus} and using the initial chamber
monomials gives
\begin{align}
 \vartheta_{(-1,2)}\vartheta_{(0,-1)}
 ={}&t\vartheta_\delta+t^{-3}\vartheta_{(1,1)}
      +t^{-1}w\vartheta_{(0,1)}\notag\\
    &+t^{-1}z\vartheta_{(1,0)}+zw\vartheta_0.
 \label{eq:quadratic-example-theta-product}
\end{align}
Here the constant term comes from the two middle terms, whose
exponents pair to zero. Before reciprocity it is
$(q_{11}+q_{12})(q_{21}+q_{22})$.

Setting $t=1$ in \eqref{eq:quadratic-example-theta} gives
\[
 \vartheta_\delta^{\mathrm{cl}}
 =\frac{x_1^2+x_2^2+zx_2+wx_1+1}{x_1x_2},
 \qquad x_i=x^{e_i^*}.
\]
The five structure constants in \eqref{eq:quadratic-example-theta-product}
also survive at $t=1$. The further specialization $z=w=0$ removes two
Laurent monomials of $\vartheta_\delta$ and three theta summands of the
product. On the diagonal $z=w=h$, the Laurent polynomial
\eqref{eq:quadratic-example-theta} gives the element $X_\delta$ of
Bai et~al.~\citeyearpar[Lemma~3.1]{BCDXKronecker}, with $t=q^{1/2}$.

We next compare the two bases along the imaginary ray. Put
$D=\vartheta_\delta$ with $\delta=(-1,1)$. We continue to regard
$z$ and $w$ as independent indeterminates. To distinguish the two
labelings, we denote by $C^{\mathrm{st}}_a$ the bar-triangular
basis element with signed standard-word label $a$. For $k\ge1$,
let $T_k$ be the monic polynomial determined by
$T_k(u+u^{-1})=u^k+u^{-k}$. In particular, $T_1(x)=x$ and
$T_2(x)=x^2-2$.

\begin{proposition}\label{prop:comparison-imaginary}
For every integer $k\ge1$ one has $\vartheta_{k\delta}=T_k(D)$.
Moreover,
\[
 C^{\mathrm{st}}_{(-1,-1)}=\vartheta_\delta,\qquad
 C^{\mathrm{st}}_{(-2,-2)}=\vartheta_{2\delta}+1.
\]
\end{proposition}

\begin{proof}
We first show that the expression for $D$ has the same form
after mutation. Let $(A,B)$ be a pair of consecutive variables
along the alternating mutation path, with exchange coefficients
$a,b$, respectively. If we mutate $A$ to $U$ and pass to the
ordered pair $(B,U)$, the coefficients $a,b$ are interchanged
and the skew form is preserved. We use brackets to denote the
Weyl normalization of quasi-commuting bar-invariant factors. Put
\[
 D_{a,b}(A,B)=X_{A,B}(-1,1)+aX_{A,B}(-1,0)+X_{A,B}(-1,-1)
          +bX_{A,B}(0,-1)+X_{A,B}(1,-1).
\]
If $V$ is the separate mutation of $B$, substitution of the exchange
sums gives the following two expressions for this element.
\[
 [A B^{-1}]+bB^{-1}+[U B^{-1}]
 =D_{a,b}(A,B)
 =[A^{-1} B]+a A^{-1}+[A^{-1} V].
\]
Brackets on either side only involve variables in a common cluster.
For example, $[UB^{-1}]$ has based exponents $(-1,1),(-1,0),(-1,-1)$,
with coefficients $1,a,1$. In the cluster $(B,U)$, mutation at
the second variable gives $A$. Thus the right-hand expression
for $(B,U)$ coincides with the left-hand expression for $(A,B)$.
It follows that $D_{a,b}(A,B)=D_{b,a}(B,U)$. Repeating this argument
in both directions gives the five-term expression in every ordered
adjacent cluster.

Recall from Lemma~\ref{lem:pure-frozen-theta-coefficient} that,
for $u$ in the closed positive chamber of a seed, the coefficient
of $X(u)$ in a finite theta sum is the coefficient of the theta
function labeled by $u$ in that seed.

We claim that in the initial seed, for any $j,l\ge1$,
\[
 [X(l\delta)]\vartheta_{j\delta}=\delta_{jl}.
\]
Indeed any broken line contributing to this coefficient starts with
exponent $j\delta$ and ends with $l\delta$. Every increment has first
coordinate nonnegative and second coordinate nonpositive. Hence all
intermediate exponents $m$ have $m_1<0$ and $m_2>0$. Since the
velocity is $-m$, every point of the path has positive second
coordinate. It meets no horizontal incoming wall. At any nontrivial
bend at $P$, the added exponent is $-cP$ for some $c>0$. This holds
on the positive vertical incoming wall and on every outgoing wall,
whose support is the negative ray of its degree. Now $\det(P,m)$
is constant along each segment and across each bend. Its final value
is $\det(Q,l\delta)=l(Q_1+Q_2)>0$. Consequently
$\det(m,m-cP)=c\det(P,m)>0$. Each bend would strictly increase
the polar angle of the exponent in the open second quadrant.
The initial and final angles are equal. Thus only the straight path
can contribute.

By Theorem~\ref{thm:acyclic-upper-theta-basis}, $D=\vartheta_\delta$
is a middle theta function. Applying
Lemma~\ref{lem:global-positive-theta-summands} to each positive power
of $D$ and using $\vartheta_0=1$, we see that $T_k(D)$ has a finite
theta expansion with the same coefficients in every seed under
tropical relabeling. We determine these coefficients as follows.
In every ordered adjacent seed, all Laurent exponents of $D$ lie in
$x+y\le0$. On the boundary $x+y=0$ its two terms are $U_0+U_0^{-1}$
for the based monomial $U_0=X_{A,B}(-1,1)$. Taking the degree-zero
part on this half-space is multiplicative. Therefore the boundary
part of $T_k(D)$ is $U_0^k+U_0^{-k}$. It has zero constant term
and contains no nonzero nonnegative exponent. Applying
Lemma~\ref{lem:pure-frozen-theta-coefficient} in each reachable seed,
we conclude that no cluster monomial, including the unit, occurs
in the theta expansion of $T_k(D)$.
By Lemma~\ref{lem:quadratic-example-noncluster-label}, the remaining
integral labels are $j\delta$ for $j\ge1$. Indeed, consecutive
vectors in the two sequences span unimodular cones which cover the
second quadrant except for their common limiting ray. The cones
adjacent to the coordinate axes cover the other quadrants. By the
claim, the coefficient of $\vartheta_{l\delta}$ is precisely the
coefficient of $X(l\delta)$ in the initial seed. This coefficient
is one for $l=k$ and zero otherwise.

It remains to compute the two bar-triangular basis elements.
Put $v=t^{-1}$ and use increasing order on primed variables.
The product formula \eqref{eq:quadratic-example-theta-product} gives
\[
 vX_1'X_2'-D=v^4 X(1,1)+v^2wX(0,1)+v^2zX(1,0)+vzw.
\]
Here $vX_1'X_2'$ is the endpoint-normalized standard word. The
four correction terms have height zero and involve only strictly
positive powers of $v$. Since $D$ is bar-invariant by its five-term
expression, uniqueness gives $C^{\mathrm{st}}_{(-1,-1)}=D$.

For the second equality, we show in Appendix~\ref{app:quadratic}
that $D^2-1-E_{(-2,-2)}$ is a sum of standard words of height
below $8$ with coefficients in $v\QQ[v,z,w]$.
Bar invariance gives $C^{\mathrm{st}}_{(-2,-2)}=D^2-1
=\vartheta_{2\delta}+1$.
\end{proof}

In this example the primitive null root of the right companion is
$x=(1,1)$, whereas $-BRx=2\delta$. Since $q$ is positive semidefinite
and $\ZZ_{\ge0}^2\cap\ker A=\ZZ_{\ge0}x$,
Theorem~\ref{thm:fundamental-coeff} gives, for $j\ge1$,
\[
 [X(0)]C^{\rm pt}_{j\delta}=
 \begin{cases}1&\text{if }j\text{ is even},\\
               0&\text{if }j\text{ is odd}.
 \end{cases}
\]
Thus the constant term separates the bases at every even multiple,
although they agree at $\delta$. The specialization $z=w$ gives
the generalized Kronecker setting of Bai et~al.~\citeyearpar{BCDXKronecker}.

\subsection{The ordinary Kronecker normalization}
\label{subsec:ordinary-kronecker}
For comparison, consider the ordinary Kronecker seed without frozen
variables. We take $b_{12}=-2$, $r_1=r_2=1$ and
$Z(a)Z(b)=v^{-\det(a,b)}Z(a+b)$. Here $B^T\Lambda=2I_2$.
For $p=(1,-1)$, put $D_{\rm K}=Z(p)+Z(-p)+Z(-1,-1)$. By
\citep[(6.4) and Proposition~6.1]{BZTriangular}, the triangular
basis element with signed label $(-2,-2)$ has pointed label $2p$
and is equal to $D_{\rm K}^2-1$.

In the annulus model, we specialize the two central frozen variables
to one and put $v=\tau^{-2}$, where $\tau$ is the parameter in
\citep[Examples~5.4, 5.8 and Lemmas~6.7, 8.4]{mandelqin}.
Then $\vartheta_{2p}=D_{\rm K}^2-2$. Only the products
$Z(p)Z(-p)$ and $Z(-p)Z(p)$ contribute to the constant term of
$D_{\rm K}^2$. Hence the constant terms of the triangular basis
element and the theta function are $1$ and $0$, respectively.
This corrects the identification suggested in
\citep[Section~7.3]{burcrofflee}, the first version of
\citep{BurcroffLeeQuantum}.

\section{Theta expansions in the upper algebra}
\label{sec:theta-expansions}

In this section, we prove Theorems~D and~E. Throughout the rest
of the paper, we impose Assumption~\ref{ass:DM-type-normalization}
unless otherwise stated. We do not assume that an acyclic seed is
reachable.

By~\citep[Corollaries~7.17--7.18]{yeyang}, we can compare a theta
function, and hence a finite sum of theta functions, in two adjacent
seeds. For an element of the upper algebra, however, the two theta
expansions may be infinite. In view of~\citep[Remark~7.19]{yeyang},
we shall compare them one transverse degree at a time.

\subsection{Independence of the coefficients under mutation}
\label{sec:upper-intrinsic-coefficients}

Let $\mathbb A=R_{\mathbf z}$ or $k(t)$ and put
$\mathcal U_{q,\mathbb A}=\bigcap_s\iota_s(\T_{s,\mathbb A})$.
Denote by $\vartheta_p^{q,S}$ the theta function with label $p$ and
endpoint in the positive chamber of $S$. By~\citep[Proposition~6.13
and Lemma~6.14]{yeyang}, it is independent of the choice of a generic
point in this chamber. Moreover, we have
\[
 \vartheta_p^{q,S}=X(p)+\sum_{0\ne a\in\mathsf P_S}b^S_{p,a}X(p+a).
\]
For $f=\sum f_m X(m)\in\T_{S,\mathbb A}$, put $E_S(f)=\supp_S(f)$.
In the theta expansion of $f$, the coefficient $c_{S,p}(f)$ of
$\vartheta_p^{q,S}$ is zero if $p\notin E_S(f)+\mathsf P_S$.
Comparing the coefficients of $X(p)$, we obtain
\begin{equation}\label{eq:upper-recursion}
 c_{S,p}(f)=f_p-\!
 \sum_{\substack{0\ne a\in\mathsf P_S\\p-a\in E_S(f)+\mathsf P_S}}
 c_{S,p-a}(f)b^S_{p-a,a}.
\end{equation}
Since each $p$ has only finitely many predecessors in
$E_S(f)+\mathsf P_S$, \eqref{eq:upper-recursion} determines all
the coefficients successively. To compare these coefficients under
mutation, we group the terms modulo the corresponding exchange column.

Fix $S'=\mu_k(S)$ and put
\[
 \pi:M\longrightarrow\overline M=M/\ZZ v_k,\qquad
 \overline P=\sum_{i\ne k}\ZZ_{\ge0}\pi(v_i).
\]
Here $i$ runs over the mutable vertices. Since $\Lambda(v_k,e_k^*)=1$,
$v_k$ is primitive and $\overline M$ is a lattice. By the mutation
formulas in Section~\ref{sec:mutation},
$\pi(\mathsf P_S)=\pi(\mathsf P_{S'})=\overline P$ and
$\pi T_k=\pi$. Moreover, the vectors $\pi(v_i)$, $i\ne k$, are linearly
independent. For a series $F$, we denote by $F[\xi]$ the sum of its
terms of degree $\xi\in\overline M$.

By means of the rational pullback $\mu_k^*$, we identify both tori
with subalgebras of the fraction skew field of $S$. Put
\[
 D=\bigoplus_{\langle e_k,m\rangle=0}\mathbb A X(m),\quad
 x=X(e_k^*),\quad y=X_k',\quad g_k=-e_k^*+r_k[-v_k]_+ .
\]
Both $x$ and $y$ normalize $D$, since the other seed variables are
common to the two charts. Recall that $\widehat Y_k=X(v_k)$
(see Section~\ref{sec:mutation}). By compatibility, $\widehat Y_k$
is central in $D$. The exchange formula of~\citep[Proposition~8.3]{yeyang}
gives
\[
 xy=E=t^{\Lambda(e_k^*,g_k)}X(r_k[-v_k]_+)\,P_k(t^{-1}\widehat Y_k).
\]
Let $D_\Sigma$ be the localization of $D$ at the polynomials
$P_k(t^c\widehat Y_k)$, $c\in\ZZ$. Conjugation by $x$ or $y$ changes $c$
by an even integer. Since $E$ is invertible in $D_\Sigma$, we have
\[
 \mathscr L_k=D_\Sigma[x^{\pm1};\Ad_x]
              =D_\Sigma[y^{\pm1};\Ad_y].
\]
By the reciprocity of $P_k$, we have
\[
 P_k(t^c\widehat Y_k^{-1})
 =t^{cr_k}\widehat Y_k^{-r_k}P_k(t^{-c}\widehat Y_k).
\]
Hence the denominators in the inverse mutation are also invertible.
As all these denominators have $\pi$-degree zero, $\mathscr L_k$ is
$\overline M$-graded. In particular, $\deg y=\pi(g_k)$ agrees with
the degree given by the dual basis of $S'$. By
\citep[Lemma~8.1]{yeyang}, expansion in nonnegative powers of
$\widehat Y_k$ embeds $\mathscr L_k$ into the ring of series at $S$.
For $\mathbb A=k(t)$ we localize the coefficient ring centrally.

\begin{lemma}\label{lem:upper-rank-one-pbw}
The intersection $U_{S,S'}=\T_{S,\mathbb A}\cap\mu_k^*\T_{S',\mathbb A}$
has a homogeneous $\mathbb A$-basis given by
\[
 b_p=\begin{cases}
 X(p),&p_k\ge0,\\
 t^{-\Lambda(p-bg_k,bg_k)}X(p-bg_k)y^b,&p_k=-b<0,
 \end{cases}
 \qquad p_k=\langle e_k,p\rangle .
\]
For each $p\in M$, the element $b_p$ is pointed at $p$ in $S$ and at $T_kp$ in $S'$.
\end{lemma}
\begin{proof}
Consider the $\ZZ$-grading of $\mathscr L_k$ given by
$\deg D_\Sigma=0$, $\deg x=1$ and $\deg y=-1$.
For $a\ge0$, the homogeneous component $Dx^a$ of the first torus
is contained in the second one since $x=Ey^{-1}$.
Similarly, for $b>0$, the component $Dy^b$ of the second torus is
contained in the first one since $y=x^{-1}E$. These components
therefore give the homogeneous decomposition of the intersection.
Expanding the coefficients in the monomial basis of $D$, we obtain
the required basis with leading terms $X(p)$ in $S$.

If $p_k<0$, then $b_p$ is the based monomial of exponent $p=T_kp$
in $S'$. If $p_k\ge0$, the inverse exchange relation for $x$ has
leading exponent $-g_k+r_k[v_k]_+=e_k^*+r_kv_k$, and the remaining
variables are unchanged. Since $\Lambda(v_k,m)=0$ for $X(m)\in D$,
the leading term of $b_p$ in $S'$ has exponent $T_kp$ and coefficient one.
\end{proof}

We call $F[\xi]$ the \emph{transverse slice} of $F$ of degree $\xi$.
The following lemma shows that each transverse slice of a theta
function is a Laurent polynomial in both seeds.

\begin{lemma}\label{lem:upper-transverse-finiteness}
For $p\in M$ and $\xi\in\overline M$,
\[
 \vartheta^{q,S}_p[\xi]
 =\mu_k^*\bigl(\vartheta^{q,S'}_{T_kp}[\xi]\bigr)\in U_{S,S'},
 \qquad \vartheta^{q,S}_p[\pi p]=b_p .
\]
For each integer $\nu\ge1$, it suffices to know the scattering
diagram in either seed up to the following order to determine
all the slices of transverse order $<\nu$ in that seed.
\begin{equation}\label{eq:upper-transverse-order-bound}
 N_{p,\nu}=r_k|p_k|+(1+r_kB_k)(\nu-1),\qquad
 B_k=\max\bigl(\{0\}\cup\{|b_{ki}|:i\ne k,\ i\in I_{\uf}\}\bigr).
\end{equation}
Here transverse order means $\sum_{i\ne k}\beta_i$ for
$\xi=\pi p+\sum_{i\ne k}\beta_i\pi(v_i)$, $\beta_i\ge0$.
\end{lemma}
\begin{proof}
Let $Q_+$ and $Q_-$ be generic points in the two chambers of the
diagram of $S$ adjacent to the common facet, with $Q_+$ in the
positive chamber. By Proposition~\ref{prop:cluster-complex}, the other
chamber is the inverse image of the positive chamber of $S'$ under
$T_k$, which acts there as the identity.

Let $m=p+a_kv_k+\sum_{i\ne k}\beta_i v_i$ be a final exponent
at either endpoint in the diagram of $S$. By pointedness in $S$
\citep[Proposition~6.13]{yeyang}, we have $a_k,\beta_i\ge0$.
By Corollary~\ref{cor:theta-mutation}, the corresponding exponent
in the diagram of $S'$ is
$T_kp+a_k'v_k'+\sum_{i\ne k}\beta_i v_i'$. In particular, pointedness
in $S'$ gives $a_k'\ge0$. We use this inequality to bound $a_k$.
Recall that $v_k'=-v_k$ and $v_i'=v_i+r_k[b_{ki}]_+v_k$.

At $Q_+$ the final exponent becomes $m+r_km_kv_k$.
Since $m_k=p_k+\sum_{i\ne k}b_{ki}\beta_i$, we obtain
\[
 Q_+:\qquad 0\le a_k\le r_k[-p_k]_+
       +r_k\sum_{i\ne k}[-b_{ki}]_+\beta_i .
\]
At $Q_-$ the final exponent is unchanged, while the label is
still $T_kp=p+r_k[p_k]_+v_k$. Hence
\[
 Q_-:\qquad 0\le a_k\le r_k[p_k]_+
       +r_k\sum_{i\ne k}[b_{ki}]_+\beta_i .
\]
In both cases the right-hand side is equal to $a_k+a_k'$.
Since the $\pi(v_i)$, $i\ne k$, are linearly independent, fixing
$\xi$ determines all the $\beta_i$. Thus there are only finitely
many possible pairs $(a_k,a_k')$ of nonnegative integers.
If $\sum_{i\ne k}\beta_i\le\nu-1$, adding this sum to either bound
gives \eqref{eq:upper-transverse-order-bound} for both seeds.
The correspondence is bijective. At $Q_-$ it identifies the two
slices by the tropical part of the pullback.

When we cross the common facet from $Q_-$ to $Q_+$, the local
action is $\Ad_{\Phi_k(\widehat Y_k)^{-1}}$, as in the proof of
\citep[Lemma~8.12]{yeyang}. We only use the calculation near this
facet, so $p$ need not be reachable. The action preserves the
$\pi$-degree since each increment is a multiple of $v_k$.
By~\citep[Lemma~8.1]{yeyang}, its restriction to each finite slice
is the expansion of the rational action in $\mathscr L_k$.
The desired equality in the fraction skew field follows from
the injectivity of this expansion.

Finally, consider the slices of degree $\pi p$, with leading
exponents $p$ and $T_kp$, respectively. For $p_k\ge0$ the bound at
$Q_+$ gives $a_k=0$, whereas for $p_k<0$ the bound at $Q_-$ gives
$a_k'=0$. In either case one of the slices consists of a single based
monomial. The assertion now follows from Lemma~\ref{lem:upper-rank-one-pbw}.
\end{proof}

\begin{corollary}\label{cor:one-chart-laurent}
Let $F$ be a finite linear combination of theta functions.
If $F$ is Laurent in one seed, then it is Laurent in every seed
after tropical mutation of the labels. The Laurent expressions
agree under rational pullback. In particular, it suffices to test
membership in $\Theta_q^{\rm mid}$ in a single seed.
\end{corollary}
\begin{proof}
By Lemma~\ref{lem:upper-transverse-finiteness}, the nonzero slices
of the two expansions in adjacent seeds correspond bijectively.
If one expansion is Laurent, it has only finitely many nonzero slices.
Each corresponding slice is finite, so the other expansion is also
Laurent. The assertion follows by induction along the mutation path.
\end{proof}

We are now ready to compare the coefficients in
\eqref{eq:upper-recursion} for two adjacent seeds. The key point is
that the slices $\vartheta_p^{q,S}[\pi p]=b_p$ form a basis of
$U_{S,S'}$.

\begin{theorem}
\label{thm:upper-intrinsic-coefficients}
Let $f\in U_{S,S'}$. Then $c_{S,p}(f)=c_{S',T_kp}(f)$ for all
$p\in M$, and only finitely many of these coefficients are nonzero
in each fiber of $\pi$. Consequently, each $f\in\mathcal U_{q,\mathbb A}$
admits a unique formal theta expansion whose coefficients lie in
$\mathbb A$ and are independent of the seed. In $S$ its support is
contained in $E_S(f)+\mathsf P_S$.
\end{theorem}
\begin{proof}
We use the partial order on $\overline M$ induced by $\overline P$.
In both seeds, the projections of the labels occurring in the formal
expansion of $f$ belong to the set
\[
 \Xi=\pi(E_S(f))+\overline P=\pi(E_{S'}(f))+\overline P,
\]
where the equality follows since both tori are graded subalgebras
of $\mathscr L_k$. Each $\xi\in\Xi$ has only finitely many predecessors
in $\Xi$. We proceed by induction on $\xi$.

In each seed, subtract from $f[\xi]$ the contributions of all
terms whose projected labels strictly precede $\xi$. By the induction
hypothesis, there are only finitely many such terms. It follows from
Lemma~\ref{lem:upper-transverse-finiteness} that the two remainders
coincide in $U_{S,S'}$. Since the $b_p$ form a homogeneous basis,
we can write the common remainder uniquely as a finite sum
$\sum_{\pi p=\xi}d_p b_p$.

On the other hand, the formal expansion at $S$ gives the same
remainder as $\sum_{\pi p=\xi}c_{S,p}(f)b_p$. In this fiber the
possible labels are bounded below in the $v_k$ direction. Indeed,
they belong to finitely many translates of $\mathsf P_S$, and $\xi$
determines the transverse increments in each translate. Since $b_p$
is pointed at $p$, comparing coefficients successively from the
lowest exponent gives $c_{S,p}(f)=d_p$ for all $p$ in the fiber.
Applying the same argument at $S'$ with $v_k'=-v_k$ and leading
exponents $T_kp$ gives $c_{S',T_kp}(f)=d_p$. This completes the
induction. Successive mutations give the assertion for upper elements,
with uniqueness by \eqref{eq:upper-recursion}.
\end{proof}

Together with Corollary~\ref{cor:one-chart-laurent}, this proves
Theorem~D.

The same argument applies to the product of two theta functions
with labels $p_1$ and $p_2$. Indeed, the increments of two slices
contributing to degree $\xi$ must add up to $\xi-\pi(p_1+p_2)$.
As $\overline P$ is a free monoid, there are only finitely many
such pairs. By Lemma~\ref{lem:upper-transverse-finiteness}, the
rational pullback preserves each product of slices. Starting the
induction at $\pi(p_1+p_2)$, we recover the mutation invariance of
the structure constants proved in Section~\ref{sec:mutation}.

For an element $f$ of the upper algebra, we write $c_p(f)$ for its
theta coefficients and $\supp_\vartheta(f)$ for their support in
a fixed reference seed. Denote by $T_{S_j\to S_0}$ the composition
of tropical mutations along the chosen path from $S_j$ to $S_0$.

\begin{corollary}\label{cor:upper-finite-chart-support}
Let $f\in\Uup_{q,\mathbb A}$ and choose finitely many reachable
seeds $S_1,\ldots,S_l$.
If, in a reference seed $S_0$, the set
\[
 \bigcap_{j=1}^l T_{S_j\to S_0}
       \bigl(E_{S_j}(f)+\mathsf P_{S_j}\bigr)
\]
is finite, then $f$ has a finite theta expansion over $\mathbb A$.
\end{corollary}

\begin{proof}
The preceding theorem shows that $\supp_\vartheta(f)$ is contained
in each of the sets in the intersection.
\end{proof}

\subsection{Enough global monomials}
\label{sec:egm-finite-generation}

By Theorem~D, we may compute the coefficients of a theta expansion
in any seed. We now use global monomials to give a condition under which only
finitely many of these coefficients can be nonzero.

Let $\mathcal V^\vee$ be the classical generalized $\mathcal X$-atlas
with the same exchange degrees $r_i$ and exchange polynomials $P_i$
as our $\mathcal A$-atlas. In a seed $s$, we have
\[
 \mathcal V_s^\vee=\Spec k[N],\qquad \mathcal V^\vee(\RR^T)=M_\RR.
\]
Here the superscript refers to the pairing between the character
lattice and the lattice of theta labels. We retain the frozen coordinates
in the mutation of Cheung et~al.~\citeyearpar[Definition~3.7]{CKM}. The Langlands-dual
data in their Definition~6.5 may have different exchange degrees.

In the notation of
Cheung et~al.~\citeyearpar[Definition~2.9, Remark~2.10, and Section~3.1]{CKM}, we take
$N^\circ=N$, $M^\circ=M$, $d_i=1$, and $f_i=e_i^*$.
In their convention the first index of the exchange matrix is a row
index, so $\epsilon_{ij}=b_{ji}$ for $i\in I_{\uf}$. Since $B$ is
skew-symmetric, we can extend these entries to an integral skew-symmetric
matrix by taking the frozen--frozen block to be zero in the reference
seed. Then the map $p_1^*$ of Cheung et~al.~\citeyearpar[Section~2.2]{CKM} satisfies
$p_1^*(e_i)=v_i$. The choice of this block does not affect mutation
in a mutable direction. We take the frozen exchange degrees to be one.

For simplicity, we write $A=\mathbb A$. We define the ordinary
and upper algebras over $A$ as in
\eqref{eq:integral-ordinary-definition}--\eqref{eq:integral-upper-definition}.
We take the $A$-spans of theta functions in the completion attached
to a fixed seed. In particular, we have
$\mathcal A_{q,A}^{\rm mid}=\bigoplus_{p\in\Theta_q^{\rm mid}}
A\vartheta_p^q$.

Recall that a \emph{global monomial} is a global regular function
whose restriction to some seed torus is a character. We equip $k$ with
the trivial valuation, so in particular each formal coefficient
$z_{i,s}$ has tropical value zero. For a Laurent polynomial $G$ in a
seed chart, we set
\begin{equation}\label{eq:correct-mirror-tropicalization}
 \varphi_G(p)=G^T(p)
 =\min_{c_\lambda\ne0}\{-\langle\lambda,p\rangle\},
 \qquad G=\sum_\lambda c_\lambda z^\lambda,\quad c_\lambda\in k.
\end{equation}
The sign follows the Fock--Goncharov convention of
Gross et~al.~\citeyearpar[Section~2]{GHKK2018}.

\begin{lemma}\label{lem:correct-mirror-input}
In common marked coordinates, the elementary $\mathcal X$-mutation
and its tropicalization are given by
\[
 \mu_k^*(z^\lambda)
 =z^\lambda P_k(z^{e_k})^{\langle\lambda,v_k\rangle},
 \qquad T_k(p)=p+r_k[\langle e_k,p\rangle]_+v_k.
\]
If a global monomial $G$ equals $z^\lambda$ in a seed $s$, then
$\langle\lambda,v_i\rangle\le0$ for every mutable $i$.
Consequently $\varphi_G|_s$ is linear and nonnegative on $\mathsf P_s$.
\end{lemma}

\begin{proof}
For $\lambda=\sum_j\lambda_je_j$, the exponent in
Cheung et~al.~\citeyearpar[Definition~3.7, equation~(9)]{CKM} is
$-\sum_j\lambda_j\epsilon_{jk}=\langle\lambda,v_k\rangle$.
The endpoint coefficients of $P_k$ are one, so
$P_k(z^{e_k})^T(p)=-r_k[\langle e_k,p\rangle]_+$.
Taking the weight of the pullback of $z^\lambda$ gives
$-\langle\lambda,T_k(p)\rangle$.

We claim that the tropicalizations of a global Laurent function in
adjacent charts agree under $T_k$. Suppose first that
$\langle e_k,p\rangle\ne0$. Then $P_k(z^{e_k})$ has a unique term
of lowest weight. Replacing $P_k$ by this term in the pullback
induces on the exponents either the identity or the integral shear
$\lambda\mapsto\lambda+r_k\langle\lambda,v_k\rangle e_k$.
Since $\langle e_k,v_k\rangle=0$, both maps are invertible. Hence
distinct terms of lowest weight have distinct images and cannot cancel.
If negative powers occur, we may first clear a common power of $P_k$.
This proves the claim by \eqref{eq:correct-mirror-tropicalization}
away from $e_k^\perp$, and on $e_k^\perp$ it follows by continuity.

Now suppose that $G=z^\lambda$ in $s$. Since mutation fixes
$z^{e_k}$, the inverse map expresses $G$ in the adjacent chart as
$z^\lambda P_k(z^{e_k})^{-\langle\lambda,v_k\rangle}$ in common
marked coordinates. For a reverse edge, the identity
$P_k(z^{-e_k})=z^{-r_ke_k}P_k(z^{e_k})$ changes this expression only
by a monomial unit. By global regularity, the expression is Laurent.
Since $z^\lambda$ is a unit and $P_k(z^{e_k})$ is a nonunit, we obtain
$\langle\lambda,v_k\rangle\le0$. Applying this argument in each
mutable direction gives $\varphi_G(v_i)\ge0$.
\end{proof}

\begin{definition}\label{def:standard-EGM}
The $\mathcal X$-atlas has \emph{enough global monomials} (EGM) if, for every
nonzero real tropical point
$p\in\mathcal V^\vee(\RR^T)$, there is a global monomial $G$ such that
$\varphi_G(p)<0$.
\end{definition}

We next show that the above necessary condition for a character
to be global is also sufficient. This gives a criterion for EGM
in terms of the exchange columns.

\begin{proposition}\label{prop:egm-cone-test}
Put $\mathcal K_s=\sum_{i\in I_{\uf}}\RR_{\ge0}v_{i;s}$.
A character $z^\lambda$ in seed $s$ extends to a global monomial
if and only if $\langle\lambda,v_{i;s}\rangle\le0$ for all mutable $i$.
The $\mathcal X$-atlas has EGM if and only if
\[
 \bigcap_s\mathscr T_s^{-1}(\mathcal K_s)=\{0\}.
\]
\end{proposition}

\begin{proof}
The necessity follows from Lemma~\ref{lem:correct-mirror-input}.
For the converse, define $L:M\to N$ by
$\langle L(m),a\rangle=\Lambda(m,a)$. In each seed, $L(v_i)=e_i$ and
$\langle L(m),v_i\rangle=-\langle e_i,m\rangle$.
It follows that the substitutions $x^m\mapsto z^{L(m)}$ intertwine
the classical $\mathcal A$- and $\mathcal X$-pullbacks. Indeed, the
factor $P_k(x^{v_k})^{-\langle e_k,m\rangle}$ is sent to
$P_k(z^{e_k})^{\langle L(m),v_k\rangle}$. On each edge we may first
clear the factors $P_k(t^cX(v_k))$ in $\mathscr L_k$. At $t=1$ their
images under the substitution are all equal to the nonzero polynomial
$P_k(z^{e_k})$. Thus we need only the substitution on this localization,
even if $L$ has a kernel. Applying the substitutions
to the Laurent expressions of a cluster variable in
Theorem~\ref{thm:variables-theta} at $t=1$, we obtain a global
monomial $z^{L(e_{i;s}^*)}$ on the $\mathcal X$-atlas.

The span of the $v_i$ is invariant under mutation. Every character
annihilating this span is fixed by all elementary pullbacks. If
$a_i=-\langle\lambda,v_{i;s}\rangle\ge0$, then
$\lambda-\sum_i a_iL(e_{i;s}^*)$ annihilates the span. Hence
$z^\lambda$ is a product of global monomials.

It remains to determine the points at which every global character
in $s$ has nonnegative tropical value. For each character annihilating
the span of the columns, both the character and its inverse are global.
Hence any such point belongs to this span. At $\sum_i a_iv_{i;s}$,
the tropical value of $z^{L(e_{j;s}^*)}$ is $a_j$. By the description
of global characters above, the required locus is precisely
$\mathcal K_s$. Taking the intersection over all seeds proves the
criterion.
\end{proof}

For $p=\sum_i a_iv_{i;s}\in\mathcal K_s$ and a forward edge
$s\xrightarrow{k}s'$, write $T_k(p)=\sum_i a'_iv_{i;s'}$.
The mutation formulas for the columns give $a'_i=a_i$ for $i\ne k$ and
\[
 a'_k=-a_k+r_k\min\left\{
   \sum_i [b_{ki;s}]_+a_i,\ \sum_i[-b_{ki;s}]_+a_i\right\}.
\]
Since mutation changes the sign of row $k$, the same formula holds
for the inverse mutation.

\begin{corollary}\label{cor:egm-rank-three}
Every mutation-acyclic pattern has EGM. In mutable rank three,
the converse holds for every normalized compatible frozen extension.
\end{corollary}
\begin{proof}
Suppose first that an acyclic seed is reachable. Starting with this
seed, mutate successively at the sources in a topological order.
At a source or sink we have $a'_k=-a_k$. Thus each coordinate changes
sign exactly once and is unchanged at all other steps. A point in
every transported cone must have all $a_i=0$, which proves EGM.

Conversely, suppose that the mutable rank is three and no acyclic
seed is reachable. Then every mutable quiver is a directed triangle.
Write $(b_{23},b_{31},b_{12})=\epsilon(a_1,a_2,a_3)$ with
$\epsilon=\pm1$ and $a_i>0$. Mutation at $1$ gives
\[
 (b'_{23},b'_{31},b'_{12})
 =-\epsilon(r_1a_2a_3-a_1,a_2,a_3).
\]
Since the mutated quiver is cyclic, $r_1a_2a_3-a_1>0$.
The absolute values of the three entries are exactly the transformed
coordinates given above. The other two cases follow by cyclic
permutation. As $Ba=0$, the point $p=\sum_i a_iv_i$ is frozen and
hence fixed by the tropical maps. By compatibility $p\ne0$, and the
preceding calculation shows that $p$ belongs to every transported cone.
Thus EGM fails by Proposition~\ref{prop:egm-cone-test}. For a related
obstruction to maximal green sequences involving radical vectors, see
Seven~\citeyearpar{SevenRankThree}.
\end{proof}

\begin{corollary}\label{cor:cluster-spanning}
If the nonnegative real span of finitely many reachable cluster
$g$-vectors projects onto $(M/M_F)_\RR$ in one chart, then the $\mathcal X$-atlas has EGM and
$\Theta_q^{\rm mid}=M$.
\end{corollary}
\begin{proof}
Let $p=\sum_i a_iv_i$ belong to every transported cone, with $a_i\ge0$.
For a cluster variable of leading exponent $g$, the associated global
monomial in the proof of Proposition~\ref{prop:egm-cone-test} contains
the term $z^{L(g)}$ in this chart. Indeed, pointedness and the equality
$L(v_i)=e_i$ imply that no other term maps to $z^{L(g)}$. Its tropical
value at $p$ is therefore nonnegative and at most
$-\Lambda(g,p)=\sum_i a_i g_i$, where $g_i=\langle e_i,g\rangle$.
By the spanning hypothesis, this forces $a=0$.

For the second assertion, fix $i$. Since the cones are rational,
we can express $-e_i^*$ modulo $M_F$ as a nonnegative rational
linear combination of the given vectors. Clearing denominators,
we obtain an integral combination with nonnegative coefficients
for $-d e_i^*$ modulo $M_F$, where $d$ is a positive integer.
Adding $(d-1)e_i^*$ from the initial cluster gives the required
expression for $-e_i^*$. The assertion follows from
Theorem~\ref{thm:full-lattice-finiteness-criterion}.
\end{proof}

The following lemma relates the tropicalization of a global
monomial to the support of a product of classical theta functions.

\begin{lemma}
\label{lem:global-monomial-product-bound}
For every global monomial $G$ on this atlas,
\begin{equation}\label{eq:classical-egm-support-bound}
 \alpha_{\rm cl}(p_1,p_2;p)\ne0
 \quad\Longrightarrow\quad
 \varphi_G(p)\ge\varphi_G(p_1)+\varphi_G(p_2).
\end{equation}
\end{lemma}

\begin{proof}
Choose a seed $s$ in which $G$ is a character and put
$p_{a,s}=\mathscr T_s(p_a)$ and $p_s=\mathscr T_s(p)$. Since
the structure constants are invariant under this change of labels,
Corollary~\ref{cor:positive-structure} and
Theorem~\ref{thm:theta-specialization} imply that
\[
 \alpha_{\rm cl}(p_1,p_2;p)\ne0
 \quad\Longrightarrow\quad
 v:=p_s-p_{1,s}-p_{2,s}\in\mathsf P_s.
\]
By Lemma~\ref{lem:correct-mirror-input}, the linear form
$\ell_s=\varphi_G|_s$ is nonnegative on $\mathsf P_s$. Hence
\[
 \varphi_G(p)-\varphi_G(p_1)-\varphi_G(p_2)=\ell_s(v)\ge0.
\]
\end{proof}

\begin{lemma}
\label{lem:egm-positive-polytope-expanded}
The atlas satisfies EGM if and only if there exist finitely many
global monomials $G_1,\ldots,G_l$ satisfying
\begin{equation}\label{eq:egm-polytope}
 \bigcap_j\{\varphi_{G_j}\ge0\}=\{0\},\qquad
 \Pi=\bigcap_j\{\varphi_{G_j}\ge-1\}
\end{equation}
where $\Pi$ is a compact rational polytope containing the origin in
its interior. Moreover, $\Pi$ is positive for classical theta
multiplication in the following sense.
\[
 p_a\in d_a\Pi\cap M\ (a=1,2),\quad
 \alpha_{\rm cl}(p_1,p_2;p)\ne0
 \quad\Longrightarrow\quad p\in(d_1+d_2)\Pi
\]
for $d_1,d_2\in\ZZ_{\ge0}$.
\end{lemma}

\begin{proof}
Fix a seed and a norm on $M_\RR$. If EGM holds, the open sets
$\{\varphi_G<0\}$ cover the unit sphere. By compactness, we can
choose a finite subcover corresponding to $G_1,\ldots,G_l$.
Positive homogeneity implies $\bigcap_j\{\varphi_{G_j}\ge0\}=\{0\}$.
By \eqref{eq:correct-mirror-tropicalization}, $\Pi$ is a rational
polyhedron containing a neighborhood of zero.

If $\Pi$ were unbounded, we could choose $p_a\in\Pi$ with
$\lVert p_a\rVert\to\infty$. Passing to a subsequence, we may assume
that $u=\lim_a p_a/\lVert p_a\rVert$ exists. Then $\lVert u\rVert=1$
and $\varphi_{G_j}(u)\ge0$ for all $j$, contrary to the choice of the
subcover. Thus $\Pi$ is compact. Conversely, if $\Pi$ is bounded, then
for every nonzero $p$ we have $\varphi_{G_j}(p)<0$ for some $j$.
Otherwise the ray $\RR_{\ge0}p$ would be contained in $\Pi$. This
proves the equivalence.

Finally, Lemma~\ref{lem:global-monomial-product-bound} gives
\[
 \varphi_{G_j}(p)
 \ge\varphi_{G_j}(p_1)+\varphi_{G_j}(p_2)
 \ge-d_1-d_2
\]
for every $j$. If $d_1+d_2>0$, positive homogeneity yields
$p\in(d_1+d_2)\Pi$. For $d_1=d_2=0$, the first equality in
\eqref{eq:egm-polytope} gives $p=0$, as desired.
\end{proof}

\subsection{Finite generation and finite theta expansions}

We first prove a finite generation result for any compact rational
polytope which is positive for quantum theta multiplication and
contains the origin in its interior.

\begin{lemma}
\label{lem:bounded-triangular-generation}
Let $\Pi$ be a compact rational positive polytope for quantum theta
multiplication with $0\in\operatorname{int}\Pi$. Put
$S_\Pi=\{(p,d)\in M\times\ZZ_{\ge0}:p\in d\Pi\}$.
The algebra
\[
 R_{\Pi,A}=\bigoplus_{(p,d)\in S_\Pi}A\vartheta_p^qT^d
 \qquad (T\text{ central})
\]
is finitely generated over $A$ and left and right noetherian.
It admits a flat degeneration to the twisted semigroup algebra
$A^\Lambda[S_\Pi]$. The canonical theta algebra is the quotient
$R_{\Pi,A}/(T-1)$, hence also finitely generated and left and right
noetherian.
\end{lemma}

\begin{proof}
Fix a seed $s$ and put $\ell(p)=\sum_{i\in I_{\uf}}\Lambda(p,e_i^*)$,
so that $\ell(v_i)=1$ for each mutable $i$. Choose an integer
$C>\max_{\Pi}\ell$ and assign to $B_{p,d}=\vartheta_p^qT^d$ the
weight $w(p,d)=Cd-\ell(p)$. This weight is nonnegative on $S_\Pi$.
Denote by $F_j$ the span of the elements of weight at most $j$.

In the product $B_{p,d}B_{p',d'}$, the term
$t^{\Lambda(p,p')}B_{p+p',d+d'}$ has weight equal to the sum of
the two weights. Every other term has label $p+p'+v$ for some
$0\ne v\in\mathsf P_s$ and hence has weight smaller by $\ord(v)$.
By positivity of $\Pi$, all these terms belong to $R_{\Pi,A}$.
Thus $F$ is a multiplicative filtration and
\[
 \operatorname{gr}_F R_{\Pi,A}\simeq A^\Lambda[S_\Pi],
 \qquad E_{p,d}E_{p',d'}=t^{\Lambda(p,p')}E_{p+p',d+d'}.
\]

By Gordan's lemma, $S_\Pi$ has a finite Hilbert basis $(h_i,d_i)$.
The corresponding symbols generate the associated graded algebra.
It is therefore a quotient of the skew polynomial algebra defined by
$Y_iY_j=t^{2\Lambda(h_i,h_j)}Y_jY_i$ for $i<j$.
This skew polynomial algebra is an iterated Ore extension of the
noetherian ring $A$ by automorphisms. Thus both the algebra and its
quotient are left and right noetherian. By induction on the weight,
the elements $B_{h_i,d_i}$ generate $R_{\Pi,A}$. Now let $I$ be
a left or right ideal of $R_{\Pi,A}$. Lifting a finite set of
homogeneous generators of its associated graded ideal and applying
the same induction, we obtain a finite set of generators of $I$.

Let $u$ be a central indeterminate. The Rees algebra
\[
 \bigoplus_{j\ge0} F_j u^j
 =\bigoplus_{(p,d)\in S_\Pi} A[u]\, B_{p,d}u^{w(p,d)}
\]
is free over $A[u]$. The same induction shows that it is generated
over $A[u]$ by the elements $B_{h_i,d_i}u^{w(h_i,d_i)}$.
Its fibers at $u=1$ and $u=0$ are $R_{\Pi,A}$ and
$A^\Lambda[S_\Pi]$, respectively. Over $R_{\mathbf z}$, specializing
$t$ to one gives the ordinary toric degeneration.

Finally, since $0\in\operatorname{int}\Pi$, for each $p$ there
exists a least degree $d_p$ such that $p\in d\Pi$ for all $d\ge d_p$.
Thus evaluation at $T=1$ maps $R_{\Pi,A}$ onto the canonical theta
algebra. Dividing by $T-1$ separately for each label shows that
the kernel is $(T-1)$.
\end{proof}

\begin{theorem}
\label{thm:positive-polytope-transfer}
If classical theta multiplication has a compact rational positive
polytope containing zero in its interior, then
\[
 \mathcal A_{q,A}^{\rm can}:=\bigoplus_{p\in M}A\vartheta_p^q
\]
is a finitely generated, left and right noetherian $A$-algebra
with the displayed theta basis.
\end{theorem}

\begin{proof}
Let $\Pi$ be such a polytope. By Theorem~\ref{prop:quantum-coefficients-survive}, the classical
and quantum theta products have the same support and the quantum
structure constants are integral. Hence $\Pi$ is also positive for
quantum theta multiplication. Since $\Pi$ is compact, each product
has finite support. Associativity and linear independence follow by
working in the completion attached to a fixed seed. It remains to
apply Lemma~\ref{lem:bounded-triangular-generation} and set $T=1$.
\end{proof}

We now bound the support of the theta expansion of an element of
the upper algebra. For each global monomial $G_j$ in
\eqref{eq:egm-polytope}, choose a seed $s_j$ in which $G_j$ is a
character and put $\ell_j=\varphi_{G_j}|_{s_j}$.
For $0\ne f\in\mathcal U_{q,A}$, set
\begin{equation}\label{eq:upper-egm-bound}
 \nu_j(f)=\min_{m\in\operatorname{Supp}_{s_j}(f)}\ell_j(m),
 \qquad
 K_f=\bigcap_j\{p:\varphi_{G_j}(p)\ge\nu_j(f)\}.
\end{equation}
Let $c_p(f)$ denote the intrinsic coefficients of
Theorem~\ref{thm:upper-intrinsic-coefficients}.

\begin{theorem}
\label{thm:generalized-quantum-EGM}
Under EGM, $\mathcal A_{q,A}^{\rm can}$ is finitely generated and
left and right noetherian. In the completion of any seed $s$,
with theta labels transported to $s$, we have
\[
 \mathcal A_{q,A}^{\rm ord}\subseteq
 \mathcal A_{q,A}^{\rm mid}\subseteq
 \mathcal U_{q,A}=\mathcal A_{q,A}^{\rm can}\cap\T_{s,A}.
\]
For every nonzero $f\in\mathcal U_{q,A}$, the set $K_f$ is compact and
\begin{equation}\label{eq:upper-finite-theta-expansion}
 f=\sum_{p\in K_f\cap M}c_p(f)\vartheta_p^q,
 \qquad c_p(f)\in A,
\end{equation}
with the same coefficients in every seed.
\end{theorem}

\begin{proof}
The assertion concerning the canonical algebra follows from
Lemma~\ref{lem:egm-positive-polytope-expanded} and
Theorem~\ref{thm:positive-polytope-transfer}. The first two inclusions
follow from Proposition~\ref{prop:standard-theta-inclusions} and hold
over $R_{\mathbf z}$ as well by integrality.

Let $f$ be a nonzero upper element. Applying
Theorem~\ref{thm:upper-intrinsic-coefficients} in the seed $s_j$, we obtain
\[
 \mathscr T_{s_j}\bigl(\operatorname{Supp}_\vartheta(f)\bigr)
 \subseteq\operatorname{Supp}_{s_j}(f)+\mathsf P_{s_j}.
\]
Here $\mathscr T_{s_j}$ transports labels from the reference seed.
Since $\ell_j(\mathsf P_{s_j})\ge0$, each label occurring in the
expansion satisfies the $j$th inequality defining $K_f$. Hence the
support is contained in $K_f$. Putting
\[
 d_f=\max\bigl(0,\lceil-\min_j\nu_j(f)\rceil\bigr)
\]
we have $K_f\subseteq d_f\Pi$, including the case $d_f=0$ by
\eqref{eq:egm-polytope}. Thus $K_f$ is a closed subset of a compact
set and contains only finitely many lattice points. This proves
the asserted finite expansion with coefficients in $A$. Conversely,
a finite theta sum which is Laurent in $s$ belongs to every seed
torus by Corollary~\ref{cor:one-chart-laurent}, proving the equality.
\end{proof}

This proves Theorem~E in view of Corollary~\ref{cor:egm-rank-three}.

\begin{proposition}\label{prop:upper-egm-filtration}
Put $\nu_j(0)=+\infty$ and
\[
 U_d=\{f\in\mathcal U_q:\nu_j(f)\ge-d\text{ for all }j\},
 \qquad C_d=\bigoplus_{p\in d\Pi\cap M}k(t)\vartheta_p^q
 \quad(d\in\mathbb Z_{\ge0}).
\]
Then $U_d=\mathcal U_q\cap C_d$ and
$\dim_{k(t)}U_d\le\#(d\Pi\cap M)$.
These spaces give an exhaustive multiplicative filtration.
If $\mathcal U_q=\mathcal A_q^{\rm mid}$, with middle-label set
$\Theta$, then
\begin{equation}\label{eq:upper-exact-filtered-basis}
 U_d=\bigoplus_{p\in d\Pi\cap\Theta}k(t)\vartheta_p^q,
 \qquad \dim_{k(t)}U_d=\#(d\Pi\cap\Theta).
\end{equation}
\end{proposition}

\begin{proof}
We first claim that for any finite theta sum,
\begin{equation}\label{eq:theta-valuation-adapted}
 \nu_j\left(\sum_p a_p\vartheta_p^q\right)
 =\min_{a_p\ne0}\varphi_{G_j}(p).
\end{equation}
On the left we take the minimum over the formal support in $s_j$.
Since each theta function is pointed and $\ell_j$ is nonnegative
on $\mathsf P_{s_j}$, this minimum is at least the one on the right.
To prove the reverse inequality, choose a label attaining the
minimum on the right which is minimal for the order induced by
$\mathsf P_{s_j}$. Its leading monomial cannot cancel. Indeed, any
other label contributing to this monomial would have the same
minimum weight and would strictly precede the chosen label.

Theorem~\ref{thm:generalized-quantum-EGM} now gives the intersection
formula and the dimension bound. The filtration is multiplicative
since monomial weights add in each chart, and exhaustive since there
are only finitely many $\nu_j$. The claim also gives
\eqref{eq:upper-exact-filtered-basis} when the middle theta functions
form a basis of the upper algebra.
\end{proof}

\begin{remark}
To compute the theta coefficients of $f$, choose a reference seed
$s$ and order the finite set $J_f=d_f\Pi\cap M$ compatibly with
$\mathsf P_s$. Apply \eqref{eq:upper-recursion} in this order,
setting all the coefficients outside $J_f$ equal to zero. Only the monomial
coefficients of the theta functions through order
\[
 N_f=\max\bigl(\{\ord(p-r):p,r\in J_f,\ p-r\in \mathsf P_s\}\cup\{0\}\bigr)
\]
are needed. Thus the computation involves only
finitely many Laurent charts and a finite truncation of the scattering diagram.
\end{remark}

\subsection{Transfer of a classical upper theta basis}

Let $h=t-1$, $\mathcal O=k[t^{\pm1}]_{(h)}$, and put
$\mathcal U_{q,\mathcal O}=\bigcap_s\mathcal T_{s,\mathcal O}$ in
the quantum fraction skew field. Denote by $\mathcal U_{\rm cl,k}$
the intersection of the classical Laurent rings over $k$.
By Corollary~\ref{prop:middle-sets-equal}, we may write
$\Theta=\Theta_q^{\rm mid}=\Theta_{\rm cl}^{\rm mid}$.

\begin{lemma}
\label{lem:upper-gauss-saturation}
The $h$-adic Gauss valuations of all seed tori agree on the fraction
skew field.  Specialization therefore gives
\[
 \operatorname{sp}(\mathcal U_{q,\mathcal O})
 \subseteq\mathcal U_{\rm cl,k},\qquad
 \ker\bigl(\operatorname{sp}|_{\mathcal U_{q,\mathcal O}}\bigr)
 =h\mathcal U_{q,\mathcal O}.
\]
Moreover, for any $f\in\mathcal U_q$, there exists an integer
$N\ge0$ such that $h^N f\in\mathcal U_{q,\mathcal O}$.
\end{lemma}

\begin{proof}
On a quantum torus, the minimum of the valuations of the coefficients
defines a multiplicative valuation. Indeed, after factoring out the
appropriate powers of $h$, the nonzero reductions multiply in a
commutative Laurent domain. The valuation therefore extends to the
Ore fraction skew field. More precisely, we set
$\nu(ab^{-1})=\nu(a)-\nu(b)$ for nonzero $a,b$.
Taking a common right denominator shows that this is well defined.
For a fraction of nonnegative valuation we may multiply numerator
and denominator by a common power of $h$ so that the denominator
has valuation zero. Its residue is then the quotient of the two
reductions in the classical fraction field.

By the exchange relation \citep[Proposition~8.3]{yeyang}, the
cluster generators of an adjacent seed have valuation zero and
reduce to the corresponding classical generators. Since their
reductions are algebraically independent, the valuation of a Laurent
polynomial in these generators is the minimum of the valuations of
its coefficients. Thus the Gauss valuations agree in adjacent seeds
and hence in all seeds. Reducing the Laurent expressions gives the
stated inclusion. If the residue vanishes, division by $h$ leaves
the Laurent coefficients in $\mathcal O$ in every seed, proving the
kernel assertion. The common valuation also gives a single power of
$h$ which suffices in all seeds.
\end{proof}

\begin{theorem}
\label{thm:upper-classical-basis-transfer}
Assume EGM and
\begin{equation}\label{eq:classical-upper-basis-hypothesis}
 \mathcal U_{\rm cl,k}
 =\bigoplus_{p\in\Theta}k\vartheta_p^{\rm cl}.
\end{equation}
Then
\[
 \mathcal U_{q,A}=\bigoplus_{p\in\Theta}A\vartheta_p^q.
\]
For $f\in\mathcal U_{q,\mathcal O}$, its intrinsic coefficients
specialize to the classical theta coefficients of $\operatorname{sp}(f)$.
The exact filtration \eqref{eq:upper-exact-filtered-basis} applies.
\end{theorem}

\begin{proof}
Let $f\in\mathcal U_{q,\mathcal O}$. By hypothesis, its residue is a
finite linear combination of classical theta functions with labels
in $\Theta$. Replacing them by the corresponding quantum theta
functions gives a lift in $\mathcal U_{q,\mathcal O}$ by integrality
and preservation of supports. By Lemma~\ref{lem:upper-gauss-saturation},
the difference between $f$ and this lift belongs to
$h\mathcal U_{q,\mathcal O}$. Repeating the argument gives, for each $N$,
\[
 f=\sum_{j=0}^{N-1}h^jg_j+h^Nf_N,
 \qquad g_j\in\bigoplus_{p\in\Theta}\mathcal O\vartheta_p^q,
 \quad f_N\in\mathcal U_{q,\mathcal O}.
\]
By \eqref{eq:upper-recursion}, the theta coefficient maps are
$\mathcal O$-linear with values in $\mathcal O$. For $p\notin\Theta$,
the above equality gives $c_p(f)\in h^N\mathcal O$ for every $N$.
Hence $c_p(f)=0$. By Lemma~\ref{lem:upper-gauss-saturation}, we may
multiply any $f\in\mathcal U_q$ by a suitable power of $h$ to obtain
the same conclusion. The assertion over $k(t)$ now follows from
the finiteness of the support in
Theorem~\ref{thm:generalized-quantum-EGM}.

For $f\in\mathcal U_{q,R_{\mathbf z}}$, the intrinsic coefficients
belong to $R_{\mathbf z}$. The reverse inclusion follows from the
integral Laurentness of the middle theta functions. Each step in the
recursion involves only finitely many predecessors and hence commutes
with reduction modulo $h$. This proves the specialization assertion.
The filtration is given by Proposition~\ref{prop:upper-egm-filtration}.
\end{proof}

\begin{corollary}\label{cor:egm-full-upper-basis}
If EGM holds and $\Theta_q^{\rm mid}=M$, then
\[
 \mathcal A_{q,A}^{\rm mid}=\mathcal U_{q,A}
 =\mathcal A_{q,A}^{\rm can}.
\]
In particular this holds under the spanning condition of
Corollary~\ref{cor:cluster-spanning}.
\end{corollary}

\begin{proof}
Under the hypothesis, every canonical theta function belongs to the
upper algebra. The desired equality follows from
Theorem~\ref{thm:generalized-quantum-EGM}.
\end{proof}

The intersection formula alone does not tell us whether every
canonical theta function is Laurent.

\subsection{The Markov quiver}
\label{sec:further-questions}

\begin{example}
\label{ex:quantum-markov-boundary}
Take $r_1=r_2=r_3=1$ and
\[
 B=\begin{pmatrix}0&-2&2\\2&0&-2\\-2&2&0\end{pmatrix},\qquad
 \widetilde B=\binom{B}{I_3},\qquad
 \Lambda=\begin{pmatrix}0&-I_3\\ I_3&-B\end{pmatrix}.
\]
Then $\widetilde B^T\Lambda=[I_3\mid0]$. Write $v_i$ for the
$i$th column of $\widetilde B$. Set
\[
 a=e_2^*-e_3^*,\qquad b=a+v_3,\qquad c=b+v_2,\qquad
 L=X(a)+X(b)+X(c).
\]
We claim that $L\in\mathcal U_q\setminus\mathcal A_q^{\rm ord}$.
Its classical specialization is the element $L_1$ of
Matherne and Muller~\citeyearpar[Section~7.1]{MatherneMuller}.

The mutable coordinates of $a,b,c$ are $(0,1,-1)$, $(2,-1,-1)$
and $(0,-1,1)$, respectively. Denote by $X'_i$ the variable obtained
by mutating the initial seed in direction $i$. By the exchange
relations, we have
\[
 X(a)+X(b)=X'_3X(-e_2^*),\qquad
 X(b)+X(c)=X'_2X(e_6^*-e_3^*).
\]
Indeed, $X'_i=X(g_i)+X(g_i+v_i)$, where
$g_3=2e_2^*-e_3^*$ and $g_2=2e_1^*-e_2^*$.
In the first product, $-e_2^*$ pairs to zero with both $g_3$ and $v_3$.
In the second, $e_6^*-e_3^*$ pairs to zero with both $g_2$ and $v_2$.
Thus no extra power of $t$ occurs in either product.

A monomial with nonnegative $i$th exponent is Laurent in the seed
obtained by mutation in direction $i$. Indeed, $X_i$ is Laurent by
the reverse exchange relation and all the other initial variables
remain invertible. This already settles the case $i=1$. For $i=3$
and $i=2$, the terms with negative $i$th exponent are precisely the
two sums on the left of the above identities, respectively. Hence
$L$ is Laurent in the initial seed and its three neighbors.
Since all $r_i=1$, the quantum upper-bound theorem of
Berenstein and Zelevinsky~\citeyearpar[Theorem~5.1]{Berenstein_Zelevinsky2005} gives $L\in\mathcal U_q$.

We next show that $L\notin\mathcal A_q^{\rm ord}$. Assign degree
one to the mutable variables and degree zero to the frozen units
and $t$. Each mutation reverses the double-arrow cycle, and both
terms in the exchange relation have mutable degree two. It follows
by induction that every reachable mutable cluster variable has degree
one. Hence the degree-zero part of $\mathcal A_q^{\rm ord}$ is the
frozen torus. Now $L$ has degree zero, whereas each of its three
distinct based monomials has a nonzero mutable exponent. Thus $L$
does not belong to the frozen torus, as desired.
\end{example}

By Corollary~\ref{cor:egm-rank-three}, the $\mathcal X$-atlas in
Example~\ref{ex:quantum-markov-boundary} does not have EGM.
The example shows that $\mathcal A_q^{\rm ord}\subsetneq\mathcal U_q$.
It leaves open whether $\mathcal A_q^{\rm mid}=\mathcal U_q$ for
this seed. This leads to the following question.

\begin{question}\label{qu:middle}
Suppose that no acyclic seed is reachable. Under what conditions do
we have $\mathcal U_q=\mathcal A_q^{\rm mid}$?
\end{question}

\subsection{A criterion for equality with the middle algebra}
\label{subsec:middle-test}

We describe $\mathcal U_q$ in terms of a seed and its neighbors.
Fix a seed $S$ and write $S_i=\mu_i S$, $x_i=X_i$
and $y_i=X_i'$. We regard all seed tori as subalgebras of the common
skew field and omit the coefficient ring $\mathbb A=R_{\mathbf z}$
or $k(t)$ from the notation. Over $R_{\mathbf z}$, the
$R_{\mathbf z}$-span of the middle theta functions is an algebra by
Lemma~\ref{lem:global-positive-theta-summands} and
Theorem~\ref{prop:quantum-coefficients-survive}. We first work under
Assumption~\ref{ass:DM-type-normalization}.

\begin{lemma}\label{lem:local-upper-bound}
For every seed $S$ we have
\[
 \mathcal U_q=\T_S\cap\bigcap_{i=1}^n\T_{S_i}.
\]
\end{lemma}
\begin{proof}
Let $f$ belong to the intersection on the right. It suffices to
prove that $f\in\T_{\mu_j S_i}$ for all $i\ne j$, since we can then
repeat the argument along any mutation path. Freeze all directions
except $i$ and $j$. Denote by $L$ the algebra generated over the
resulting frozen torus by $x_i,x_j,y_i,y_j$. Since the newly frozen
variables are units in $\T_{\mu_j S_i}$, it follows from
\citep[Theorem~8.14]{yeyang} applied to this freezing that
$L\subseteq\T_{\mu_j S_i}$. We show that $f\in L$.

Suppose first that $b_{ij}\ne0$. Freezing $j$ as well and applying
Lemma~\ref{lem:upper-rank-one-pbw} in direction $i$, we see that $f$
belongs to the resulting lower algebra. By
Lemma~\ref{lem:freezing-right-denominators}, $f x_j^M\in L$ for
some $M\ge1$. Similarly, $f x_i^N\in L$ for some $N\ge1$.
In the rank-two seed, $i$ is either a source or a sink. Hence
$x_i^NL+x_j^ML=L$ by Lemma~\ref{lem:source-sink-unit-right-ideal}.
Multiplying this equality on the left by $f$, we obtain $f\in L$.

Suppose next that $b_{ij}=0$. Both $v_i,v_j$ are supported on the
remaining directions and are linearly independent. Put $W_a=X(v_a)$
for $a=i,j$. These monomials are central in the frozen torus.
Group the initial expansion of $f$ by cosets of
$\ZZ v_i+\ZZ v_j$. A component has the form
$X(p)F(W_i,W_j)$ with $F$ a Laurent polynomial over $\mathbb A$.
Put $s_a=[-p_a]_+$ and $g_a=-e_a^*+r_a[-v_a]_+$. We have
\[
 y_a^{s_a}=X(s_a g_a)Q_a,\qquad
 Q_a=\prod_{h=0}^{s_a-1}P_a(t^{-(2h+1)}W_a).
\]
Indeed, $\Lambda(v_a,g_a)=-1$. By
Lemma~\ref{lem:upper-rank-one-pbw}, each rank-one basis element
in this coset has $Q_a$ as a right factor. Hence both $Q_i$ and
$Q_j$ divide $F$. Since they involve separate variables and have
constant term one, they are relatively prime in the Laurent polynomial
ring. This ring is a unique factorization domain, so we can write
$F=GQ_iQ_j$. Expanding $G$ and using
$\Lambda(v_i,g_j)=\Lambda(v_j,g_i)=0$, we see that each term of
this component is, up to a scalar, of the form
\[
 X(p'-s_i g_i-s_j g_j)y_i^{s_i}y_j^{s_j},
 \qquad p'\in p+\ZZ v_i+\ZZ v_j.
\]
The first factor has nonnegative $i,j$-coordinates. Hence every
component belongs to $L$, as desired.
\end{proof}

\begin{theorem}\label{thm:pair-test}
Let $H$ be an $\mathbb A$-algebra such that
$\mathcal A_q^{\rm ord}\subseteq H\subseteq\mathcal U_q$.
Then the following statements are equivalent.
\begin{enumerate}[label=\textup{(\roman*)}]
\item $H=\mathcal U_q$.
\item In some seed, for every $i\ne j$ the right ideals satisfy
\begin{equation}\label{eq:right-ideal-test}
 x_iH\cap x_jH=x_ix_jH.
\end{equation}
\item Equation~\eqref{eq:right-ideal-test} holds in every seed.
\end{enumerate}
Taking $H=\mathcal A_q^{\rm mid}$ provides an algebraic criterion
for the equality in Question~\ref{qu:middle}, without assuming
acyclicity or EGM.
\end{theorem}
\begin{proof}
We first show that \textup{(i)} implies \textup{(iii)}. Fix a seed
$S$ and suppose that $b=x_i a=x_j c$ with $a,c\in H=\mathcal U_q$.
Put $f=(x_ix_j)^{-1}b$. Both $x_i$ and $x_j$ are units in $\T_S$
and in each neighboring torus except $\T_{S_i}$ and $\T_{S_j}$.
In $\T_{S_i}$ we have $f=x_j^{-1}a$, and in $\T_{S_j}$ we have
$f=t^\nu x_i^{-1}c$ for the corresponding commutation exponent
$\nu$. By Lemma~\ref{lem:local-upper-bound}, $f\in H$. Thus
$b\in x_ix_jH$. The reverse inclusion follows from quasi-commutation.
Clearly, \textup{(iii)} implies \textup{(ii)}.

It remains to show that \textup{(ii)} implies \textup{(i)}.
We claim that if $h\in\mathcal U_q$ and $x_i h\in H$, then $h\in H$.
Indeed, by Lemma~\ref{lem:upper-rank-one-pbw}, we can express $h$ as
a finite sum using nonnegative powers of $x_i$ or $y_i$ and arbitrary
powers of the other variables. Clearing the remaining mutable
denominators on the left, we obtain $P h\in H$ for some word $P$
in the $x_j$ with $j\ne i$. If $P=x_jP'$, then
\[
 x_ix_jP'h\in x_iH\cap x_jH.
\]
Indeed, membership in $x_iH$ follows from $Ph\in H$. To see that
the element also belongs to $x_jH$, commute $x_i$ past $x_jP'$
and use $x_i h\in H$. By \eqref{eq:right-ideal-test}, we can cancel
$x_ix_j$ on the left to obtain $P'h\in H$. The claim follows by
induction on the length of $P$.

Now let $f\in\mathcal U_q$. Clearing the denominators of its initial
Laurent expansion on the left, we obtain $Pf\in H$ for a word $P$
in the $x_i$. Since $P'f\in\mathcal U_q$ for every suffix $P'$ of
$P$, repeated application of the claim gives $f\in H$. Finally,
by Proposition~\ref{prop:standard-theta-inclusions}, we may take
$H=\mathcal A_q^{\rm mid}$.
\end{proof}

Although \eqref{eq:right-ideal-test} gives only $\binom n2$
equalities to check, the right
ideals involved may be infinite-dimensional. Thus the criterion
alone does not give an algorithm for deciding these equalities.
If $b\in x_iH\cap x_jH$ and $b\notin x_ix_jH$, the first part of
the proof gives an explicit element $(x_ix_j)^{-1}b$ of
$\mathcal U_q\setminus H$.

\begin{corollary}\label{cor:unequal-upper-test}
Suppose $\widetilde B^T\Lambda=[D_0\mid0]$ with
$D_0=\operatorname{diag}(d_i)$, $d_i\in\ZZ_{>0}$.
Lemma~\ref{lem:local-upper-bound} and the equivalence in
Theorem~\ref{thm:pair-test} hold for the resulting skew-symmetrizable
data. Let $V\subseteq\mathcal U_q$ be a proposed middle theta span.
Then $V=\mathcal U_q$ if and only if the following conditions hold
in some seed. The space $V$ contains $1$, is stable under left
multiplication by $x_i,y_i$ and the frozen units, and satisfies
$x_iV\cap x_jV=x_ix_jV$ for all $i\ne j$.
\end{corollary}
\begin{proof}
Theorem~8.14 of~\citep{yeyang} assumes $D_0=I_n$. We first
establish the Laurent phenomenon for general $D_0$. We apply
Lemma~\ref{lem:block-form} and Proposition~\ref{prop:block-evaluation}
with the additional pairing given by
\[
 (h_{ip},e_{jq})=d_i\delta_{ij}(\delta_{pq}-1/r_i).
\]
The lifted form has compatibility integers $\ell d_i$ on block $i$.
The block mutation, grading and evaluation arguments up to
\eqref{eq:block-form-restriction} and the ensuing evaluation of block
products are unchanged. They use neither acyclicity nor positivity.
We thus obtain Laurent expressions by the ordinary Laurent phenomenon
\citep[Corollary~5.2]{Berenstein_Zelevinsky2005}. To check integrality,
observe that the block product is invariant under permutations of
the auxiliary variables within each block. Hence its coefficients
are symmetric Laurent polynomials in these variables over
$\ZZ[u^{\pm1}]$. Setting the top elementary
functions equal to one and imposing reciprocity gives coefficients
in $R_{\mathbf z}^{\rm cl}[u^{\pm1}]$. Since the evaluated recursion
is defined over $k(t)$, only powers of $u^\ell=t$ remain. Indeed,
clear a common right denominator over $k(t)$ and compare coefficients
in the direct sum of the $\ell$ residue classes of the $u$-degree.
Multiplication by the denominator is injective and preserves these
classes.

In the rank-one and source--sink calculations one now has
$\Lambda(v_i,g_i)=-d_i$. Thus the shifts at $i$ in $Q_i$ become
$t^{-d_i(2h+1)}$, and those in \eqref{eq:source-sink-shifted-data}
become $t^{-\varepsilon d_i(2h+1)}$. The constant terms are still
one. This proves the same upper bound and the same equivalence.
For the last assertion, observe that $1\in V$ and the assumed
stability imply that $V$ contains the lower algebra. The proof
of sufficiency above uses only this inclusion and the indicated
left multiplications. Necessity follows from the upper bound.
Thus we need no prior assumption that $V$ is closed under products.
\end{proof}

\appendix
\section{The quadratic calculation}\label{app:quadratic}
In this appendix, we complete the calculation in Proposition~\ref{prop:comparison-imaginary}. Put $v=t^{-1},$ $A=X_1',$ $B=X_2'$ and $E=E_{(-1,-1)}=vAB.$ It suffices to show that
\[
 F=D^2-1-E_{(-2,-2)}
\]
is a sum of standard words of height less than $8$ with coefficients in $v\QQ[v,z,w].$ We first consider the terms with a negative coordinate, since only these terms require a change of basis.

Write $P_c(Y)=1+cY+Y^2$ and put
\[
 H_i(c)=[Y^i]P_c(vY)P_c(v^{-1}Y).
\]
Thus $H_0=H_4=1,$ $H_1=H_3=(v+v^{-1})c$ and $H_2=v^2+c^2+v^{-2}.$ Expanding $A^2$ and $B^2$ separately and applying \eqref{eq:quadratic-example-torus} gives
\[
 [X(j-2,i-2)]E_{(-2,-2)}
 =[X(j-2,i-2)]v^4 A^2B^2
 =v^{ij}H_i(z)H_j(w),\qquad 0\le i,j\le4.
\]
For $j=0,$ only the three terms of $D$ with first exponent $-1$
contribute to the coefficient of $X(-2,i-2)$ in $D^2$. Squaring
their sum gives the coefficient $H_i(z)$. Similarly, for $i=0$,
the coefficient of $X(j-2,-2)$ in $D^2$ is $H_j(w)$. Thus all
terms with a coordinate equal to $-2$ cancel in $F$.

For $j=1$, we multiply the same three terms by $wX(0,-1)$ in
both orders. It follows that
\[
 [X(-1,i-2)]F=(v+v^{-1})w
 \bigl([Y^i]P_z(Y)-v^iH_i(z)\bigr).
\]
Substituting the values of $H_i$, we see that the terms of $F$
with first exponent $-1$ agree with those of
$-v(1+v^2)(zwE+v^2wA)$ with the same first exponent.
Interchanging the coordinates and the parameters $z,w$ gives
the analogous expression with $v^2zB$ in place of $v^2wA$.
Since the term at $(-1,-1)$ occurs in both calculations, we count
the contribution of $E$ only once. It follows that every monomial in
\[
 F+v(1+v^2)\bigl(zwE+v^2wA+v^2zB\bigr)
\]
has both exponents nonnegative.

It remains to check that only positive powers of $v$ occur.
In the nonnegative quadrant, the only contribution from $D^2-1$
is $X(0,0)$ with coefficient one. For $2\le i,j\le4$, the lowest
exponent of $v$ in $v^{ij}H_i(z)H_j(w)$ is
\[
 ij-(4-i)-(4-j)\ge0 .
\]
Equality holds only for $i=j=2$. In this case the constant term
is one and cancels the contribution from $D^2-1$. By the expansions
in Section~\ref{sec:explicit-noncluster-example}, none of $A,B,E$
involves negative powers of $v$. Each remaining monomial is an
unprimed standard word, and the heights of $A,B,E$ are $2,2,4$,
respectively. This proves the assertion.

\section*{Declarations of AI Use}
The author used AI tools for language editing, gammar checking and literature search. The author takes full responsibility for the manuscript.

\ifalpharefs
  \bibliographystyle{alphaurl}
\else
  \bibliographystyle{abbrvnat}
\fi
\bibliography{reference,mathscinet,arxiv}

\end{document}